\documentclass[11pt,reqno]{amsart}

\usepackage[margin=1.05in]{geometry}
\usepackage{amsmath,amssymb,amsthm}
\usepackage{enumitem}
\usepackage{graphicx}
\usepackage[colorlinks=true,linkcolor=blue,citecolor=blue,urlcolor=blue]{hyperref}
\usepackage{xcolor}
\usepackage{tikz}

\theoremstyle{plain}
\newtheorem{theorem}{Theorem}[section]
\newtheorem{mainthm}{Theorem}

\newtheorem{proposition}[theorem]{Proposition}
\newtheorem{lemma}[theorem]{Lemma}
\newtheorem{corollary}[theorem]{Corollary}

\theoremstyle{definition}
\newtheorem{remark}[theorem]{Remark}

\newcommand{\T}{\mathbb{T}}
\newcommand{\D}{\mathbb{D}}
\newcommand{\R}{\mathbb{R}}
\newcommand{\C}{\mathbb{C}}
\newcommand{\Z}{\mathbb{Z}}
\newcommand{\N}{\mathbb{N}}
\newcommand{\dm}{\,dm}
\newcommand{\Mom}{\vec M}
\DeclareMathOperator{\Cov}{Cov}
\DeclareMathOperator{\Real}{Re}
\DeclareMathOperator{\Imag}{Im}
\DeclareMathOperator{\artanh}{artanh}
\DeclareMathOperator{\dist}{dist}
\DeclareMathOperator{\supp}{supp}
\DeclareMathOperator{\Bal}{Bal}
\DeclareMathOperator{\rad}{rad}

\numberwithin{equation}{section}

\title[The Outermost Zeros of OPUC]{The Outermost Zeros of Orthogonal Polynomials \\
	on the Unit Circle}

\author[A. Mart\'{\i}nez-Finkelshtein]{Andrei Mart\'{\i}nez-Finkelshtein$^{*}$}
\thanks{$^{*}$Corresponding author.}

\address[AMF]{Department of Mathematics, Baylor University, TX, USA, and Department of Mathematics, University of Almer\'{\i}a, Spain}

\email{a\_martinez-finkelshtein@baylor.edu}

\author[A.~Prokhorov]{Andrei Prokhorov}

\address[AP]{Department of Mathematics, Baylor University, TX, USA}

\email{Andrei\_Prokhorov@baylor.edu}

\author[B.~Simanek]{Brian Simanek}

\address[BS]{Department of Mathematics, Baylor University, TX, USA}

\email{Brian\_Simanek@baylor.edu}


\begin{document}

\begin{abstract}
Let $r_n$ be the largest modulus of a zero of the monic
orthogonal polynomial $\Phi_n$ of degree $n$ for a nontrivial probability
measure on the unit circle. We show that the possible sets of limit
points of $(r_n)$ are precisely the nonempty closed intervals
$[a,b]\subset[0,1]$. Every such interval occurs, even when an arbitrary
finite sequence of initial Verblunsky coefficients is prescribed. The
measure can be chosen with a strictly positive density, real-analytic
if $b<1$ and in any prescribed Beurling class with sublinear weight,
including quasianalytic classes, if $b=1$. The interval $[0,1]$ is
generic in the product topology on Verblunsky sequences.

For $a<b$, the construction rests on an exact finite extension theorem.
Given the first $m$ Verblunsky coefficients and $0<\rho<1$,
for every sufficiently large $N$ we can place all zeros of
$\Phi_N$ on the circle
$|z|=\rho$, with nearly equally spaced arguments, and also
control the largest zero modulus at the intermediate
degrees and the decay of the appended coefficients.

No other sets of limit points are possible because, for every nontrivial
measure, the downward jumps of $(r_n)$ tend to zero. This follows from a
rigidity property. If all zeros
stay in a disk $|z|\le\rho<1$ along a subsequence of degrees,
then along this subsequence the $n$th roots of the norms of
$\Phi_n$ tend to $1$, and every
limiting zero distribution has normalized arclength as its
balayage onto the unit circle. Consequently, if the normalized
zero-counting measures converge along a subsequence to a point
mass at a nonzero point of the open disk, then an unbounded
number of zeros, of asymptotic proportion zero, must escape
toward the unit circle. For a measure of full support, these
zeros approach every point of the unit circle.
\end{abstract}

\maketitle

\begingroup
\small
\setcounter{tocdepth}{1}
\tableofcontents
\endgroup

\section{Introduction and main results}\label{sec:introduction}

Let $\T=\{z:|z|=1\}$ and $\D=\{z:|z|<1\}$, and let
$dm(e^{i\theta})=d\theta/(2\pi)$ be normalized arclength on $\T$.
A probability measure on $\T$ is called \emph{nontrivial} if its
support is infinite. We denote its monic orthogonal polynomials by
$\Phi_n=\Phi_n(\,\cdot\,;\mu)$, with $\Phi_0=1$, and put
\begin{equation}
 r_n=r_n(\mu)=\max\{|z|:\Phi_n(z)=0\},\qquad n\ge1.
\end{equation}
All these zeros lie in $\D$, so $0\le r_n<1$. 

A natural question to ask is: how much can the modulus of the largest zero change as the degree varies?
We show that the possible sets of limit points of $(r_n)$ are
precisely the nonempty closed intervals $[a,b]\subset[0,1]$. Two results
of opposite character lie behind this statement. The first is a
construction of independent interest: given $\Phi_m$ and $0<\rho<1$,
for every sufficiently large $N$ we can place all zeros of $\Phi_N$ on
the circle $|z|=\rho$ while preserving $\Phi_m$
(Theorem~\ref{lem:extension}). To match the first $m$ moments, it
suffices to perturb the arguments of the vertices of a regular
$N$-gon on that circle by $O(1/N)$. Iterating such
extensions, with control of the intermediate degrees, gives every pair
$a<b$ as the lower and upper limits of $(r_n)$, with a strictly positive
and very regular density; the case $a=b$ is treated directly
(Theorem~\ref{thm:all-pairs}). The second is a restriction
valid for every nontrivial measure: the downward jumps of $(r_n)$ tend
to zero, so every value between the two limits is also a limit point
(Theorem~\ref{thm:restrictions}).

We fix some notation. For $r>0$ we write
$\D_r=\{z:|z|<r\}$ and $\T_r=\partial\D_r$. For a polynomial $P$ of
degree $n\ge1$, its reversal is
$P^*(z)=z^n\overline{P(1/\bar z)}$, and $\rad(P)=\max\{|z|:P(z)=0\}$; thus
$r_n=\rad(\Phi_n)$. We use the usual
Verblunsky coefficients $\alpha_n\in\D$, with the recurrence
convention specified in Section~\ref{sec:preliminaries}. A finite list
$\alpha_0,\dots,\alpha_{m-1}$ of initial coefficients is called a
\emph{Verblunsky prefix}; by Lemma~\ref{lem:moments}, fixing it is the same
as fixing $\Phi_m$. Let
\begin{equation}\label{eq:zero-counting}
 \tau_n=\frac1n\sum_{\Phi_n(\zeta)=0}\delta_\zeta
\end{equation}
be the normalized zero-counting measure, with multiplicities included. We also write $Z_n:=\{\zeta:\Phi_n(\zeta)=0\}$ for the zero
set, without regard to multiplicities.
For $0<s\le1$, write $m_s$ for normalized arclength on
$\T_s$, and set $m_0=\delta_0$.

\subsection*{Background and motivation}

Put
\[
R:=\limsup_{n\to\infty}|\alpha_n|^{1/n}.
\]
Three classical results give the context for our question.
\begin{itemize}[leftmargin=1.6em]
\item 
\emph{Root asymptotics.} Mhaskar and
Saff~\cite[Theorem~2.3]{MhaskarSaff} showed that if $R<1$, then along every
subsequence with $|\alpha_{n-1}|^{1/n}\to R$ the zero-counting measures
converge to $m_R$. The same holds
for $R=1$ under the mild condition $\frac1n\sum_{k<n}|\alpha_k|\to0$, which
is satisfied, for example, when $\alpha_n\to0$ (see also \cite{StahlTotik}
for the general theory of root asymptotics). Independently of these hypotheses, $\limsup_nr_n\ge R$
always holds; see \eqref{eq:lower}.
\item \emph{Analytic weights.} Nevai and Totik~\cite{NevaiTotik} showed
that $R<1$ if and only if the measure is absolutely continuous and the
reciprocal of its Szeg\H{o} function continues analytically to a disk
of radius larger than $1$. They identified $1/R$ with the radius of
that continuation, and showed that zeros of the continuation produce
zeros of $\Phi_n$ outside $\{|z|\le R\}$
(see \cite[Theorems~7.1.3 and~7.1.7 and Corollary~7.1.6]{Simon1}). For analytic weights the strong
asymptotics, including the outlying zeros and the critical circle on
which the remaining zeros accumulate, were obtained by
Mart\'{\i}nez-Finkelshtein, McLaughlin and Saff~\cite{MFMS}. The
series on the fine structure of zeros~\cite{LastSimon,SimonFine1,SimonFine2}
describes the local spacing of zeros near the critical circle and near $\T$.
\item \emph{Prescribed zeros.} Tur\'an asked whether the zeros of
orthogonal polynomials on the unit circle (OPUC) can be dense in the
closed unit disk. Alfaro and
Vigil~\cite{AlfaroVigil} answered this affirmatively, by showing that
one zero of $\Phi_{n+1}$ can be prescribed freely once $\Phi_n$ is
given. Simon and
Totik~\cite{SimonTotik} showed that one may prescribe $N-m$ zeros of
$\Phi_N$ while keeping $\Phi_m$ fixed. As a consequence, there is a
single ``universal'' measure $\mu$ on $\T$ such that every probability
measure on $\overline\D$ is the weak limit of the zero-counting
measures $\tau_{n_k}$ of $\mu$ along some subsequence
\cite[Corollary~3]{SimonTotik}.
\end{itemize}
A weak limit of the zero-counting measures need not determine the
largest zero modulus. For example, if $\nu_{P_m}$ is the Bernstein--Szeg\H{o} measure
(see Lemma~\ref{lem:BS}) of a monic polynomial $P_m$ of degree $m\ge1$
with all its zeros in $\D$, then
$\Phi_n(z;\nu_{P_m})=z^{n-m}P_m(z)$ for $n\ge m$. Thus
$\tau_n\to\delta_0$, while $r_n=\rad(P_m)$ for every $n\ge m$.

The \emph{upper} limiting radius is nevertheless described by the
classical theory. The inequality $\limsup_nr_n\ge R$ always holds, by \eqref{eq:lower};
in particular, $\limsup_n r_n=1$ if $R=1$. If $R<1$, let
$F$ be the analytic continuation of $D(0)/D$ to
$\D_{1/R}$, where $D$ is the Szeg\H{o} function and $\D_{1/R}=\C$ when $R=0$. 
By a theorem of Nevai and Totik~\cite[proof of Theorem~1, Step~3]{NevaiTotik},
$\Phi_n^*\to F$ locally uniformly in this disk.
If $F$ has no zeros there, then $\limsup_n r_n=R$.
Otherwise, if $\zeta_*$ is a zero of $F$ of smallest
modulus, then $r_n\to1/|\zeta_*|>R$.
We recall the short argument in Theorem~\ref{prop:b-less-1}.

This leaves the \emph{lower} limiting radius. When $\limsup_n r_n=R$, what values can $\liminf_n r_n$ take?
The original motivation for this work was the case $R=1$.
More than fifteen years ago, two of the authors (A.M.-F. and B.S.)
conjectured that $\limsup_n r_n=1$ forces $\liminf_n r_n=1$.
The conjecture was suggested by the Nevai--Totik characterization:
$\limsup_n r_n=1$ is equivalent to the failure of exponential decay
of the Verblunsky coefficients. Since this condition reflects the
regularity of the measure, it seemed plausible that every neighborhood
of $\T$ would contain a zero of $\Phi_n$ for all sufficiently large $n$.

The conjecture fails even for strictly positive quasianalytic
weights: all zeros of $\Phi_n$ can approach the
origin along one subsequence of degrees and the unit circle
along another (Theorem~\ref{thm:all-pairs}). Moreover, this extreme
oscillation, with $\liminf_n r_n=0$ and $\limsup_n r_n=1$,
is generic in the product topology on Verblunsky sequences
(Corollary~\ref{prop:generic}).

\subsection{Statement of the main results}

To describe the regularity of the density when $b=1$, we use a weighted
algebra of Fourier series.
A \emph{weight function} is a
nondecreasing subadditive function $\omega\colon[0,\infty)\to[0,\infty)$
with $\omega(0)=0$. It prescribes a decay rate for Fourier coefficients:
the associated Beurling class consists of the continuous functions on
$\T$ whose Fourier coefficients are summable against $e^{\omega(|n|)}$,
\[
A_\omega=\Big\{f\in C(\T):\ \sum_{n\in\Z}e^{\omega(|n|)}|\hat f(n)|<\infty\Big\},
\qquad
\hat f(n)=\int_\T f(z)\bar z^{\,n}\,dm(z).
\]
For $\omega(t)=ct$, $c>0$, every function in $A_\omega$
is real-analytic. If $\omega(t)/\log t\to\infty$, then
$A_\omega\subset C^\infty(\T)$. 
Of particular interest here is the sublinear weight
$\omega(t)=t/\log(e+t)$, for which $A_\omega$ contains the real-analytic
functions as a proper subclass and is still quasianalytic: every function
in this class is uniquely determined by the values of all its derivatives
at any one point; see \cite[Section~3]{Rainer2022}
and Section~\ref{subsec:proof-A} below. For weighted Wiener algebras
in the OPUC setting, see \cite[Chapter~5]{Simon1}.

\begin{figure}[ht]
	\centering
	\includegraphics[width=0.9\textwidth]{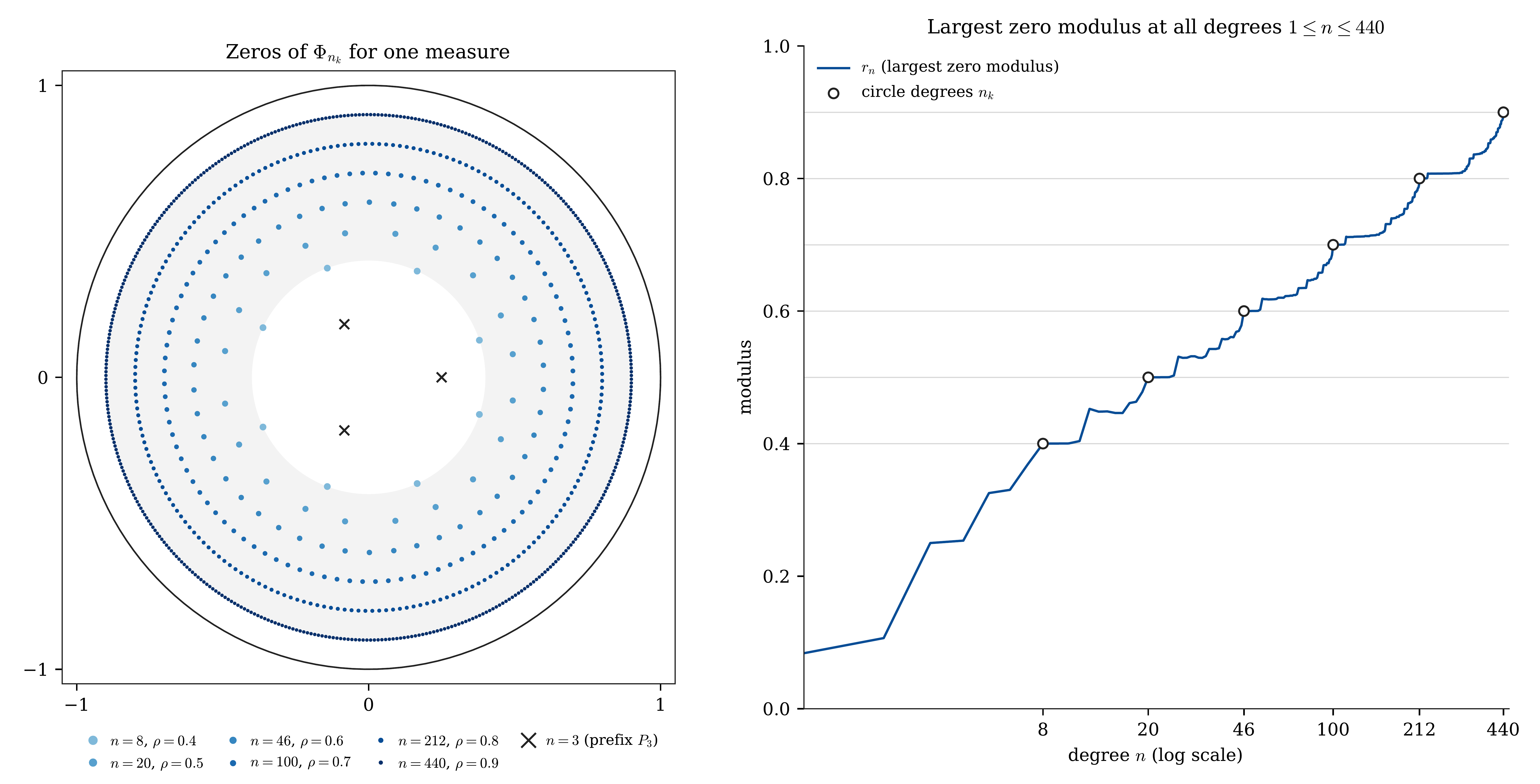}
	\caption{Numerical illustration of the circle subsequences in
		Theorem~\ref{thm:all-pairs}(iii), for a single Bernstein--Szeg\H{o} measure of
		degree $440$ with cubic prefix $P_3$ satisfying
		$\rad(P_3)<0.4$ (crosses). Left: all zeros
		of $\Phi_{n_k}$ for $n_k=8,20,46,100,212,440$; they lie on the circles
		of radii $\rho_k=0.4,0.5,\ldots,0.9$. Right: the maximal zero modulus
		$r_n$ for $1\le n\le 440$. The measure was obtained by iterating the
		construction of Section~\ref{sec:limit} with increasing radii.}
	\label{fig:annulus}
\end{figure}

\begin{mainthm}[Prescribed lower and upper limits]
\label{thm:all-pairs}
For every $0\le a\le b\le1$, every integer $m\ge0$, and every
choice of $\beta_0,\ldots,\beta_{m-1}\in\D$, there exists a
nontrivial probability measure $\mu$ on $\T$ whose Verblunsky
coefficients satisfy
\begin{equation}
\alpha_j(\mu)=\beta_j,\qquad 0\le j<m,
\end{equation}
and such that
\begin{equation}
	\liminf_{n\to\infty}r_n=a,\qquad
	\limsup_{n\to\infty}r_n=b.
\end{equation}
The measure can be chosen of the form $d\mu=w\,dm$, with $w$ strictly
positive on $\T$, and with the following additional properties:
\begin{enumerate}
\item[(i)] If $b<1$, the density $w$ is real-analytic.
\item[(ii)] If $b=1$, then for every prescribed weight
function $\omega$ with $\omega(t)=o(t)$ the density $w$
can be chosen in $A_\omega$. In particular, it can be
chosen $C^\infty$, and even quasianalytic.
\item[(iii)] If $a<b$, let $(\rho_k)_{k\ge1}$ be any sequence
in $(0,1)$ such that
\[
a\le\liminf_k\rho_k\le\limsup_k\rho_k\le b.
\]
The measure can be chosen with the regularity in
\textup{(i)} or \textup{(ii)}, as appropriate, and with
increasing degrees $n_k$ for which all zeros of $\Phi_{n_k}$
are simple and have modulus exactly $\rho_k$.
They can be written $\rho_ke^{i\theta_{j,k}}$,
$0\le j<n_k$, with increasing real arguments, where
$\theta_{n_k,k}=\theta_{0,k}+2\pi$, satisfying
\begin{equation}\label{eq:moving-grid}
 \max_{0\le j<n_k}
 \left|\theta_{j,k}-\frac{2\pi j}{n_k}\right|
 \le\frac1k,
 \qquad
 \max_{0\le j<n_k}
 \left|
 \frac{n_k}{2\pi}(\theta_{j+1,k}-\theta_{j,k})-1
 \right|\le\frac1k .
\end{equation}

\item[(iv)] If $a=b$, the measure can be chosen so that, in addition,
the moduli of \emph{all} zeros of $\Phi_n$ converge uniformly to $a$,
\[
 \max\bigl\{\,\bigl||z|-a\bigr|:\ \Phi_n(z)=0\,\bigr\}\longrightarrow0,
\]
and $\tau_n\to m_a$ weakly, with the regularity of (i) if $a<1$ and of
(ii) if $a=1$.
\end{enumerate}
For $m=0$, no initial coefficients are prescribed.
\end{mainthm}
Smoothness and real analyticity refer to the density as a
$2\pi$-periodic function of $\theta$. Figure~\ref{fig:annulus}
illustrates the circle degrees $n_k$ of part~(iii).

The regularity in part~(ii) cannot be improved to real analyticity. Indeed,
by the Nevai--Totik theorem \cite{NevaiTotik} (see
\cite[Corollary~7.1.6]{Simon1}), every probability measure $d\mu=w\,dm$
with a strictly positive real-analytic density satisfies
$\limsup_n|\alpha_n(\mu)|^{1/n}<1$ and $\limsup_nr_n(\mu)<1$. The condition $\omega(t)=o(t)$ is also necessary. By subadditivity,
$\omega(t)/t$ converges to
$\inf_{t>0}\omega(t)/t$ as $t\to\infty$. Hence, if
$\omega(t)\ne o(t)$, then $\omega(t)\ge ct$ for some $c>0$ and all $t\ge0$, so $A_\omega$ consists of real-analytic functions and no
strictly positive density in $A_\omega$ has $\limsup_nr_n=1$. In terms of
coefficients, when $b=1$ the Verblunsky coefficients can decay at any
prescribed subexponential rate (Remark~\ref{prop:slow-decay}), but
not exponentially (Theorem~\ref{prop:b-less-1}).

Two further comments on Theorem~\ref{thm:all-pairs} are in order. When
$a<b$, the measures in parts (i) and (ii) can be chosen so that, in
addition, $r_n>a$ for all sufficiently large $n$ (see
Section~\ref{sec:pairs}). Part~(iii) does not admit this refinement in
general, since the prescribed radii $\rho_k=r_{n_k}$ may themselves
approach $a>0$ from below. Part~(iv) concerns all zeros, not only
the largest: the condition $\liminf r_n=\limsup r_n=a$ alone does not force
it, as the Bernstein--Szeg\H{o} example above shows.

\begin{corollary}[Zeros accumulating throughout an annulus]\label{cor:dense}
Fix $0\le a\le b\le1$ and a finite Verblunsky prefix. There is an extension
$d\mu=w\,dm$ with $\liminf r_n=a$ and $\limsup r_n=b$ such that every
point of the closed annulus $\{z:a\le|z|\le b\}$ is a limit of zeros
along degrees tending to infinity. For every $s\in[a,b]$, the circle
measure $m_s$ is a subsequential weak limit of $\tau_n$.
When $a=b$, the set is the circle $|z|=a$ (the origin if $a=0$),
and one can require $\tau_n\to m_a$ along the full sequence.
The strictly positive density $w$ can be chosen with the regularity
of Theorem~\ref{thm:all-pairs}(i)--(ii).
\end{corollary}

The distinction between subsequences and the full sequence
of degrees is essential. If $a<b/2$, there is no point
$z_0\in\overline\D$ for which
\[
\dist(z_0,\{z:\Phi_n(z)=0\})\longrightarrow0;
\]
see Remark~\ref{rem:infandsup}.

\begin{figure}[ht]
	\centering
	\includegraphics[width=0.9\textwidth]{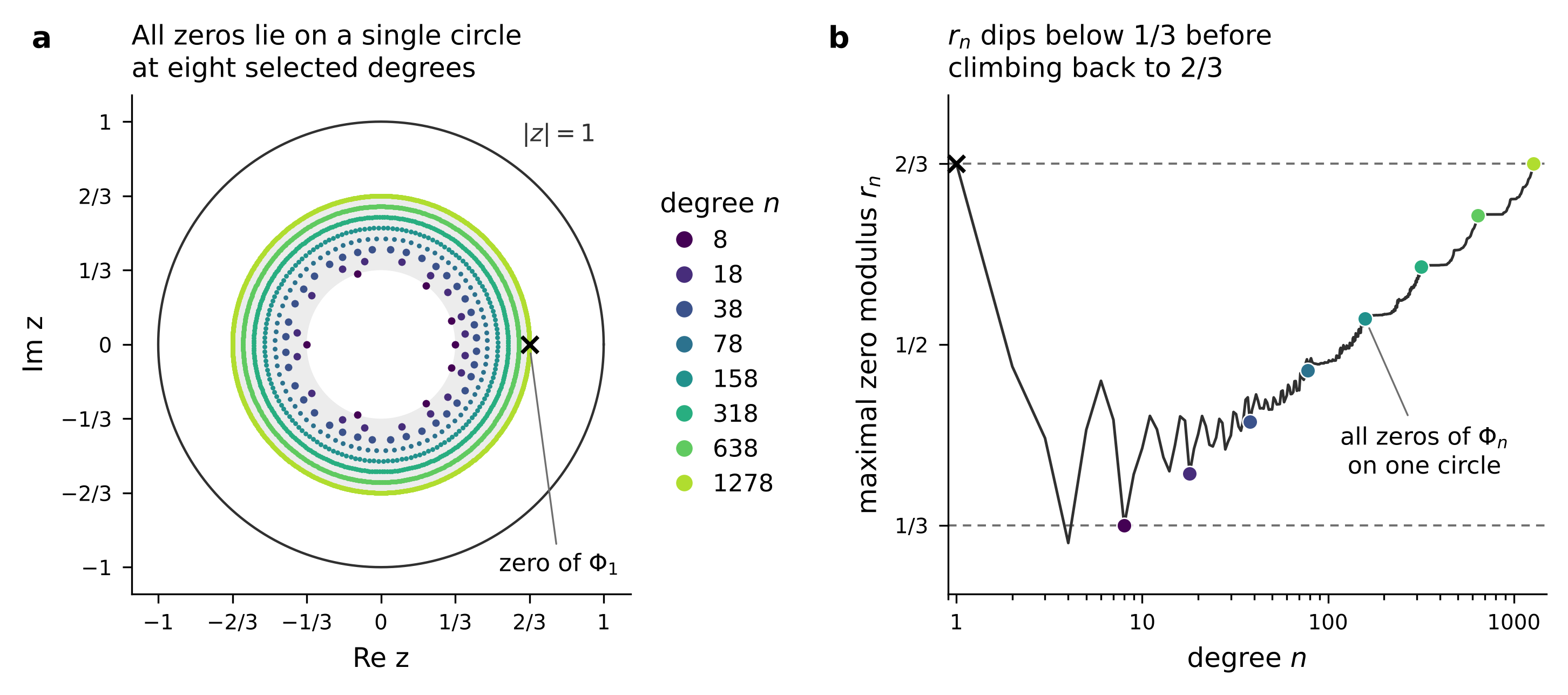}
\caption{Numerical illustration of a finite stage of the
	construction in Corollary~\ref{cor:dense} for
	$a=1/3$, $b=2/3$, using a single Bernstein--Szeg\H{o}
	measure of degree $1278$ with prefix $\Phi_1(z)=z-2/3$. (a) All zeros of $\Phi_n$ for
		$n=8,18,38,78,158,318,638,1278$; they lie on the circles of radii
		$1/3+(k-1)/21$, $k=1,\dots,8$. The cross marks the zero of $\Phi_1$.
		(b) The maximal zero modulus $r_n$ for $1\le n\le1278$ (sampled
		degrees); the colored dots mark the eight degrees of panel (a). The
		first circle was obtained by the construction of
		Section~\ref{sec:extension}, the others by that of
		Section~\ref{sec:limit}. The dip below $1/3$ at an intermediate degree illustrates
the need for the lower bounds developed in
Section~\ref{sec:floor}.}
	\label{fig:annulus-dense}
\end{figure}

Figure~\ref{fig:annulus-dense} illustrates a finite stage
of the construction in Corollary~\ref{cor:dense}, with
$a=1/3$ and $b=2/3$.

\begin{corollary}[Generic oscillation and dense zeros]
\label{prop:generic}
In the product topology on $\D^{\N_0}$, there is a dense
$G_\delta$ set of Verblunsky sequences with the following
property: for every $s\in[0,1]$, the zero sets of $\Phi_n$
converge along some subsequence, in the Hausdorff metric,
to the circle $|z|=s$, interpreted as $\{0\}$ when $s=0$.
In particular, the set of limit points of $(r_n)$ is $[0,1]$,
and every point of $\overline\D$ is a limit of zeros along
degrees tending to infinity.

The same conclusion holds even if an arbitrary finite
Verblunsky prefix is prescribed.
\end{corollary}
In particular, the density of zeros in Tur\'an's problem is generic,
while Corollary~\ref{cor:dense} shows that it is compatible with a
strictly positive density of the stated regularity.

Corollary~\ref{prop:generic} describes typical behavior in the sense of
Baire category. The probabilistic answer is the opposite one.
Zaporozhets~\cite[Theorem~1.4]{Zaporozhets} has recently shown that if
the Verblunsky coefficients are independent and identically distributed,
and are not almost surely zero, then almost surely, for every $r<1$, only
$O(\log n)$ zeros of $\Phi_n$ lie in $|z|\le r$. For stationary ergodic
coefficients that are not almost surely zero, the number of these zeros
is almost surely $o(n)$ \cite[Theorem~1.5]{Zaporozhets}. In both cases
$r_n\to1$ almost surely. Thus the implication conjectured above holds
almost surely for such random coefficients, although it fails for a
dense $G_\delta$ set of Verblunsky sequences. In particular, that
$G_\delta$ set has probability zero with respect to the law of any such
random sequence.

\medskip

Theorem~\ref{thm:all-pairs} prescribes the smallest and the largest
limit points of $(r_n)$. Can one also prescribe the set of limit
points in between? For instance, can $(r_n)$ oscillate between two
distinct values without approaching any intermediate value?
The answer is negative, because of a fundamental asymmetry in the behavior
of the outermost zeros: the maximal zero modulus can increase
abruptly, but its downward jumps necessarily tend to zero.

\begin{mainthm}[The set of limiting radii]
\label{thm:restrictions}
Let $\mu$ be a nontrivial probability measure on $\T$. Then
\begin{equation}\label{eq:no-downward-jumps}
 \lim_{n\to\infty}\max\{r_n-r_{n+1},0\}=0.
\end{equation}
Consequently, the set of limit points of $(r_n)$ is the entire
closed interval
\[
 \left[\liminf_{n\to\infty}r_n,\,
       \limsup_{n\to\infty}r_n\right].
\]
\end{mainthm}

Together with Theorem~\ref{thm:all-pairs}, this characterizes the
possible sets of limit points of $(r_n)$: they are precisely the
nonempty closed intervals in $[0,1]$, and each of them occurs with
an arbitrary finite Verblunsky prefix and with the
regularity asserted in Theorem~\ref{thm:all-pairs}.

There is also a sharp bound on the decrease of the maximal zero
modulus at each individual step. Put
\begin{equation}\label{eq:h}
 h(t)=\frac{t}{1+\sqrt{1-t^2}},\qquad 0\le t\le1.
\end{equation}
Then
\[
r_{n+1}\ge h(r_n),\qquad n\ge1.
\]
For every odd $n$ equality is attained with any prescribed
$r_{n+1}\in(0,1)$. For even $n$ the inequality is strict unless
$r_{n+1}=0$, but the bound is asymptotically sharp
(Proposition~\ref{prop:one-step} and Remark~\ref{rem:even-step}).
Equivalently,
\[
\artanh r_{n+1}\ge\tfrac12\artanh r_n.
\]
The convergence in \eqref{eq:no-downward-jumps}, however,
is not uniform in the measure. This remains true even among
measures with strictly positive real-analytic densities
whose first $m$ Verblunsky coefficients vanish, for any
fixed $m\ge0$; see Section~\ref{sec:finer}.

\subsection*{A restriction on limiting zero distributions}

The proof of Theorem~\ref{thm:restrictions} rests on a rigidity
property valid for every nontrivial probability measure $\mu$
on $\T$. Suppose that, along a subsequence of degrees, we have
$r_N\le\rho<1$ for every $N$ in that subsequence. Then, along this subsequence,
\begin{equation}\label{eq:intro-rigidity}
	\|\Phi_N\|_{L^2(\mu)}^{1/N}\longrightarrow1,
	\qquad
	|\Phi_N(z)|^{1/N}\longrightarrow|z|
	\quad\text{locally uniformly in }|z|>\rho.
\end{equation}
Moreover, every weak limit $\tau$ of the corresponding
zero-counting measures satisfies
\[
\int\zeta^k\,d\tau(\zeta)=0,\qquad k\ge1,
\]
or, equivalently, has balayage $m$ onto $\T$
(Theorem~\ref{thm:norm-balayage}). Thus, at the level of $N$th root asymptotics outside
$\overline{\D_\rho}$, the zeros of $\Phi_N$
are indistinguishable from a zero of multiplicity
$N$ at the origin. Combining this observation with the inverse
Szeg\H{o} recurrence rules out downward jumps of fixed positive
size at arbitrarily large degrees.

\begin{remark}[Concentration and escape of zeros]\label{rem:universal}
	Can all but a vanishing proportion of the zeros of $\Phi_n$
	concentrate at a single point of $\D$ while the remaining zeros
	stay uniformly away from $\T$? The origin is the only point
	for which this is possible. Indeed, if $\tau_{n_k}\to\delta_{\zeta_0}$ weakly for some
	$\zeta_0\in\D\setminus\{0\}$, then $r_{n_k}\to1$.

    For every $|\zeta_0|<\rho<1$, the number of
	zeros outside $\D_\rho$ tends to infinity, although their
	proportion tends to zero. Moreover, these zeros approach every point of $\supp\mu$
	along the same subsequence, uniformly in the sense that
	\[
	\max_{z\in\supp\mu}\dist(z,Z_{n_k})\longrightarrow0
	\]
	(Corollary~\ref{cor:escaping-zeros}). In particular, if
	$\supp\mu=\T$, they approach every point of $\T$.  
	The universal measures of Simon and Totik
	\cite[Corollary~3]{SimonTotik} exhibit this phenomenon for
	every $\zeta_0\in\D\setminus\{0\}$; see
	Remark~\ref{rem:universal-norms}.
\end{remark}

\subsection*{The exact finite extension}

The construction for $a<b$ starts from the following finite extension. Call a monic polynomial \textit{Schur stable} (or just \emph{stable}) if all its zeros lie in $\D$.
For a stable monic polynomial $P$, its \textit{Bernstein--Szeg\H{o} measure} is
\[
 d\nu_P=C_P|P|^{-2}\,dm,\qquad
 C_P^{-1}=\int_\T|P|^{-2}\dm.
\]
This measure has $P$ as its monic orthogonal polynomial of degree
$\deg P$; see Lemma~\ref{lem:BS}.

\begin{mainthm}[Exact finite extension]\label{lem:extension}
Fix the following data:
\begin{itemize}[leftmargin=2em]
	\item a stable monic polynomial $P_m$ of degree $m\ge1$;
	\item a target radius $\rho\in(0,1)$;
	\item a radius $b_*$ with
	\begin{equation}\label{eq:b-condition}
		\max\{\rad(P_m),\rho\}<b_*<1 ;
	\end{equation}
	\item a tolerance $\eta>0$.
\end{itemize}
Then there are an integer $N_0$ and constants $V,C\ge0$, with
$N_0>\max\{m,C\}$, depending only on these data, such that for every
integer $N\ge N_0$ there is a stable monic polynomial $Q_N$ of degree $N$
with the following properties.
\begin{enumerate}[label=\textup{(\roman*)},leftmargin=2.4em]
\item \emph{Zeros.} All zeros of $Q_N$ are simple and have modulus
exactly $\rho$. They can be written
$\rho e^{i\theta_j}$, $0\le j<N$, with
\begin{equation}\label{eq:mesh}
 \begin{split}
 |\theta_j-2\pi j/N|&\le V/N,\\
 \frac{2\pi}{N}\left(1-\frac CN\right)\le\theta_{j+1}-\theta_j
 &\le\frac{2\pi}{N}\left(1+\frac CN\right),
 \qquad \theta_N=\theta_0+2\pi .
 \end{split}
\end{equation}
\item \emph{Prefix and endpoint.} The Bernstein--Szeg\H{o} measure
$\nu_{Q_N}$ satisfies
\begin{equation}\label{eq:requirement1}
	\Phi_m(\,\cdot\,;\nu_{Q_N})=P_m ,
	\qquad
	\Phi_N(\,\cdot\,;\nu_{Q_N})=Q_N .
\end{equation}
\item \emph{Approximation.} The reversed polynomials satisfy
\begin{equation}\label{eq:analytic-approx}
 |Q_N^*(z)-P_m^*(z)|<\eta\qquad\text{for all }|z|\le1/b_* .
\end{equation}
\end{enumerate}
\end{mainthm}
By Lemma~\ref{lem:BS}, the second identity in
\eqref{eq:requirement1} is automatic. The first means that
$\nu_{Q_N}$ preserves the first $m$ Verblunsky coefficients
determined by $P_m$. 

The radius $\rho$ may be smaller than $\rad(P_m)$, so all endpoint
zeros can move inward. The extension is available in every sufficiently
large degree, not only along a subsequence, and each zero is within
$O(1/N)$ of a vertex of a regular $N$-gon on $\T_\rho$. The threshold
$N_0$ depends on the prescribed data (Remark~\ref{rem:threshold}), and
the condition \eqref{eq:b-condition} is essentially necessary for
part~(iii) (Remark~\ref{rem:S-condition}).

We call $r_n(\nu_{Q_N})$, $m<n<N$, the \emph{intermediate radii}, and
$\alpha_n(\nu_{Q_N})$, $m\le n<N$, the \emph{appended Verblunsky
coefficients}. Part (iii) gives control over these quantities.
\begin{itemize}[leftmargin=2em]
\item \emph{Upper bounds} (Theorem~\ref{thm:controlled-extension}).
The polynomials $Q_N$ can be chosen so that, in addition to (i) and
(ii), all intermediate radii stay below $b_*$, and the appended
Verblunsky coefficients satisfy $|\alpha_n|\le\varepsilon b_*^{\,n}$
with an arbitrarily small constant $\varepsilon$. 
This suffices for Theorem~\ref{thm:all-pairs}(i)--(ii) when $a<b$.
(The diagonal case $a=b$, including part~(iv), is obtained in
Section~\ref{subsec:diagonal} by a direct construction that does not
use finite extensions, and Corollary~\ref{prop:generic} needs only
parts~(i)--(ii) of Theorem~\ref{lem:extension}.)

\item \emph{A lower bound} (Theorem~\ref{thm:polygon-floor}).
Given also $0<\lambda<\rho$ and $\delta>0$, we can retain
the prescribed prefix, the endpoint zeros and their spacing,
and both upper bounds above, while requiring
\[
r_n>\min\{\rad(P_m),\lambda\}-\delta,\qquad m\le n\le N,
\]
with $r_d=\lambda$ for some $m<d<N$.
This requires a second circle construction. We use it to
obtain the prescribed circles in Theorem~\ref{thm:all-pairs}(iii)
when $a>0$.
\end{itemize}

\subsection*{Relation to earlier work}

The closest results are those of Alfaro--Vigil and
Simon--Totik~\cite[Theorem~1 and Corollary~3]{SimonTotik} recalled above.
In the Simon--Totik extension, the $m$ zeros that remain free can
determine the maximal modulus, so these results do not control $r_N$,
the intermediate radii, or the regularity of the measure.
Theorems~\ref{lem:extension}, \ref{thm:controlled-extension}
and~\ref{thm:polygon-floor} constrain every endpoint zero and control
the intermediate radii and the appended coefficients. 
In exchange, they
place the zeros of $\Phi_N$ only on circles centered at the origin, and
only for large $N$. Accordingly, our
zero-counting conclusions concern the measures $m_s$ and not arbitrary
measures on $\overline\D$, but they
hold for strictly positive weights with the regularity of
Theorem~\ref{thm:all-pairs}(i)--(ii).

The passage from estimates on the appended coefficients to the
regularity of the density relies on known results: the theorem of Nevai
and Totik~\cite{NevaiTotik} (see also \cite{MhaskarSaff,Simon1}) and the
weighted form of Baxter's theorem~\cite[Theorem~5.2.2]{Simon1}.

It is classical that regularity for $\T$ in the sense of
Stahl and Totik~\cite{StahlTotik}, that is,
\[
\lim_{n\to\infty}\|\Phi_n\|_{L^2(\mu)}^{1/n}=1,
\]
implies that every limiting zero distribution has balayage
$m$ onto $\T$; see \cite[Theorems~1.8 and~2.7]{SimonCD}.
Theorem~\ref{thm:norm-balayage} gives a subsequential
version of this implication and shows, in particular, that
confinement of all zeros to a fixed smaller disk forces
the required norm asymptotics along the same subsequence.

A question complementary to ours is when most zeros of $\Phi_n$
approach $\T$. Zaporozhets~\cite[Theorem~1.2]{Zaporozhets}
proved that the proportion of zeros in $|z|\le r$ tends to zero
for every $r<1$ if and only if there are indices $l_n<n$ with
$l_n/n\to1$ and $\log(1/|\alpha_{l_n}|)=o(n)$. This property implies $r_n\to1$, but it is
not necessary for it, since $r_n$ depends only on the outermost zeros and
$r_n\to1$ is compatible with a positive proportion of zeros at the
origin along a subsequence of degrees. For the outermost zeros we obtain a restriction of a different
form on the preceding coefficients; see
Proposition~\ref{prop:coefficient-window} and
Remark~\ref{rem:window-comparison}.

\subsection*{Organization of the paper}

After some preliminaries, we prove Theorem~\ref{lem:extension}
in Section~\ref{sec:extension}. Section~\ref{sec:controlled}
derives upper bounds for the intermediate radii and the
appended Verblunsky coefficients, and Section~\ref{sec:floor} the
additional lower bound
needed for the prescribed circles when $a>0$. In Section~\ref{sec:pairs} we prove
Theorem~\ref{thm:all-pairs} and its two corollaries, treating
the case $a=b$ separately by a direct construction.

The last two sections are largely independent of the
constructions. In Section~\ref{sec:balayage} we establish
the norm asymptotics and the restrictions on limiting zero
distributions, and deduce Theorem~\ref{thm:restrictions}.
Section~\ref{sec:finer} is devoted to the sharp one-step
inequality and the nonuniformity of
\eqref{eq:no-downward-jumps}.

\section{Preliminaries}\label{sec:preliminaries}

For background on OPUC we refer to \cite{Simon1,Simon2}.
If reversal $P^*$ is applied to a polynomial $P$ of degree at most $n$,
the ambient degree $n$ will be specified. For a continuous scalar- or
vector-valued function $f$ on a compact set $K$, write
$\|f\|_K:=\max_{z\in K}|f(z)|$, using the Euclidean norm for vectors.
For disks we abbreviate $\|f\|_r:=\|f\|_{\overline{\D_r}}$. We identify $2\pi$-periodic functions of $t$ with functions
on $\T$ by $z=e^{it}$. In particular, we also write
$\hat g(k)=\int_\T g(t)e^{-ikt}\dm(t)$.
For a function $f$ analytic near the origin, or a formal power series
$f(z)=\sum_{j\ge0}f_jz^j$, we write $[z^j]f:=f_j$ for its Taylor
coefficient of order $j$.

If $P$ is monic and stable, its reversal satisfies $P^*(0)=1$
and is zero-free in $|z|<1/\rad(P)$, with the convention
$1/0=+\infty$. Write $p_k(P)$ for the sum of the $k$th powers
of the zeros of $P$, counted with multiplicity. Taking the
logarithm of
\[
P^*(z)=\prod_{P(\zeta)=0}(1-\bar\zeta z)
\]
and expanding at the origin gives
\begin{equation}\label{eq:log-power-sums}
	\log P^*(z)
	=-\sum_{k=1}^\infty\frac{\overline{p_k(P)}}{k}\,z^k,
	\qquad |z|<1/\rad(P),
\end{equation}
where the logarithm is normalized to vanish at the origin.

We use the monic Szeg\H{o} recurrence
\begin{equation}\label{eq:szego}
 \begin{split}
 \Phi_{n+1}(z)&=z\Phi_n(z)-\overline{\alpha_n}\Phi_n^*(z),\\
 \Phi_{n+1}^*(z)&=\Phi_n^*(z)-\alpha_n z\Phi_n(z).
 \end{split}
\end{equation}
In particular, the \textit{Verblunsky coefficient} is 
\begin{equation} \label{verbcoeff}
\alpha_n=- \overline{\Phi_{n+1}(0)},
\end{equation}
and inverse recursion gives
\begin{equation}\label{eq:inverse}
 \Phi_n(z)=
 \frac{\Phi_{n+1}(z)+\overline{\alpha_n}\Phi_{n+1}^*(z)}
 {(1-|\alpha_n|^2)z}.
\end{equation}
Thus $\Phi_N$ determines all preceding polynomials and the
coefficients $\alpha_0,\ldots,\alpha_{N-1}$. These formulas agree with
\cite[Theorems~1.5.2 and~1.5.4]{Simon1}; see also
\cite[\S18.33(vi)]{DLMF}.
We use Verblunsky's theorem (\cite[Theorem~1.7.11]{Simon1}): every sequence
in $\D^{\N_0}$ is the Verblunsky sequence of a unique nontrivial
probability measure on $\T$.

If $d\mu=w\,dm+d\mu_s$ with $\int\log w\,dm>-\infty$, the \emph{Szeg\H{o}
	function} of $\mu$ is the outer function $D$ in $\D$ with $D(0)>0$ and
$|D|^2=w$ a.e.\ on $\T$. 
By Szeg\H{o}'s theorem,
$\Phi_n^*\to D(0)/D$ locally uniformly on $\D$
\cite[Theorem~2.4.6]{Simon1}.  

Two classical results convert decay of the Verblunsky coefficients into
regularity of the measure. The first is Baxter's theorem for Beurling
weights. A \emph{strong Beurling weight} is a function
$v\colon\Z\to[1,\infty)$ that is even, submultiplicative, and satisfies
$\log v(n)/n\to0$ \cite[Section~5.1]{Simon1}. If $v$ is such a weight
and $\sum_{n\ge0}v(n)|\alpha_n(\mu)|<\infty$, then $d\mu=w\,dm$ with $w$
strictly positive on $\T$ and $\sum_{n\in\Z}v(n)|\hat w(n)|<\infty$
\cite[Theorem~5.2.2, (xii)$\Rightarrow$(ii)]{Simon1}. Let $\omega$ be a
weight function with $\omega(t)=o(t)$. Then $v(n):=e^{\omega(|n|)}$ is
a strong Beurling weight: it is even, $v\ge1$ because $\omega\ge0$, it
is submultiplicative because
$\omega(|n+k|)\le\omega(|n|+|k|)\le\omega(|n|)+\omega(|k|)$, and
$\log v(n)/n=\omega(n)/n\to0$. Hence
\begin{equation}\label{eq:beurling}
 \sum_{n\ge0}e^{\omega(n)}|\alpha_n(\mu)|<\infty
 \qquad\Longrightarrow\qquad
 d\mu=w\,dm\ \text{ with $w$ strictly positive on $\T$ and }w\in A_\omega .
\end{equation}
Applied to the weight functions $\omega(t)=p\log(1+t)$, $p=0,1,2,\ldots$,
this gives
\begin{equation}\label{eq:smooth}
\begin{gathered}
 \sum_{n\ge0}(n+1)^p|\alpha_n(\mu)|<\infty\ \text{ for every integer }p\ge0\\
 \Longrightarrow\qquad
 d\mu=w\,dm\ \text{ with $w$ strictly positive on $\T$ and }w\in C^\infty(\T) .
\end{gathered}
\end{equation}
The second result is the theorem of Nevai and Totik recalled in the
Introduction \cite{NevaiTotik}, \cite[Theorem~7.1.3]{Simon1}: if
$R:=\limsup_n|\alpha_n(\mu)|^{1/n}<1$, then $\mu$ is absolutely
continuous and $1/D$ extends analytically to $\D_{1/R}$. In this case
the density $w$ is continuous and strictly positive, by
\eqref{eq:beurling} with $\omega=0$. Since $|1/D|^2=1/w$ on $\T$, the
function $1/D$ has no zeros on $\T$, and $w=|1/D|^{-2}$ is
real-analytic. Thus
\begin{equation}\label{eq:analytic}
 \limsup_{n\to\infty}|\alpha_n(\mu)|^{1/n}<1
 \qquad\Longrightarrow\qquad
 d\mu=w\,dm\ \text{ with $w$ strictly positive and real-analytic on }\T .
\end{equation}

For later use, write $\varkappa_n=\|\Phi_n\|_{L^2(\mu)}^2$. The norm identity is
\begin{equation}\label{eq:norm}
 \varkappa_{n+1}=(1-|\alpha_n|^2)\varkappa_n,\qquad
 \varkappa_n=\prod_{j=0}^{n-1}(1-|\alpha_j|^2).
\end{equation}
Indeed, $\Phi_{n+1}$ is orthogonal to every polynomial of degree at
most $n$, in particular to $\Phi_n^*$. Taking squared norms in
$z\Phi_n=\Phi_{n+1}+\overline{\alpha_n}\Phi_n^*$ and using
$|z\Phi_n|=|\Phi_n^*|=|\Phi_n|$ on $\T$ gives the first identity.
Iteration from $\varkappa_0=1$ gives the second.
Two elementary consequences will be used repeatedly. First,
\begin{equation}\label{eq:lower}
 |\alpha_n|=\prod_{\Phi_{n+1}(\zeta)=0}|\zeta|
 \le r_{n+1}^{n+1},\qquad
 r_{n+1}\ge|\alpha_n|^{1/(n+1)}.
\end{equation}
Second, for a stable monic polynomial $P$ and $|z|\ge1$,
\begin{equation}\label{eq:factor-comparison}
 |P^*(z)|\le|P(z)|,
\end{equation}
since for each zero $\zeta\in\D$,
\[
 |z-\zeta|^2-|1-\bar\zeta z|^2
 =(|z|^2-1)(1-|\zeta|^2)\ge0.
\]

\begin{remark}
The equality $r_n=0$ holds precisely when
$\alpha_0=\cdots=\alpha_{n-1}=0$. In fact, $r_n=0$ means
$\Phi_n(z)=z^n$, and repeated inverse Szeg\H{o} recursion gives the assertion.
Consequently, after a nonzero coefficient has appeared, radius zero
can be approached but cannot be attained at a later degree.
\end{remark}

\medskip

The moments of a probability measure are
\[
 c_k(\mu)=\int_\T z^k\,d\mu(z),\qquad k\in\Z,
 \qquad c_0=1,\quad c_{-k}=\overline{c_k}.
\]

\begin{lemma}[Equivalent finite data]\label{lem:moments}
For two nontrivial probability measures and an integer $m\ge1$, the
following are equivalent: their moments $c_1,\ldots,c_m$ coincide;
their first $m$ Verblunsky coefficients coincide; their monic
orthogonal polynomials of degree $m$ coincide.
\end{lemma}
\begin{proof}
Write $\Phi_n(z)=z^n+\sum_{i=0}^{n-1}u_i z^i$. Orthogonality to
$1,z,\ldots,z^{n-1}$ gives
\[
 \sum_{i=0}^{n-1}u_i c_{i-j}=-c_{n-j},\qquad 0\le j<n.
\]
The coefficient matrix is positive definite, because the measure has
infinite support, so this system has a unique solution. Its entries
involve only moments of orders between $-n$ and $n$. Equality of the
first $m$ moments therefore gives equality of all polynomials through
degree $m$. Equality of the polynomial of degree $m$ gives equality
of the prefix by \eqref{eq:inverse}, and equality of the prefix gives
equality of those polynomials by \eqref{eq:szego}. Finally,
$\int\Phi_n\,d\mu=0$ determines $c_n$ recursively from
$c_0,\ldots,c_{n-1}$ and the coefficients of $\Phi_n$. This recovers
the first $m$ moments from the prefix.
\end{proof}

\begin{lemma}[Bernstein--Szeg\H{o}]\label{lem:BS}
Let $P$ be stable and monic of degree $N\ge1$. The measure
\begin{equation}\label{eq:BS}
 d\nu_P=C_P|P|^{-2}\,dm=C_P|P^*|^{-2}\,dm,\qquad
 C_P^{-1}=\int_\T|P|^{-2}\dm,
\end{equation}
is a nontrivial probability measure with a strictly positive
real-analytic density. It satisfies
\[
 \Phi_n(z;\nu_P)=z^{n-N}P(z)\quad(n\ge N),\qquad
 \alpha_n(\nu_P)=0\quad(n\ge N).
\]
In particular, $\Phi_N(\,\cdot\,;\nu_P)=P$ and
$C_P=\prod_{j=0}^{N-1}(1-|\alpha_j(\nu_P)|^2)$.
\end{lemma}
\begin{proof}
The polynomial $P^*$ is zero-free in a neighborhood of
$\overline\D$, and $\overline{P(z)}=z^{-N}P^*(z)$ on $\T$.
For $n\ge N$ and $0\le j<n$, the mean value property gives
\[
 \int_\T z^{n-N}P(z)\overline{z^j}\,
       \frac{dm(z)}{|P(z)|^2}
 =\int_\T\frac{z^{n-j}}{P^*(z)}\,dm(z)=0.
\]
Thus $z^{n-N}P$ is the monic orthogonal polynomial of degree $n$.
Its squared norm is $C_P$, and the norm identity gives both the
normalizing product and the zero tail of the coefficients.
\end{proof}

We will also use continuity in a single appended coefficient to stop
a descent at an exact radius or to raise the radius to a prescribed level.

\begin{lemma}[Continuous one-coefficient interpolation]\label{lem:ivt}
	Let $P$ be stable and monic of degree $n\ge1$, and let $\beta\in\D$.
	For $0\le t\le1$, the polynomial
	\[
	p_t(z)=zP(z)-t\overline\beta P^*(z)
	\]
	is stable and monic of degree $n+1$. The function $t\mapsto \rad(p_t)$
	is continuous, with $\rad(p_0)=\rad(P)$, and attains every value between
	$\rad(P)$ and $\rad(p_1)$.
\end{lemma}
\begin{proof}
	On $\T$, $|zP|=|P^*|>t|\beta||P^*|$, so Rouch\'e's theorem puts all
	zeros of $p_t$ in $\D$. Its coefficients depend continuously on $t$,
	and the roots of a monic polynomial of fixed degree are continuous
	as a multiset. Hence their maximal modulus is continuous. The
	remaining assertions follow from $p_0=zP$ and the intermediate value
	theorem. By Lemma~\ref{lem:BS} and \eqref{eq:szego}, this
	interpolation amounts to appending the coefficient $t\beta$ to the
	prefix determined by $P$.
\end{proof}

\section{The circle construction and the exact extension}
\label{sec:extension}

In this section we prove Theorem~\ref{lem:extension}. Its
parts~(i) and~(ii) form an exact finite-extension statement; part~(iii)
provides the analytic estimate used in Section~\ref{sec:controlled} to
control the intermediate radii and the appended Verblunsky coefficients.

If only parts~(i) and~(ii) of Theorem~\ref{lem:extension} are needed,
one may fix $b_*=(1+\max\{\rad(P_m),\rho\})/2$ and $\eta=1$,
so the constants depend on $P_m$ and $\rho$ only.
For the zero prefix, $P_m(z)=z^m$, one can simply take
$Q_N(z)=z^N-\rho^N$. Indeed, $|Q_N^*(z)-1|\le(\rho/b_*)^N$ for $|z|\le1/b_*$.

\begin{remark}[The condition on $b_*$]\label{rem:S-condition}
	In terms of $S=1/b_*$, the condition \eqref{eq:b-condition} on $b_*$
	reads $1<S<\min\{1/\rad(P_m),1/\rho\}$. This restriction on the disk
	$\overline{\D_S}$ in part~(iii) is essentially necessary, for two
	reasons. First, if $Q$ is a monic polynomial of degree $N>m$ with
	all its zeros on $\T_\rho$, the coefficient of $z^N$ in $Q^*-P_m^*$
	has modulus $\rho^N$, and Cauchy's coefficient estimate gives
	\[
	\max_{|z|\le S}|Q^*(z)-P_m^*(z)|\ge(\rho S)^N .
	\]
	Thus an error smaller than $1$ requires $S<1/\rho$. Second, if $\rad(P_m)>\rho$
	and $1/\rad(P_m)<S<1/\rho$, then $P_m^*$ has a zero in $\D_S$,
	whereas $Q^*$ is zero-free in $\D_{1/\rho}\supset\D_S$ for every
	$Q$ as above, and Hurwitz's theorem shows that the error on
	$\overline{\D_S}$ cannot be made arbitrarily small.
	
		It remains to consider $S=1/\rad(P_m)$ when $\rad(P_m)>\rho$.
	Part~(iii) still holds at this boundary; see
	Remark~\ref{rem:boundary}. The strict upper bound in
	Theorem~\ref{thm:controlled-extension}, on the other hand, includes
	degree $m$ and requires $b_*>\rad(P_m)$.
\end{remark}

\subsection{The circle construction}\label{sec:circle}

Assume initially that only $\rho\in(0,1)$ is fixed. For a real,
continuous, $2\pi$-periodic function $v$ and $N\ge1$, put
\begin{equation}\label{eq:QNa}
	Q_{N,v}(z):=\prod_{j=0}^{N-1}\bigl(z-\rho e^{i\theta_j}\bigr),
	\qquad \theta_j:=t_j+\frac{v(t_j)}N,
	\qquad t_j:=\frac{2\pi j}N .
\end{equation}
Thus the zeros of $Q_{N,v}$ are the vertices $\rho e^{it_j}$ of a regular
$N$-gon on $\T_\rho$, with their arguments displaced by $v(t_j)/N$. We
call $v$ the \emph{displacement profile}, or simply the \emph{profile},
of the family $(Q_{N,v})_{N\ge1}$. The zero profile gives
$Q_{N,0}(z)=z^N-\rho^N$.

All zeros of $Q_{N,v}$ have
modulus $\rho$, so $Q_{N,v}$ is stable, and
$Q_{N,v}^*(z)=\prod_{j}(1-\rho e^{-i\theta_j}z)$ is zero-free in
$\D_{1/\rho}$, with $Q_{N,v}^*(0)=1$. Let
\[
G(z,t):=\log\bigl(1-\rho ze^{-it}\bigr)= -\sum_{k\ge1} \frac{e^{-ikt}}{k}\,  (\rho z)^k,\qquad z\in\D_{1/\rho},\ t\in\R,
\]
with $G(0,t)=0$. Then
\begin{equation}\label{eq:logQstar-sum}
	\log Q_{N,v}^*(z):=\sum_{j=0}^{N-1}G(z,\theta_j) .
\end{equation}
This logarithm vanishes at the origin. On the unperturbed grid the
product is $Q_{N,0}^*(z)=1-(\rho z)^N$. The first variation of its
logarithm under the displacements $v(t_j)/N$ is a Riemann sum for the
integral below.
\begin{lemma}[The circle construction]
	\label{lem:reversed-limit}
	Let $v$ be a real $2\pi$-periodic function of class $C^1$. Define
	\begin{equation}\label{eq:Ev}
		\mathcal E_v(z):=\int_\T v(t)\,\partial_tG(z,t)\dm(t)
		=i\sum_{k\ge1}\rho^k\,\hat v(k)\,z^k,
		\qquad z\in\D_{1/\rho} .
	\end{equation}
	Then the following assertions hold.
	\begin{enumerate}[label=\textup{(\alph*)},leftmargin=2.2em]
		\item The map $v\mapsto\mathcal E_v$ is real-linear,
		and $\mathcal E_v$ is analytic in $\D_{1/\rho}$.
		
		\item
		For every $0<S<1/\rho$,
		\begin{equation}\label{eq:reversed-limit}
			\bigl\|\log Q_{N,v}^*-\mathcal E_v\bigr\|_S\le\frac AN,
			\qquad
			A:=L_2\bigl(1+\pi\|v\|_\T+\tfrac12\|v\|_\T^2\bigr)
			+\pi L_1\|v'\|_\T ,
		\end{equation}
		where $L_1:=\rho S/(1-\rho S)$ and $L_2:=\rho S/(1-\rho S)^2$. In
		particular, $Q_{N,v}^*\to e^{\mathcal E_v}$ uniformly on
		$\overline{\D_S}$, with convergence uniform over every family bounded in $C^1$.
		\item
		If $N>\|v'\|_\T$, then the zeros of $Q_{N,v}$
		are simple, and their arguments $\theta_j$ in \eqref{eq:QNa}
		satisfy \eqref{eq:mesh} with $V=\|v\|_\T$ and $C=\|v'\|_\T$.
	\end{enumerate}
\end{lemma}
\begin{proof}
	(a) On $|z|\le S<1/\rho$, the logarithmic series gives
$\partial_tG(z,t)=i\sum_{k\ge1}(\rho z)^ke^{-ikt}$, uniformly in $z$
and $t$. Integration against $v$ gives \eqref{eq:Ev}, including
analyticity and real-linearity.

(b) Put $x:=\rho S<1$, and fix $z$ with $|z|\le S$. The series for
	$\partial_tG$ in part (a) and its termwise derivative give
	\begin{equation}\label{eq:G-derivatives}
		|\partial_tG(z,t)|\le\sum_{k\ge1}x^k=\frac{x}{1-x}=L_1,
		\qquad
		|\partial_t^2G(z,t)|\le\sum_{k\ge1}kx^k=\frac{x}{(1-x)^2}=L_2 .
	\end{equation}
	Since $|\theta_j-t_j|\le\|v\|_\T/N$, Taylor's formula in the real
	variable $t$ gives
	\begin{equation}\label{eq:logQstar-three}
		\log Q_{N,v}^*(z)
		=\sum_{j=0}^{N-1}G(z,t_j)
		+\frac1N\sum_{j=0}^{N-1}v(t_j)\,\partial_tG(z,t_j)
		+R,
		\qquad |R|\le\frac{\|v\|_\T^2L_2}{2N}.
	\end{equation}
	The first sum equals $	\log Q_{N,0}^*(z)
	=\log(1-(\rho z)^N)$; its modulus is at
most $x^N/(1-x)\le L_2/N$, where $Nx^N\le\sum_{k=1}^Nx^k\le x/(1-x)$.
For a complex-valued, $2\pi$-periodic function
	$h$ of class $C^1$,
	\begin{equation}\label{eq:riemann-error}
		\left|\frac1N\sum_{j=0}^{N-1}h(t_j)-\int_\T h\dm\right|
		\le\frac\pi N\,\|h'\|_\T ,
	\end{equation}
	as one sees by integrating $|h(t)-h(t_j)|\le\|h'\|_\T(t-t_j)$ over
	each interval $[t_j,t_{j+1}]$. For $h(t):=v(t)\,\partial_tG(z,t)$ we
	have $\|h'\|_\T\le\|v'\|_\T L_1+\|v\|_\T L_2$ by
	\eqref{eq:G-derivatives}, and $\int_\T h\dm=\mathcal E_v(z)$ by
	\eqref{eq:Ev}. Inserting the two estimates into
	\eqref{eq:logQstar-three} gives \eqref{eq:reversed-limit}.
	For the assertion about exponentials, observe that
	$\|\mathcal E_v\|_S\le L_1\|v\|_\T$. Hence
	\[
	\|Q_{N,v}^*-e^{\mathcal E_v}\|_S
	\le e^{L_1\|v\|_\T}(e^{A/N}-1).
	\]
	
	(c) The function $g(t):=t+v(t)/N$ satisfies
	$1-\|v'\|_\T/N\le g'\le1+\|v'\|_\T/N$ and $g(t+2\pi)=g(t)+2\pi$. If
	$N>\|v'\|_\T$, it is strictly increasing, so
	\[
	\theta_0<\theta_1<\cdots<\theta_{N-1}<\theta_N:=g(2\pi)=\theta_0+2\pi,
	\]
	and the zeros $\rho e^{i\theta_j}$, $0\le j<N$, are distinct. The
	first estimate in \eqref{eq:mesh} follows from $|\theta_j-t_j|=|v(t_j)|/N$, and
	the second follows from the mean value theorem on
	$[t_j,t_{j+1}]$, $0\le j<N$.
\end{proof}

\begin{remark}[Potential-theoretic interpretation]\label{rem:potential}
	Let $v$ be as in Lemma~\ref{lem:reversed-limit}, let $\tau_N$
	be the normalized zero-counting measure of $Q_{N,v}$, and put
	$\sigma_N:=N(\tau_N-m_\rho)$. A displacement of the zeros by
	$O(1/N)$ does not affect the limit of $\tau_N$, which is $m_\rho$, but
	the first-order correction can be read off against smooth test functions: for every
	$2\pi$-periodic $\phi\in C^2(\R)$,
	\[
	\int\phi(\arg\zeta)\,d\sigma_N(\zeta)
	=\sum_{j=0}^{N-1}\phi\bigl(t_j+v(t_j)/N\bigr)-N\int_\T\phi\dm
	\longrightarrow\int_\T\phi'\,v\dm=-\int_\T\phi\,v'\dm .
	\]
	Here the trapezoidal rule for the unperturbed grid has error
 $O(N^{-2})$ for a $C^2$ test function, and Taylor expansion in the
 displacement gives the Riemann sum for $\int_\T\phi'v\dm$.
 Thus $\sigma_N$ converges on these test functions to the measure
	$-v'(t)\,dm(t)$ on $\T_\rho$, although $\|\sigma_N\|_{\mathrm{TV}}=2N$. On $\T$, the logarithmic
potential of $m_\rho$ is zero by the mean value property. Hence
$-\log|Q_{N,v}^*|$ there is the potential
$\int\log(1/|z-\zeta|)\,d\sigma_N(\zeta)$. Its limit
$-\Real\mathcal E_v$ is the potential of $-v'(t)\,dm(t)$ on
$\T_\rho$, since the kernel is smooth in $t$ for $z\in\T$. 

Thus the limiting zero distribution $m_\rho$ is independent
of the profile, whereas its first-order correction determines
the limiting log-weight. The restrictions on the limiting
zero distribution itself will be considered in
Section~\ref{sec:balayage}.
\end{remark}

Let $E$ be a function analytic in a neighborhood of $\overline{\D_{1/\rho}}$,
with $E(0)=0$; define
\begin{equation}\label{eq:vE}
	v_E(t):=2\Imag E\bigl(e^{it}/\rho\bigr),\qquad t\in\R .
\end{equation}
This is a real-valued, real-analytic, $2\pi$-periodic function, and
$E\mapsto v_E$ is real-linear. If $E(z)=\sum_{k\ge1}E_kz^k$, then
$v_E(t)=-i\sum_{k\ge1}\rho^{-k}\bigl(E_ke^{ikt}-\overline{E_k}e^{-ikt}\bigr)$,
so $\hat v_E(k)=-i\rho^{-k}E_k$ for $k\ge1$. Formula~\eqref{eq:Ev} now gives
\begin{equation}\label{eq:Dsharp-FH}
 \mathcal E_{v_E}(z)=\sum_{k\ge1}E_kz^k=E(z).
\end{equation}
Hence $Q_{N,v_E}^*\to e^E$ uniformly on $\overline{\D_S}$ for every
$0<S<1/\rho$; that is, $v_E$ is a profile for which the reversed
polynomials have the prescribed limit $e^E$. If $E$ is a polynomial
of degree at most $d$, then $v_E$ is a trigonometric polynomial of
degree at most $d$ with zero mean.

\medskip

In the rest of this section, $P_m$, $\rho$, $b_*$, and $\eta$ are fixed
as in Theorem~\ref{lem:extension}, and
\begin{equation}\label{eq:S-condition}
	S:=1/b_*,\qquad\text{so that}\qquad
	1<S<\min\{1/\rad(P_m),1/\rho\}.
\end{equation}

\subsection{Reduction to a moment problem}
\label{sec:ideas}

If $Q$ is a monic polynomial of degree $N$ with all zeros on
$\T_\rho$, it is stable, so $\Phi_N(\,\cdot\,;\nu_Q)=Q$ by
Lemma~\ref{lem:BS}. Since also $\Phi_m(\,\cdot\,;\nu_{P_m})=P_m$,
Lemma~\ref{lem:moments} shows that the remaining requirement in
\eqref{eq:requirement1}, $\Phi_m(\,\cdot\,;\nu_Q)=P_m$, holds if and
only if $\nu_Q$ and $\nu_{P_m}$ have the same first $m$ moments. We
write these $m$ complex conditions as $2m$ real ones. Put
\begin{equation}\label{eq:X}
	\vec X(\theta):=(\cos\theta,\sin\theta,\ldots,\cos m\theta,\sin m\theta)
	\in\R^{2m}.
\end{equation}
We write $u_i$ for the components of a vector $\vec u$,
$\overline B(\vec x,r)$ for the closed Euclidean ball, and use
Euclidean operator norms for matrices. In particular, $|\vec X|=\sqrt m$.
For a probability measure $\sigma$ on $\T$, define its moment vector by
\begin{equation}\label{eq:Mom}
	\Mom(\sigma):=\int_\T\vec X\,d\sigma\in\R^{2m},
	\qquad\text{so that}\qquad
	c_k(\sigma)=\Mom(\sigma)_{2k-1}+i\,\Mom(\sigma)_{2k},\quad 1\le k\le m .
\end{equation}
Orthogonality of the sines and cosines gives, for $\vec u\in\R^{2m}$,
\begin{equation}\label{eq:nonconstant}
 \int_\T(\vec u\cdot\vec X)\dm=0,\qquad
 \int_\T(\vec u\cdot\vec X)^2\dm=\tfrac12|\vec u|^2 .
\end{equation}
With this notation, the two analytic requirements on $Q_N$ are
\[
 \Mom(\nu_{Q_N})=\Mom(\nu_{P_m}),\qquad
 \|Q_N^*-P_m^*\|_S<\eta .
\]

\subsection{Two tools for the moment equations}
\label{sec:tools}

For a continuous real function $g$ on $\T$, let
\[
d\mu_g:=\frac{e^g\dm}{\int_\T e^g\dm}.
\]
Thus $\mu_g$ is a probability measure with a continuous, strictly
positive density. By
\eqref{eq:BS}, for every stable monic polynomial $Q$,
\begin{equation}\label{eq:BS-N}
	\nu_Q=\mu_{f_Q},\qquad
	f_Q(\theta):=-\log|Q(e^{i\theta})|^2=-2\Real\log Q^*(e^{i\theta}).
\end{equation}
We call $f_Q$ the \emph{log-weight} of $Q$.

For continuous $\vec\psi\colon\T\to\R^k$ write
\[
 \langle\vec\psi\rangle_g:=\int_\T\vec\psi\,d\mu_g .
\]
In particular, $\Mom(\mu_g)=\langle\vec X\rangle_g$.

\begin{lemma}
	\label{lem:means}
	Let $g$ and $h$ be continuous real functions on $\T$.
	\begin{enumerate}[label=\textup{(\alph*)},leftmargin=2.2em]
\item For every continuous $\vec\psi\colon\T\to\R^k$,
\begin{equation}\label{eq:means-stability}
	\bigl|\langle\vec\psi\rangle_g-\langle\vec\psi\rangle_h\bigr|
	\le\bigl(e^{2\|g-h\|_\T}-1\bigr)\,\|\vec\psi\|_\T .
\end{equation}

		\item The map
		$\vec s\mapsto\langle\vec X\rangle_{g+\vec s\cdot\vec X}$ is of
		class $C^1$ on $\R^{2m}$; it is the gradient of
		$\vec s\mapsto\log\int_\T e^{g+\vec s\cdot\vec X}\dm$. Its
		derivative at $\vec s$ is the covariance matrix
		\begin{equation}\label{eq:covariance}
			\Cov_{\sigma}(\vec X):=\int_\T
			\bigl(\vec X-\Mom(\sigma)\bigr)\bigl(\vec X-\Mom(\sigma)\bigr)^{\!\top}d\sigma,
			\qquad\sigma=\mu_{g+\vec s\cdot\vec X},
		\end{equation}
		which is positive definite.
	\end{enumerate}
\end{lemma}
\begin{proof}
(a) If $\delta=\|g-h\|_\T$, then
$d\mu_g/d\mu_h=e^{g-h}/\langle e^{g-h}\rangle_h$ lies between
$e^{-2\delta}$ and $e^{2\delta}$. Integrating $\vec\psi$ against
$(d\mu_g/d\mu_h-1)d\mu_h$ gives \eqref{eq:means-stability}.

(b) Differentiating $\log\int_\T e^{g+\vec s\cdot\vec X}\dm$ once
gives $\langle\vec X\rangle_{g+\vec s\cdot\vec X}$. A second
differentiation gives the entries
$\int X_iX_j\,d\sigma-\int X_i\,d\sigma\int X_j\,d\sigma$ of
\eqref{eq:covariance}. Both differentiations are justified by uniform
bounds on compact sets of parameters. The quadratic form in direction
$\vec u$ is the variance of $\vec u\cdot\vec X$ under $\sigma$. If it
vanishes, $\vec u\cdot\vec X$ is constant on $\T$, since $\sigma$ has
full support. By \eqref{eq:nonconstant} the constant is zero and
$\vec u=\vec0$.
\end{proof}

We also need the persistence of a solution under a uniform perturbation
of the moment map. 
\begin{lemma}
	\label{lem:matching}
	Let $\vec\Psi_0$ be a $C^1$ map from a neighborhood of
	$\vec a_0\in\R^k$ into $\R^k$, suppose that its derivative
	$J:=D\vec\Psi_0(\vec a_0)$ at $\vec a_0$ is invertible, and put
	$c:=1/(2\|J^{-1}\|)$. There is $r_*>0$ with the following property.
	If $0<r\le r_*$, and $\vec\Psi\colon\overline B\to\R^k$ is a
	continuous map on $\overline B:=\overline B(\vec a_0,r)$ with
	\begin{equation}\label{eq:matching-B}
		\sup_{\vec a\in\overline B}|\vec\Psi(\vec a)-\vec\Psi_0(\vec a)|\le cr ,
	\end{equation}
	then the equation $\vec\Psi(\vec a)=\vec\Psi_0(\vec a_0)$ has a
	solution in $\overline B$, and every solution
	$\vec a\in\overline B$ satisfies
	\begin{equation}\label{eq:matching-error}
		|\vec a-\vec a_0|
		\le2\,\|J^{-1}\|\,
		\sup_{\overline B}|\vec\Psi-\vec\Psi_0| .
	\end{equation}
\end{lemma}
\begin{proof}
For $J=D\vec\Psi_0(\vec a_0)$, choose $r_*>0$ so that the closed ball
of radius $r_*$ lies in the domain of $\vec\Psi_0$ and
\begin{equation}\label{eq:matching-C}
 \|I-J^{-1}D\vec\Psi_0(\vec a)\|\le\tfrac12
 \qquad (|\vec a-\vec a_0|\le r_*).
\end{equation}
On $\overline B$ put
$\vec T(\vec a)=\vec a-J^{-1}(\vec\Psi(\vec a)-\vec\Psi_0(\vec a_0))$.
Integrating \eqref{eq:matching-C} along the segment from $\vec a_0$ to
$\vec a$ and adding the perturbation gives
\begin{equation}\label{eq:matching-A}
 |\vec T(\vec a)-\vec a_0|
 \le \tfrac12|\vec a-\vec a_0|
       +\|J^{-1}\|\sup_{\overline B}|\vec\Psi-\vec\Psi_0|\le r .
\end{equation}
The last inequality is \eqref{eq:matching-B}. Brouwer's theorem
\cite{Zeidler} gives a fixed point of $\vec T$ in $\overline B$.
At a fixed point $\vec\Psi(\vec a)=\vec\Psi_0(\vec a_0)$, and the first
inequality in \eqref{eq:matching-A} gives \eqref{eq:matching-error}
for every such solution.
\end{proof}

\subsection{Proof of Theorem~\ref{lem:extension}}\label{sec:proof}

Let $\ell=\log P_m^*$ in $\D_{1/\rad(P_m)}$, with $\ell(0)=0$. To
vary the first $m$ complex moments, introduce $2m$ real parameters
$\vec\lambda$ and put
\begin{equation}\label{eq:U}
	U_{\vec\lambda}(z):=\frac12\sum_{k=1}^m
	(\lambda_{2k-1}-i\lambda_{2k})z^k,
	\qquad\text{so that}\qquad
	2\Real U_{\vec\lambda}(e^{i\theta})=\vec\lambda\cdot\vec X(\theta).
\end{equation}
The corresponding log-weight on $\T$ is
\[
 f_{\vec\lambda}(\theta)
 :=-2\Real(\ell-U_{\vec\lambda})(e^{i\theta})
 =f_{P_m}(\theta)+\vec\lambda\cdot\vec X(\theta).
\]
Since $\mu_{f_{P_m}}=\nu_{P_m}$, the corresponding moment map $\mathcal M\colon\R^{2m}\to\R^{2m}$ is
\[
\mathcal M(\vec\lambda)
:=\Mom(\mu_{f_{\vec\lambda}})
=\langle\vec X\rangle_{f_{\vec\lambda}}
=\frac{\displaystyle\int_\T \vec X\,
	e^{\vec\lambda\cdot\vec X}\,d\nu_{P_m}}
{\displaystyle\int_\T
	e^{\vec\lambda\cdot\vec X}\,d\nu_{P_m}} .
\]

By
Lemma~\ref{lem:means}(b), $\mathcal M$ is of class $C^1$ on $\R^{2m}$,
and
\begin{equation}\label{eq:target}
	\mathcal M(\vec0)=\Mom(\nu_{P_m})=:\vec q,
	\qquad
	J:=D\mathcal M(\vec0)=\Cov_{\nu_{P_m}}(\vec X)
	\quad\text{is positive definite.}
\end{equation}
Let $r_*>0$ and $c=1/(2\|J^{-1}\|)$ be the constants of
Lemma~\ref{lem:matching} for $\vec\Psi_0=\mathcal M$ and
$\vec a_0=\vec0$.

The profile \eqref{eq:vE} uses values on $|z|=1/\rho$. When
$\rho\le\rad(P_m)$, the closed disk of this radius contains a zero of
$P_m^*$, so we cannot use $\ell$ there. On the smaller disk
$|z|\le S$ of \eqref{eq:S-condition}, its Taylor polynomials converge
uniformly to $\ell$. We use one of them to define the profile and
retain $\ell$ in the target moment map.

Fix $\tau>0$ with $\|P_m^*\|_S\,(e^\tau-1)<\eta$. By the
Cauchy--Schwarz inequality,
$\|U_{\vec\lambda}\|_S\le\frac12\sqrt m\,S^m|\vec\lambda|$.
Writing $\ell_d$ for the Taylor polynomial of $\ell$ through degree $d$, choose,
in the order indicated,
\begin{equation}\label{eq:choices}
	\begin{aligned}
		&r\in(0,r_*]&&\text{with}\quad \tfrac12\sqrt m\,S^m\,r\le\tau/3,\\
		&\delta>0&&\text{with}\quad \sqrt m\,\bigl(e^{2\delta}-1\bigr)\le cr,\\
		&d\ge1&&\text{with}\quad
		\|\ell_d-\ell\|_S\le\min\{\tau/3,\delta/4\},
	\end{aligned}
\end{equation}
and let $\mathcal B:=\overline B(\vec0,r)\subset\R^{2m}$.

For $\vec\lambda\in\mathcal B$ put
\begin{equation}\label{eq:profile}
	E_{\vec\lambda}:=\ell_d-U_{\vec\lambda},
	\qquad
	v_{\vec\lambda}:=v_{E_{\vec\lambda}}=v_{\ell_d}-v_{U_{\vec\lambda}},
	\qquad
	Q_{N,\vec\lambda}:=Q_{N,v_{\vec\lambda}},
\end{equation}
in the notation of \eqref{eq:vE} and \eqref{eq:QNa}. The truncation degree $d$ is now fixed, independently of $N$.
The parameters $\vec\lambda$ affect only the Fourier modes
of orders $1,\ldots,m$ of the profile and will be used to
match the first $m$ complex moments. The profile
$v_{\vec\lambda}$ is a real trigonometric polynomial that depends
affinely on $\vec\lambda$, so
\[
V:=\sup_{\vec\lambda\in\mathcal B}\|v_{\vec\lambda}\|_\T<\infty,
\qquad
C:=\sup_{\vec\lambda\in\mathcal B}\|v_{\vec\lambda}'\|_\T<\infty .
\]
Let $A$ be the constant in \eqref{eq:reversed-limit} with
$\|v\|_\T$ and $\|v'\|_\T$ replaced by $V$ and $C$. Since
$\mathcal E_{v_{\vec\lambda}}=E_{\vec\lambda}$ by \eqref{eq:Dsharp-FH},
Lemma~\ref{lem:reversed-limit}(b) gives
\begin{equation}\label{eq:conv0}
	\bigl\|\log Q_{N,\vec\lambda}^*-E_{\vec\lambda}\bigr\|_S\le\frac AN
	\qquad(N\ge1,\ \vec\lambda\in\mathcal B).
\end{equation}
Let $f_{N,\vec\lambda}=-2\Real\log Q_{N,\vec\lambda}^*(e^{i\theta})$ be
the log-weight of $Q_{N,\vec\lambda}$, as in \eqref{eq:BS-N}, and let
\[
\mathcal M_N(\vec\lambda):=\Mom(\nu_{Q_{N,\vec\lambda}})
=\langle\vec X\rangle_{f_{N,\vec\lambda}}
\]
be the moment map of the family $Q_{N,\vec\lambda}$. Since $S>1$, and
since
$f_{N,\vec\lambda}-f_{\vec\lambda}
=-2\Real\bigl[(\log Q_{N,\vec\lambda}^*-E_{\vec\lambda})+(\ell_d-\ell)\bigr]$
on $\T$, \eqref{eq:conv0} and \eqref{eq:choices} give
\begin{equation}\label{eq:conv1}
	\|f_{N,\vec\lambda}-f_{\vec\lambda}\|_\T
	\le\frac{2A}N+\frac\delta2
	\qquad(N\ge1,\ \vec\lambda\in\mathcal B).
\end{equation}

Let $N_0$ be an integer with
\begin{equation}\label{eq:N0}
	N_0>\max\{m,C\}
	\qquad\text{and}\qquad
	\frac A{N_0}\le\min\{\tau/3,\delta/4\},
\end{equation}
and let $N\ge N_0$. By \eqref{eq:conv1},
$\|f_{N,\vec\lambda}-f_{\vec\lambda}\|_\T\le\delta$ on $\mathcal B$,
so Lemma~\ref{lem:means}(a), with $\vec\psi=\vec X$ and
$\|\vec X\|_\T=\sqrt m$, and \eqref{eq:choices} give
\[
\sup_{\vec\lambda\in\mathcal B}
|\mathcal M_N(\vec\lambda)-\mathcal M(\vec\lambda)|
\le\sqrt m\,\bigl(e^{2\delta}-1\bigr)\le cr .
\]
The map $\mathcal M_N$ is continuous on $\mathcal B$: the zeros of
$Q_{N,\vec\lambda}$ depend continuously on $\vec\lambda$ and stay on
$|z|=\rho$, so $\vec\lambda\mapsto f_{N,\vec\lambda}$ is continuous in
$\|\cdot\|_\T$, and Lemma~\ref{lem:means}(a) applies. By
Lemma~\ref{lem:matching} with $\vec\Psi=\mathcal M_N$, there is
\begin{equation}\label{eq:exact-match}
	\vec\lambda_N\in\mathcal B
	\qquad\text{with}\qquad
	\mathcal M_N(\vec\lambda_N)=\mathcal M(\vec0)=\vec q .
\end{equation}
Set $Q_N=Q_{N,\vec\lambda_N}$. Equality of the moment vectors in
\eqref{eq:exact-match} gives $\Phi_m(\,\cdot\,;\nu_{Q_N})=P_m$ by
Lemma~\ref{lem:moments}, and Lemma~\ref{lem:BS} gives
$\Phi_N(\,\cdot\,;\nu_{Q_N})=Q_N$.
By \eqref{eq:conv0}, \eqref{eq:N0}, \eqref{eq:choices}, and
$|\vec\lambda_N|\le r$,
\[
\bigl\|\log Q_N^*-\ell\bigr\|_S
\le\bigl\|\log Q_{N,\vec\lambda_N}^*-E_{\vec\lambda_N}\bigr\|_S
+\|\ell_d-\ell\|_S+\|U_{\vec\lambda_N}\|_S
\le\frac\tau3+\frac\tau3+\frac\tau3=\tau .
\]
Since $Q_N^*-P_m^*=P_m^*\,(e^{\log Q_N^*-\ell}-1)$ on
$\overline{\D_S}$,
\[
\|Q_N^*-P_m^*\|_S\le\|P_m^*\|_S\,(e^\tau-1)<\eta ,
\]
which is part~(iii). Finally,
$\|v_{\vec\lambda_N}\|_\T\le V$, $\|v_{\vec\lambda_N}'\|_\T\le C$, and
$N>C$, so Lemma~\ref{lem:reversed-limit}(c) gives part~(i).

\medskip
All constants depend only on $P_m$, $\rho$, $b_*$, and $\eta$. \qed
\begin{remark}[Dependence on the data]\label{rem:threshold}
	The truncation degree $d$ in \eqref{eq:choices} is one of the
	parameters that determine the constants $N_0$, $V$, and $C$. The role of $d$ depends
	on the position of $\rho$ relative to $\rad(P_m)$.
	
	\emph{The case $\rho>\rad(P_m)$.} No truncation is needed: $\ell$ is
	analytic in a neighborhood of $\overline{\D_{1/\rho}}$, and
	\eqref{eq:vE} applies to $E_{\vec\lambda}:=\ell-U_{\vec\lambda}$
	itself. 
		For the matching step, take $r=r_*$ and apply
	Lemma~\ref{lem:reversed-limit}(b) on $\overline\D$; uniformly on the
	parameter ball, the log-weight error is $O(1/N)$, so
	\eqref{eq:means-stability} and Lemma~\ref{lem:matching} apply.
	For every
	sufficiently large $N$ it gives a solution $\vec\lambda_N$ of the
	moment equations, and $|\vec\lambda_N|=O(1/N)$ by
	\eqref{eq:matching-error}. This choice does not involve $b_*$ or
	$\eta$. Applying Lemma~\ref{lem:reversed-limit}(b) on
	$\overline{\D_{1/b_*}}$ to the same profiles gives
	\[
	\|Q_N^*-P_m^*\|_{1/b_*}=O(1/N)\qquad\text{for every }\rho<b_*<1 .
	\]
	Thus a single sequence $(Q_N)$, with mesh constants that depend only
	on $P_m$ and $\rho$, serves all $b_*$ and all tolerances; only the
	implied constant depends on $b_*$.
	
	\emph{The case $\rho\le\rad(P_m)$.}
	If $\rho<\rad(P_m)$, uniform convergence to $P_m^*$ on
	$\overline{\D_{1/b_*}}$ is impossible for
	$\rho<b_*<\rad(P_m)$, by Remark~\ref{rem:S-condition}.
	For the admissible radii $b_*>\rad(P_m)$, the truncation
	degree in our construction is tied to the tolerance. Indeed, for a
	fixed $d$, compactness of $\mathcal B$ and \eqref{eq:conv0} show
	that every limit point of $(Q_N^*)$ in $\|\cdot\|_S$ has the form
	$\exp(\ell_d-U_{\vec\lambda})$ with $\vec\lambda\in\mathcal B$. 
	Such a function is entire and has no zeros in $\C$, whereas $P_m^*$
	is a polynomial. By the identity theorem, the two cannot coincide on
	$\D_S$ unless $P_m^*\equiv1$, that is, $P_m(z)=z^m$. By compactness
	of $\mathcal B$, the distance in $\|\cdot\|_S$ from $P_m^*$ to these
	functions is then positive. Hence $d$ must increase as
	$\eta\downarrow0$, and the constants may grow with it. If $\rho<\rad(P_m)$,
	the profile $v_{\ell_d}(t)=2\Imag\ell_d(e^{it}/\rho)$ in
	\eqref{eq:profile} is evaluated on the circle $|z|=1/\rho$, which
	lies outside the disk of convergence of $\ell$, and
	$\|v_{\ell_d}\|_\T$ may grow geometrically with $d$; this enters
	$V$, $C$, and the threshold \eqref{eq:N0}. We make no claim about the
	smallest degree for which the conclusion of
	Theorem~\ref{lem:extension} holds.
\end{remark}

\begin{remark}[The boundary case $b_*=\rad(P_m)>\rho$]\label{rem:boundary}
	Part~(iii) of Theorem~\ref{lem:extension} still holds for
	$S=1/b_*=1/\rad(P_m)$ when $\rad(P_m)>\rho$. Indeed, put
	$\ell_\gamma(z):=\ell(\gamma z)$ for $0<\gamma<1$. Then $\ell_\gamma$
	is analytic near $\overline{\D_S}$, and as $\gamma\uparrow1$,
	\[
	\ell_\gamma\longrightarrow\ell\quad\text{uniformly on }\T,
	\qquad
	e^{\ell_\gamma}=P_m^*(\gamma\,\cdot)\longrightarrow P_m^*
	\quad\text{uniformly on }\overline{\D_S}.
	\]
	Choose $\tau,r,\delta$ as in \eqref{eq:choices}, with
	$\|P_m^*\|_S(e^\tau-1)<\eta/2$. Choose $\gamma$ so that the two errors
	above are less than $\delta/8$ and $\eta/2$, respectively. A Taylor
	polynomial $H$ of $\ell_\gamma$ with
	$\|H-\ell_\gamma\|_S<\min\{\tau/3,\delta/8\}$ then satisfies
	$\|H-\ell\|_\T<\delta/4$. Thus $H$ can replace $\ell_d$ in the profile
	\eqref{eq:profile} without changing the target moments. The same
	estimates give $\|\log Q_N^*-\ell_\gamma\|_S\le\tau$. Since
	$\|e^{\ell_\gamma}\|_S\le\|P_m^*\|_S$, this yields
	$\|Q_N^*-e^{\ell_\gamma}\|_S<\eta/2$ and hence
	$\|Q_N^*-P_m^*\|_S<\eta$.
\end{remark}

\begin{remark}[Oscillation without regularity]\label{rem:elementary}
	Parts (i) and (ii) of Theorem~\ref{lem:extension} already give, after
	any finite prefix, a measure with $\liminf r_n=0$ and $\limsup r_n=1$.
	For $k\ge2$, apply the theorem to the current prefix with $\rho=1/k$ and
	an endpoint degree $n_k$ larger than the current degree (for an empty
	prefix, first set $\alpha_0=0$), keep the coefficients of index less
	than $n_k$, and append $\alpha_{n_k}=1/2$. The resulting measure
	satisfies
	\[
	r_{n_k}=\frac1k,\qquad
	1>r_{n_k+1}\ge|\alpha_{n_k}|^{1/(n_k+1)}=2^{-1/(n_k+1)},
	\]
	where the inequality is \eqref{eq:lower}. This construction gives no
	control over the measure: since $\alpha_n\not\to0$, Rakhmanov's Theorem
	(see \cite[Corollary~9.1.11 and Theorem~9.2.8]{Simon2}) shows that the
	absolutely continuous part of $\mu$ cannot have a density that is
	positive a.e.\ with respect to $dm$. The remaining cases of
	Theorem~\ref{thm:all-pairs} and the regularity of the measure require
	control of all intermediate radii and of the size of the appended
	coefficients; this is the purpose of
	Sections~\ref{sec:controlled}--\ref{sec:pairs}.
\end{remark}

\section{Upper bounds from analytic approximation}
\label{sec:controlled}

To estimate the intermediate radii, sum the second recurrence in
\eqref{eq:szego} over $m\le j<N$. This gives
\begin{equation} \label{eq:reversed-sum}
	Q_N^*(z)-P_m^*(z)=-\sum_{j=m}^{N-1}\alpha_j\,z\,\Phi_j(z),
\end{equation}
where $\alpha_j$ and $\Phi_j$ are the Verblunsky coefficients and the
monic orthogonal polynomials of $\nu_{Q_N}$. A geometric bound on the appended coefficients with a small
prefactor makes the right side small on a disk larger than $\overline\D$. The converse also holds: closeness of
$Q_N^*$ to $P_m^*$ on such a disk forces geometric decay of the
appended coefficients (Lemma~\ref{lem:tail}). The same identity, with
$n$ in place of $N$, then keeps every intermediate reversed polynomial
$\Phi_n^*$ close to $P_m^*$, hence zero-free, on a slightly smaller
disk, and this bounds the intermediate zero radii
(Lemma~\ref{lem:reversed-perturbation}).

\begin{theorem}[Controlled finite extension]
	\label{thm:controlled-extension}
	Fix a stable monic polynomial $P_m$ of degree $m\ge1$, a target
	radius $\rho\in(0,1)$, a radius $b_*$ satisfying
	\eqref{eq:b-condition}, and a tolerance $\varepsilon>0$. Then there
	are an integer $N_1$ and constants $V,C\ge0$, with
	$N_1>\max\{m,C\}$, depending only on these data, such that for
	every integer $N\ge N_1$ there is a stable monic polynomial $Q_N$
	of degree $N$ with properties \textup{(i)} and \textup{(ii)} of
	Theorem~\ref{lem:extension}, for these $V$ and $C$, and whose
	Bernstein--Szeg\H{o} measure $\nu=\nu_{Q_N}$ satisfies
	\begin{enumerate}[label=\textup{(\alph*)},leftmargin=2.4em]
		\item Intermediate radii:
		\begin{equation}\label{eq:controlled-radii}
			r_n(\nu)<b_*\qquad\text{for all }n\ge m ;
		\end{equation}
		\item Geometric decay with a small constant:
		\begin{equation}\label{eq:controlled-pointwise}
			|\alpha_n(\nu)|\le\varepsilon\,b_*^{\,n}\qquad\text{for all }n\ge m .
		\end{equation}
	\end{enumerate}
\end{theorem}

By Lemma~\ref{lem:BS}, $\alpha_n(\nu)=0$ and $r_n(\nu)=\rho$ for
$n\ge N$, so the content of (a) and (b) is the range $m\le n<N$. The
lower bound $b_*>\max\{\rad(P_m),\rho\}$ is necessary for
\eqref{eq:controlled-radii}, because $r_m(\nu)=\rad(P_m)$ and
$r_N(\nu)=\rho$ are prescribed. The geometric bound
\eqref{eq:controlled-pointwise} does not depend on the endpoint degree
$N$. Since $\varepsilon$ is arbitrary, it makes the appended
coefficients as small as we wish in every polynomially weighted
$\ell^1$ norm:
\begin{equation}\label{eq:controlled-tail}
	\sum_{j\ge m}(j+1)^p|\alpha_j(\nu)|
	\le\varepsilon\sum_{j\ge m}(j+1)^p\,b_*^{\,j}\qquad(p\ge0).
\end{equation}

We apply Theorem~\ref{lem:extension} on a slightly larger disk.

\subsection{Two estimates}\label{sec:two-estimates}
\begin{lemma}[An elementary tail estimate]
	\label{lem:tail}
	Let $S>1$, and let $F$ be analytic in a neighborhood of
	$\overline{\D_S}$, zero-free on $\overline\D$, with $F(0)=1$. Let
	\[
	d\nu=C_F|F|^{-2}\dm,\qquad C_F^{-1}=\int_\T|F|^{-2}\dm,
	\]
	be the corresponding probability measure on $\T$, and put
	$\kappa:=\min_\T|F|$. If $P$ is a polynomial of degree at most $m$,
	$m\ge0$, and
	\[
	\|F-P\|_S\le\eta,
	\]
	then
	\begin{equation}\label{eq:tail}
		|\alpha_n(\nu)|\le
		\frac{\eta}{\kappa(S-1)}\,S^{-n}\qquad\text{for all }n\ge m .
	\end{equation}
	If $F$ is a polynomial of degree at most $N$, then
	$\alpha_n(\nu)=0$ for $n\ge N$. In particular, the lemma applies to
	$F=Q^*$ for every stable monic polynomial $Q$ of degree $N$, in which
	case $\nu=\nu_Q$.
\end{lemma}
\begin{proof}
Write $\varkappa_n=\|\Phi_n(\,\cdot\,;\nu)\|_{L^2(\nu)}^2$.
Reversal at degree $n$ preserves the modulus on $\T$ and takes monic
polynomials of degree $n$ bijectively to polynomials $g$ of degree at
most $n$ with $g(0)=1$. Thus the extremal property of $\Phi_n$ gives
\begin{equation}\label{eq:extremal-sn}
 \varkappa_n=\min_{\deg g\le n,\ g(0)=1} C_F\int_\T |g/F|^2\dm .
\end{equation}
For every competitor, $(g-F)/F$ is analytic near $\overline\D$ and
vanishes at zero. Its mean on $\T$ is therefore zero, and
\[
 \int_\T|g/F|^2\dm=1+\int_\T|(g-F)/F|^2\dm .
\]
This gives a lower bound for the minimum. For an upper bound take
$g=F^{[n]}$, the Taylor polynomial of $F$ through degree $n$. We obtain
\begin{equation}\label{eq:extremal-tail}
 0\le\varkappa_n/C_F-1\le \kappa^{-2}\|F-F^{[n]}\|_\T^2 .
\end{equation}

For $j>m$, Cauchy's estimate applied to $F-P$ gives
$|[z^j]F|\le\eta S^{-j}$. Hence, for $n\ge m$,
$\|F-F^{[n]}\|_\T\le\eta S^{-n}/(S-1)$. Now, \eqref{eq:norm} yields
$|\alpha_n|^2=( \varkappa_n-\varkappa_{n+1})/\varkappa_n$.
By the first inequality in \eqref{eq:extremal-tail}, $\varkappa_{n+1}\ge C_F$, so that
\[
 |\alpha_n|^2=\frac{\varkappa_n-\varkappa_{n+1}}{\varkappa_n}\le 1-\frac{C_F}{\varkappa_n}
 \le \frac{\varkappa_n}{C_F}-1
 \le\left(\frac{\eta S^{-n}}{\kappa(S-1)}\right)^2 .
\]
If $F$ is a polynomial of degree at most $N$, the Taylor remainder
vanishes for $n\ge N$, so the same argument gives $\alpha_n=0$ there.
For $F=Q^*$ the measure is $\nu_Q$ by \eqref{eq:BS}.
\end{proof}

Summing the reversed recurrence as in \eqref{eq:reversed-sum} gives the
second estimate. It bounds the change in the reversed polynomials
in terms of the appended coefficients.

\begin{lemma}[Reversed polynomials under small tails]
	\label{lem:reversed-perturbation}
	Let $\mu$ be a nontrivial probability measure on $\T$ with Verblunsky
	coefficients $(\alpha_j)_{j\ge0}$ and monic orthogonal polynomials
	$\Phi_n$. For all integers $0\le m\le n$ and every $R\ge1$,
	\begin{equation}\label{eq:reversed-control}
		\|\Phi_n^*-\Phi_m^*\|_R
		\le\prod_{j=0}^{n-1}(1+|\alpha_j|)\,
		\sum_{j=m}^{n-1}|\alpha_j|R^{j+1}.
	\end{equation}
	In particular, if $n\ge1$ and the right side of
	\eqref{eq:reversed-control} is smaller than
	$\min_{|z|\le R}|\Phi_m^*(z)|$, then $\Phi_n^*$ is zero-free on
	$\overline{\D_R}$, and $r_n(\mu)<1/R$.
\end{lemma}
\begin{proof}
	Let $|z|\ge1$. The polynomials $\Phi_j$ are stable, so the first
	line of \eqref{eq:szego} and \eqref{eq:factor-comparison} give
	\[
	|\Phi_{j+1}(z)|\le|z|\,|\Phi_j(z)|+|\alpha_j|\,|\Phi_j^*(z)|
	\le(1+|\alpha_j|)\,|z|\,|\Phi_j(z)|,
	\]
	and therefore
	\[
	|\Phi_j(z)|\le|z|^j\prod_{i=0}^{j-1}(1+|\alpha_i|),
	\qquad |z|\ge1,\ j\ge0.
	\]
	Summing the second line of \eqref{eq:szego} over $m\le j<n$,
	\[
	\Phi_n^*(z)-\Phi_m^*(z)=-\sum_{j=m}^{n-1}\alpha_j\,z\,\Phi_j(z).
	\]
	On $\T_R$ the last two displays give the bound in
	\eqref{eq:reversed-control}, and the maximum principle extends it to
	$\overline{\D_R}$.

	Under the additional assumption, $|\Phi_n^*|>0$ on
	$\overline{\D_R}$. Every nonzero zero $\zeta$ of $\Phi_n$ satisfies
	$\Phi_n^*(1/\bar\zeta)=0$, hence $|\zeta|<1/R$; a zero at the origin
	satisfies this inequality trivially.
\end{proof}

\subsection{From approximation of $P_m^*$ to bounds on radii and
	coefficients}\label{sec:approx-control}
	
We combine the two estimates for an arbitrary stable monic
polynomial $Q$ whose Bernstein--Szeg\H{o} measure has prefix
polynomial $P_m$. Throughout this subsection $b'<b$ are
auxiliary radii, and $R=1/b$.

\begin{proposition}
	\label{prop:approx-control}
	Fix a stable monic polynomial $P_m$ of degree $m\ge1$, two radii
	$b'$ and $b$ with $\rad(P_m)<b'<b<1$, and a tolerance
	$\varepsilon>0$. Then there is $\eta_0>0$, depending only on these
	data, with the following property. If $Q$ is a stable monic
	polynomial of degree $N\ge m$ such that
	\begin{equation}\label{eq:control-hypothesis}
		\Phi_m(\,\cdot\,;\nu_Q)=P_m
		\qquad\text{and}\qquad
		|Q^*(z)-P_m^*(z)|\le\eta_0\quad\text{for all }|z|\le1/b' ,
	\end{equation}
	then its Bernstein--Szeg\H{o} measure $\nu:=\nu_Q$ satisfies
	\begin{equation}\label{eq:control-all}
		r_n(\nu)<b
		\qquad\text{and}\qquad
		|\alpha_n(\nu)|\le\varepsilon\,(b')^{n}
		\qquad\text{for all }n\ge m .
	\end{equation}
\end{proposition}

Notice that the coefficient bound holds with the same radius $b'$ as in
the hypothesis, whereas the bound for the zero radii is obtained for
$b>b'$ only.

\begin{proof}
	Put $S:=1/b'$ and $R:=1/b$, so that $1<R<S<1/\rad(P_m)$. Let
	$\beta_0,\ldots,\beta_{m-1}$ be the Verblunsky coefficients
	determined by $P_m$, and put
	\begin{gather*}
		\kappa_1:=\min_\T|P_m^*|,
		\qquad
		\kappa_2:=\min_{|z|\le R}|P_m^*(z)|,\\
		\Gamma:=\frac{2}{\kappa_1(S-1)},
		\qquad
		\Lambda:=\prod_{j=0}^{m-1}(1+|\beta_j|)\,
		\exp\Bigl(\Gamma\sum_{j\ge m}S^{-j}\Bigr).
	\end{gather*}
	Both minima are positive, because $P_m^*$ is zero-free on
	$\overline{\D_S}$. Let $0<\eta_0\le\min\{1,\kappa_1/2\}$, let $Q$ be
	a stable monic polynomial of degree $N\ge m$ satisfying
	\eqref{eq:control-hypothesis}, and put $\nu:=\nu_Q$. By
	Lemma~\ref{lem:moments}, $\alpha_j(\nu)=\beta_j$ for $0\le j<m$.

	\smallskip\noindent
	Since $\T\subset\overline{\D_S}$, we have
	$\min_\T|Q^*|\ge\kappa_1-\eta_0\ge\kappa_1/2$. Hence
	Lemma~\ref{lem:tail}, applied with $F=Q^*$, $P=P_m^*$, and
	$\eta=\eta_0$, yields
	\begin{equation}\label{eq:K-tail}
		|\alpha_n(\nu)|\le\Gamma\eta_0\,S^{-n}=\Gamma\eta_0\,(b')^{n},
		\qquad n\ge m .
	\end{equation}

	\smallskip\noindent
	By \eqref{eq:K-tail}, $\eta_0\le1$, and the
	inequality $1+x\le e^x$, we have
	$\prod_{j\ge0}(1+|\alpha_j(\nu)|)\le\Lambda$. Since
	$\Phi_m^*(\,\cdot\,;\nu)=P_m^*$, the bound
	\eqref{eq:reversed-control} and \eqref{eq:K-tail} give, for every
	$n\ge m$,
	\begin{equation}\label{eq:control-rev}
		\|\Phi_n^*(\,\cdot\,;\nu)-P_m^*\|_R
		\le\Lambda\,\Gamma\eta_0\,R\sum_{j\ge m}(R/S)^j
		=\Lambda\,\Gamma\eta_0\,R\,\frac{(R/S)^m}{1-R/S} .
	\end{equation}

	\smallskip\noindent
	The constants $\kappa_1$, $\kappa_2$,
	$\Gamma$, and $\Lambda$ depend only on $P_m$, $b'$, and $b$. Fix
	$\eta_0$ so small that, in addition, $\Gamma\eta_0\le\varepsilon$
	and the right side of \eqref{eq:control-rev} is smaller than
	$\kappa_2$. Then \eqref{eq:K-tail} is the coefficient bound in
	\eqref{eq:control-all}, and the last assertion of
	Lemma~\ref{lem:reversed-perturbation} gives $r_n(\nu)<1/R=b$ for all
	$n\ge m$.
\end{proof}

The series $\sum_j(R/S)^j$ in \eqref{eq:control-rev} is the reason for
the loss from $b'$ to $b$ in the bound for the zero radii: for $R=S$
its partial sums grow with $n$.

\begin{proof}[Proof of Theorem~\ref{thm:controlled-extension}]
Choose $b'$ with $\max\{\rad(P_m),\rho\}<b'<b_*$, and take
$\eta_0$ from Proposition~\ref{prop:approx-control} with $b=b_*$.
Apply Theorem~\ref{lem:extension} with $b'$ and $\eta_0$.
For every sufficiently large $N$, this theorem gives a monic
polynomial $Q_N$ whose zeros are simple, lie on $\T_\rho$, and
have arguments satisfying \eqref{eq:mesh}. Parts~(ii) and~(iii)
give the two conditions in \eqref{eq:control-hypothesis}. Proposition~\ref{prop:approx-control}
therefore gives $r_n<b_*$ and $|\alpha_n|\le\varepsilon(b')^n
\le\varepsilon b_*^n$ for every $n\ge m$.
\end{proof}

\begin{remark}[A converse]
	\label{rem:approx-converse}
	Conversely, a geometric bound on the appended coefficients gives
	approximation, with a loss in the radius. Let $Q$ be stable and
	monic of degree $N>m$, with $\Phi_m(\,\cdot\,;\nu_Q)=P_m$, and
	suppose that $|\alpha_n(\nu_Q)|\le\varepsilon\,(b')^n$ for all
	$m\le n<N$, where $b'\in(0,1)$ and $\varepsilon>0$. Since
	$\Phi_N(\,\cdot\,;\nu_Q)=Q$, the bound \eqref{eq:reversed-control}
	with $n=N$ and $R=1/b$, together with $1+x\le e^x$, gives for every
	$b\in(b',1]$
	\[
	\|Q^*-P_m^*\|_{1/b}
	\le\prod_{j=0}^{m-1}(1+|\beta_j|)\,
	\exp\Bigl(\frac{\varepsilon\,(b')^m}{1-b'}\Bigr)\,
	\frac{\varepsilon}{b}\,\frac{(b'/b)^m}{1-b'/b},
	\]
	where $\beta_0,\ldots,\beta_{m-1}$ are the Verblunsky coefficients
	determined by $P_m$. Thus part~(iii) of
	Theorem~\ref{lem:extension} and the coefficient bound
	\eqref{eq:controlled-pointwise} carry the same information, up to an
	arbitrarily small loss in $b_*$.
\end{remark}

\begin{remark}[Relation between the conclusions]
	By \eqref{eq:lower}, the bound \eqref{eq:controlled-radii} on the
	radii alone gives $|\alpha_n(\nu)|<b_*^{\,n+1}$ for all $n\ge m$,
	that is, \eqref{eq:controlled-pointwise} with $\varepsilon=b_*$.
	Thus the geometric rate in \eqref{eq:controlled-pointwise} is
	automatic, and its content is the arbitrarily small constant
	$\varepsilon$.
\end{remark}

\subsection{The upper limiting radius and Nevai--Totik points}

Lemma~\ref{lem:reversed-perturbation} also gives a short
proof of the description of the upper limiting radius
recalled in the Introduction. Put
\begin{equation}
	\label{eq:abR}
	a=\liminf_{n\to\infty}r_n,\qquad 
	b=\limsup_{n\to\infty}r_n,\qquad
	R=\limsup_{n\to\infty}|\alpha_n|^{1/n} .
\end{equation}
The next theorem determines $b$ in terms of $R$. For $R<1$ it is a
reformulation, for the maximal zero modulus, of classical results on
exponentially decaying Verblunsky coefficients; see \cite{NevaiTotik}, \cite{MhaskarSaff}, and \cite[Theorems~7.1.3 and~7.1.7]{Simon1}. When $R<1$, each zero $\zeta$ of $F$ in $\D_{1/R}$ gives a limit point
$1/\bar \zeta$ of zeros of $\Phi_n$.
These limit points are known as \emph{Nevai--Totik points}
in the terminology of Simon~\cite[Section~1]{SimonFine1}.
Their presence is the only way in which $\limsup r_n$
can exceed $R$. We include the short proof.

\begin{theorem}[Zero-free limit and Nevai--Totik points]
	\label{prop:b-less-1}
	Let $\mu$ be a nontrivial probability measure on $\T$.
	\begin{enumerate}[label=\textup{(\alph*)},leftmargin=2.4em]
		\item $\liminf_n|\alpha_n|^{1/n}\le a$ and $R\le b$.
		\item If $R<1$, the polynomials $\Phi_n^*$ converge locally uniformly
		in $\D_{1/R}$ to a function $F$ with $F(0)=1$ and no zeros in
		$\overline\D$. If $F$ has no zeros in $\D_{1/R}$, then $b=R$.
		Otherwise,
		\[
		r_n\longrightarrow s:=\max\{1/|\zeta|:\ F(\zeta)=0,\ |\zeta|<1/R\}\in(R,1).
		\]
		\item $b=1$ if and only if $R=1$. If $a<b$, then $R=b$, the sequence
		$|\alpha_n|^{1/n}$ does not converge, and, when $b<1$, the function $F$
		has no zeros in $\D_{1/b}$.
	\end{enumerate}
\end{theorem}
\begin{proof}
	(a) By \eqref{eq:lower}, $|\alpha_n|^{1/(n+1)}\le r_{n+1}$, and
	replacing the exponent $1/(n+1)$ by $1/n$ does not change the lower
	and upper limits.
	
	(b) We have $\sum_n|\alpha_n|S^n<\infty$ for every $S<1/R$. By
	Lemma~\ref{lem:reversed-perturbation}, $(\Phi_n^*)$ is a Cauchy
	sequence in $\|\cdot\|_S$ for every $1\le S<1/R$, so it converges
	locally uniformly in $\D_{1/R}$ to a function $F$ with $F(0)=1$.
	Moreover, $|\Phi_n|=|\Phi_n^*|$ on $\T$, so the second line of
	\eqref{eq:szego} gives $|\Phi_{n+1}^*|\ge(1-|\alpha_n|)\,|\Phi_n^*|$ on
	$\T$. By the minimum modulus principle, applied to the zero-free
	polynomials $\Phi_n^*$, we get
	$|\Phi_n^*|\ge\prod_{j\ge0}(1-|\alpha_j|)>0$ on $\overline\D$ for all
	$n$, so $F$ has no zeros in $\overline\D$.
	
	Let $R<t<1$, and suppose that $F$ has no zeros in $\overline{\D_{1/t}}$.
	Then $\Phi_n^*$ has no zeros there for all large $n$, and since the
	nonzero zeros of $\Phi_n$ are the points $1/\bar \zeta$ with
	$\Phi_n^*(\zeta)=0$, we get $r_n<t$ for all large $n$. If $F$ has no zeros
	in $\D_{1/R}$, this applies to every $t\in(R,1)$, so $b\le R$, and
	$b=R$ by (a). Otherwise, the zeros of $F$ in $\D_{1/R}$ are isolated
	and lie outside $\overline\D$, so one of them, $\zeta_*$, has least modulus,
	and $s=1/|\zeta_*|\in(R,1)$. The preceding argument applies to every
	$t\in(s,1)$ and gives $\limsup r_n\le s$. By Hurwitz's theorem, there
	are zeros $\zeta_n$ of $\Phi_n^*$ with $\zeta_n\to \zeta_*$, so
	$\liminf r_n\ge\lim1/|\zeta_n|=s$. Hence $r_n\to s$.
	
	(c) If $R<1$, then $b<1$ by (b); if $R=1$, then $b=1$ by (a). Let
	$a<b$. If $R=1$, then $R=b$. If $R<1$, the sequence $(r_n)$ does not
	converge, so by (b) the function $F$ has no zeros in $\D_{1/R}$ and
	$b=R$. In both cases (a) gives
	$\liminf_n|\alpha_n|^{1/n}\le a<b=\limsup_n|\alpha_n|^{1/n}$.
\end{proof}

\begin{corollary}\label{cor:dichotomy}
	Let $a=\liminf_nr_n$, $b=\limsup_nr_n$, and suppose that
	$R=\limsup_n|\alpha_n|^{1/n}<1$. Then exactly one of the following holds:
	\begin{enumerate}[label=\textup{(\alph*)},leftmargin=2.4em]
		\item  $a\le b=R$;
		\item  $a=b>R$, that is, $r_n$ converges to a limit in $(R,1)$.
	\end{enumerate}
	In particular, $a<b$ implies $b=R$.
\end{corollary}

\begin{remark}\label{rem:infandsup}
	With the notation \eqref{eq:abR}, let $s_n:=\min\{|z|:\Phi_n(z)=0\}$. Since
	$s_n^{\,n}\le\prod_{\Phi_n(\zeta)=0}|\zeta|=|\alpha_{n-1}|$, we have
	$\limsup_ns_n\le R$. In the opposite direction, by
	\cite[Theorem~2]{AlfaroBelloetal}, if $\Phi_n$ has a zero in $|z|\le r$ for
	all sufficiently large $n$, then $R\le\min\{1,2r\}$; that is,
	$R\le2\limsup_ns_n$. With \eqref{eq:lower},
	\begin{equation}\label{eq:smallest-zero}
		\tfrac12R\le\limsup_{n\to\infty}s_n\le R\le\limsup_{n\to\infty}r_n .
	\end{equation}
	The last inequality can be strict; see alternative \textup{(b)} in
	Corollary~\ref{cor:dichotomy}.
	
	We say that $z_0\in\overline\D$ is a limit of zeros \emph{along the full
		sequence of degrees} if
	$\lim_n\dist(z_0,\{z:\Phi_n(z)=0\})=0$. The zeros of $\Phi_n$ lie in
	$s_n\le|z|\le r_n$, so every such point satisfies
	\begin{equation}\label{eq:strong-limits}
		\limsup_{n\to\infty}s_n\le|z_0|\le\liminf_{n\to\infty}r_n .
	\end{equation}
	In particular, no point with $|z_0|>a$ is a limit of zeros along the full
	sequence of degrees.
	
	Suppose now that $a<b$. Then $R=b$: for $R<1$ this is alternative
	\textup{(a)} of Corollary~\ref{cor:dichotomy}, and for $R=1$ it follows
	from $R\le b\le1$ (see Theorem~\ref{prop:b-less-1}(a)). 
	By \eqref{eq:smallest-zero} and \eqref{eq:strong-limits},
	every limit of zeros along the full sequence of degrees
	must satisfy
	\[
	b/2\le |z_0|\le a.
	\]
	In particular, if $a<b/2$, there are no such limits anywhere
	in $\overline\D$. This applies, in particular, to the generic
	behavior described in Corollary~\ref{prop:generic}.
	
	More explicitly, if $a<r<b/2$, there are infinitely many
	degrees $n$ for which all zeros of $\Phi_n$ lie in $\D_r$,
	and infinitely many others for which $\Phi_n$ has no zeros
	in $\overline{\D_r}$. The first assertion follows from
	$\liminf r_n=a$, and the second from
	$\limsup s_n\ge b/2$.
\end{remark}

\section{A lower bound for the intermediate radii}
\label{sec:floor}

If our only objective is to decrease the maximal zero modulus
from $r_m$ to a prescribed $\lambda\in(0,r_m)$, we can stop
a controlled extension at the first degree at which the
radius falls below $\lambda$. Rescaling the last appended
coefficient, as in Lemma~\ref{lem:ivt}, gives radius exactly
$\lambda$, without increasing the modulus of that coefficient.

If we require all zeros of $\Phi_N$ to lie on a prescribed circle,
we must keep the extension through $\alpha_{N-1}$ to retain that
endpoint polynomial. An intermediate radius can then fall below $a$,
as in Figure~\ref{fig:annulus-dense}. A dip at finitely many degrees
does not affect the lower limit. What we need for Theorem~\ref{thm:all-pairs}(iii), when $a>0$, is a
bound $r_n\ge a-\delta_k$ at every intermediate degree of stage $k$,
with $\delta_k\to0$. The following refinement supplies the lower
estimate used to obtain this bound in Section~\ref{sec:pairs}.
For $a=0$, the lower bound $r_n\ge0$ is automatic.\footnote{This section is needed only for
	Theorem~\ref{thm:all-pairs}(iii) when $a>0$, and for
	Corollary~\ref{cor:dense} when $0<a<b$. For the case
	$a=0$, see Remark~\ref{rem:a-zero}.}

\begin{theorem}[Controlled extension with a floor]
\label{thm:polygon-floor}
Fix $P_m$, $\rho$, $b_*$, and $\varepsilon$ as in
Theorem~\ref{thm:controlled-extension}, and in addition a \emph{floor}
$\lambda\in(0,\rho)$ and a tolerance $\delta>0$. Then there are an
integer $N_2$ and constants $V,C\ge0$, with $N_2>\max\{m,C\}$,
depending only on these data, such that for every integer $N\ge N_2$
there is a stable monic polynomial $Q_N$ of degree $N$ with properties
\textup{(i)} and \textup{(ii)} of Theorem~\ref{lem:extension}, for these
$V$ and $C$, with properties \textup{(a)} and \textup{(b)} of
Theorem~\ref{thm:controlled-extension}, and such that
$\nu=\nu_{Q_N}$ satisfies
\begin{equation}\label{eq:floor}
 r_n(\nu)>\min\{\rad(P_m),\lambda\}-\delta\quad(m\le n\le N),
 \qquad r_{d}(\nu)=\lambda\ \text{ for some } m<d<N .
\end{equation}
\end{theorem}

We first consider a monic polynomial $T$ with $\rad(T)=\lambda<\rho$.
Reflection in $\T_\rho$ gives a degree-$N$ polynomial with all zeros on
that circle. A small change in its defining polynomial ensures that
$\Phi_d=T$, where $d=\deg T$. We then compare the power sums of the
zeros of $\Phi_n$ and $T$ for $d\le n\le N$. The construction of $T$
from the prescribed $P_m$ is given in Section~\ref{subsec:bridge}.

If $\rad(P_m)<\rho$, the reflected construction can also be applied
directly to $T=P_m$. In this case Lemmas~\ref{lem:polygon-zeros}
and~\ref{lem:polygon-matching} give the conclusions of
Theorem~\ref{lem:extension} with
$\|Q_N^*-P_m^*\|_{1/b_*}=O((\rho/b_*)^N)$, by \eqref{eq:reflected-approx} below.

\subsection{Reflected circle polynomials}
\label{sec:limit}

Let $0<\rho<1$. For a monic polynomial $U$ of degree $d$ and an integer
$N>2d$, define
\begin{equation}\label{eq:Q-intro}
	Q(U)(z):=z^{N-d}U(z)+\rho^{N}\,U^*(z/\rho^2) ;
\end{equation}
we suppress the dependence on $N$ and $\rho$ in the notation. The polynomial $Q(U)$ is monic of degree $N$. 
The construction is motivated by reflection in $\T_\rho$.
If all zeros of $U$ lie in $\D_\rho$, the zeros of $Q(U)$
lie on $\T_\rho$. 

Indeed, put $\tilde U(w)=\rho^{-d}U(\rho w)$, a monic
polynomial of degree $d$ with all zeros in $\D$. Then
$U^*(w/\rho)=\tilde U^*(w)$, and therefore
\[
 Q(U)(\rho w)=\rho^{N}\bigl(w^{N-d}\tilde U(w)+\tilde U^*(w)\bigr).
\]
The Blaschke product $\tilde U/\tilde U^*$ has modulus less than $1$ in
$\D$ and greater than $1$ in $\C\setminus\overline\D$. Hence
$|w^{N-d}\tilde U(w)|<|\tilde U^*(w)|$ for $|w|<1$ and
$|w^{N-d}\tilde U(w)|>|\tilde U^*(w)|$ for $|w|>1$, so $Q(U)(\rho w)$
can vanish only when $|w|=1$.

The second term is $\rho^{N-2d}$ times the reflection
$z^d\,\overline{U(\rho^2/\bar z)}$ of $U$ in the circle $\T_\rho$; in
particular,
$\rho^{2d}\,U^*(z/\rho^2)=z^d\,\overline{U(z)}$ for $|z|=\rho$. Reversing at degree $N$ turns $\rho^{N}U^*(z/\rho^2)$ into $\rho^{N-2d}z^{N-d}U(\rho^2z)$, hence
\begin{equation}\label{eq:Qstar}
 Q(U)^*(z)=U^*(z)+\rho^{N-2d}\,z^{N-d}\,U(\rho^2z) .
\end{equation}

The monic polynomials of degree $d$ form a finite-dimensional affine
space; compactness and continuity of sets and maps of such polynomials
refer to its usual topology.
\begin{lemma}
	\label{lem:polygon-zeros}
	Let $\mathcal U$ be a compact subset of the set of monic polynomials of
	degree $d$ with all zeros in $\D_\rho$. There are $N_*>2d$ and
	$V,C\ge0$, with $N_*>C$, depending only on $\mathcal U$ and $\rho$,
	such that for every $U\in\mathcal U$ and $N\ge N_*$ all zeros of $Q(U)$
	are simple, lie on $\T_\rho$, and can be written $\rho e^{i\theta_j}$,
	$0\le j<N$, so that \eqref{eq:mesh} holds.
\end{lemma}
\begin{proof}
	For $z=\rho e^{i\theta}$ put
	\[
	A(\theta):=\frac{U(z)}{z^d}=\prod_{U(\zeta)=0}\Bigl(1-\frac\zeta z\Bigr),
	\qquad
	\psi(\theta):=2\arg A(\theta),
	\]
	where $\arg A$ is the sum of the principal arguments of the factors.
	These have positive real part, because $|\zeta|<\rho$, so $\psi$ is
	smooth and $2\pi$-periodic. On $\T_\rho$ we have
	$\rho^{2d}U^*(z/\rho^2)=z^d\,\overline{U(z)}=\rho^{2d}\overline{A(\theta)}$,
	hence
	\begin{equation}\label{eq:polygon-phase}
		Q(U)(z)=z^NA(\theta)+\rho^N\overline{A(\theta)}
		=\rho^N\,\overline{A(\theta)}\,\bigl(e^{i\Psi(\theta)}+1\bigr),
		\qquad \Psi(\theta):=N\theta+\psi(\theta).
	\end{equation}
	By compactness, the zeros of all $U\in\mathcal U$ lie in a compact
	subset of $\D_\rho$, so
	\[
	K:=\sup_{U\in\mathcal U}\ \sup_{\theta\in\R}\bigl(|\psi(\theta)|+|\psi'(\theta)|\bigr)<\infty .
	\]
	Choose an integer $N_*\ge\max\{2K+1,2d+1\}$ and let $N\ge N_*$. Then $N-K\le\Psi'\le N+K$, with
	$N-K>0$, and $\Psi(\theta+2\pi)=\Psi(\theta)+2\pi N$. Hence, for each
	integer $j$, the equation $\Psi(\theta)=(2j+1)\pi$ has exactly one
	solution $\theta_j$; these solutions increase with $j$, and
	$\theta_{j+N}=\theta_j+2\pi$. By \eqref{eq:polygon-phase}, the points
	$\rho e^{i\theta_j}$, $0\le j<N$, are $N$ distinct zeros of $Q(U)$,
	hence all its zeros, and they are simple.
	
	Finally, $\theta_j-2\pi j/N=(\pi-\psi(\theta_j))/N$ has modulus at most
	$(\pi+K)/N$, and the mean value theorem gives
	\[
	\frac{2\pi}{N+K}\le\theta_{j+1}-\theta_j\le\frac{2\pi}{N-K}.
	\]
	Since $K/N\le\frac12$, these bounds lie between
	$\frac{2\pi}N(1-\frac KN)$ and $\frac{2\pi}N(1+\frac{2K}N)$. This is
	\eqref{eq:mesh} with $V=\pi+K$ and $C=2K<N_*$.
\end{proof}

By \eqref{eq:Qstar}, $Q(U)^*$ and $U^*$ differ by $O(\rho^N)$ on $\T$,
so the measures $\nu_{Q(U)}$ and $\nu_U$ have almost the same
orthogonal polynomials up to degree $d$. An exponentially small change
of $U$ removes the discrepancy at degree $d$. We measure the distance between two monic polynomials $U_1$, $U_2$ of
degree $d$ by $\|U_1-U_2\|_{L^2(m)}$, which by Parseval's identity is
the Euclidean norm of the difference of their coefficient vectors. 

\begin{lemma}[Exact matching at degree $d$]\label{lem:polygon-matching}
Let $T$ be a monic polynomial of degree $d\ge1$ with
$\rad(T)<\rho<1$. There exist constants $r_0,C_1>0$
and an integer $N_1>2d$ such that every polynomial in
the closed ball
\[
 \mathcal U:=
 \left\{U:\ U\text{ is monic of degree }d,\ 
 \|U-T\|_{L^2(m)}\le r_0\right\}
\]
has all its zeros in $\D_\rho$, and for every $N\ge N_1$
there exists $T_N\in\mathcal U$ satisfying
\begin{equation}\label{eq:polygon-matching}
 \|T_N-T\|_{L^2(m)}\le C_1\rho^N
 \qquad\text{and}\qquad
 \Phi_d\bigl(\,\cdot\,;\nu_{Q(T_N)}\bigr)=T.
\end{equation}
Consequently, the measures $\nu_{Q(T_N)}$ and $\nu_T$
have the same monic orthogonal polynomials through degree
$d$ and the same first $d$ Verblunsky coefficients.
\end{lemma}
\begin{proof}
By continuity of the zeros, we can choose $r_0$ so that every member
of $\mathcal U$ has its zeros in $\D_\rho$. Lemma~\ref{lem:polygon-zeros}
then gives stability of $Q(U)$ uniformly on $\mathcal U$ for large $N$.
Put $H_N(U)=\Phi_d(\,\cdot\,;\nu_{Q(U)})$. We claim that
\begin{equation}\label{eq:compare-Phi}
 \sup_{U\in\mathcal U}\|H_N(U)-U\|_{L^2(m)}\le C_1\rho^N .
\end{equation}

Indeed, $|U^*|$ is bounded above and bounded away from zero on $\T$,
uniformly on this compact ball. Since
$\|Q(U)^*-U^*\|_\T=O(\rho^N)$ by \eqref{eq:Qstar}, the same holds for
$F:=Q(U)^*$ when $N$ is large: $\kappa\le|F|\le M$ on $\T$ with
constants independent of $U$ and $N$. Moreover $F(0)=1$, $F$ is zero-free
on $\overline\D$, and $\nu_{Q(U)}=C_F|F|^{-2}\dm$. By \eqref{eq:extremal-sn}, applied
with $n=d$, the reversal $H_N(U)^*$ minimizes $\int_\T|g/F|^2\dm$ over
polynomials $g$ of degree at most $d$ with $g(0)=1$. As in the proof of
Lemma~\ref{lem:tail}, $\int_\T|g/F|^2\dm=1+\int_\T|(g-F)/F|^2\dm$ for each such $g$.
The competitor $g=U^*$ therefore gives
\[
 \int_\T\Bigl|\frac{H_N(U)^*-F}{F}\Bigr|^2\dm
 \le\int_\T\Bigl|\frac{U^*-F}{F}\Bigr|^2\dm
 \le\kappa^{-2}\|U^*-F\|_\T^2=O(\rho^{2N}).
\]
Multiplying by $|F|^2\le M^2$ and using the triangle inequality, we get
$\|H_N(U)^*-U^*\|_{L^2(m)}=O(\rho^N)$ uniformly on $\mathcal U$.
Reversal at degree $d$ reverses and conjugates the coefficient vector,
so it preserves the $L^2(m)$ norm, which gives \eqref{eq:compare-Phi}.
By Lemma~\ref{lem:moments}, the coefficients of $H_N(U)$ solve a linear system whose
entries are moments of $\nu_{Q(U)}$; these depend continuously on $U$,
and so does $H_N$.

For $C_1\rho^N\le r_0$, the map $U\mapsto T+U-H_N(U)$ takes the
closed ball of radius $C_1\rho^N$ about $T$ into itself, by
\eqref{eq:compare-Phi}. Brouwer's theorem gives a fixed point $T_N$,
so $H_N(T_N)=T$. The last assertion follows by inverse Szeg\H{o} recursion.
\end{proof}

\subsection{Power sums of the zeros}\label{subsec:floor}

\begin{proposition}[A lower bound for the intermediate radii]
	\label{prop:floor}
	Let $T$ be monic of degree $d\ge1$, with
	$0<\lambda:=\rad(T)<\rho<1$. Let $T_N$ be given by
	Lemma~\ref{lem:polygon-matching}, put $Q_N=Q(T_N)$, and write
	$\nu=\nu_{Q_N}$. Then, for every $\delta>0$ and all sufficiently
	large $N$,
	\[
	r_n(\nu)>\lambda-\delta,\qquad d\le n\le N.
	\]
\end{proposition}
\begin{proof}
	Fix $1<S<1/\rho$ and put $q=\rho S<1$. By \eqref{eq:Qstar} and
	\eqref{eq:polygon-matching}, the coefficients of $T_N-T$ are
	$O(\rho^N)$. Since $d$ is fixed and $T_N$ stays in a compact set,
	\begin{equation}\label{eq:reflected-approx}
	\|Q_N^*-T^*\|_S
	\le \|T_N^*-T^*\|_S+
	\rho^{N-2d}S^{N-d}\|T_N\|_{\rho^2 S}
	\le C_S q^N .
	\end{equation}
	In particular, $\min_\T|Q_N^*|$ is bounded away from zero.
	Lemma~\ref{lem:tail}, applied with $F=Q_N^*$ and $P=T^*$, gives
	\[
	|\alpha_j(\nu)|\le Cq^N S^{-j},\qquad j\ge d.
	\]
	The first $d$ coefficients are fixed, so
	$\prod_{j\ge0}(1+|\alpha_j(\nu)|)$ is bounded independently of $N$.
	Since $\Phi_d=T$, Lemma~\ref{lem:reversed-perturbation} with $R=1$
	now gives
	\[
	\|\Phi_n^*-T^*\|_1\le Cq^N,\qquad d\le n\le N.
	\]
	
	Since $T^*$ is zero-free on $\overline\D$, the logarithm of
	$\Phi_n^*/T^*$ that vanishes at zero is $O(q^N)$ there, uniformly
	in $n$. By \eqref{eq:log-power-sums} and Cauchy's estimate on $\T$,
	\[
	|p_k(\Phi_n)-p_k(T)|\le Ckq^N,\qquad d\le n\le N.
	\]

	Let $\lambda u_1,\ldots,\lambda u_J$ be the distinct zeros of $T$
	of modulus $\lambda$, with multiplicities $s_1,\ldots,s_J$.
	For $0\le i<J$,
	\[
	\frac{p_{K+i}(T)}{\lambda^{K+i}}
	=\sum_{j=1}^J u_j^i s_j u_j^K+o(1),\qquad K\to\infty,
	\]
	because the other zeros lie in $\D_\lambda$. The Vandermonde matrix
	$W=(u_j^i)_{0\le i<J,\,1\le j\le J}$ is invertible. Since
	$\|Wx\|_\infty\ge\|x\|_\infty/\|W^{-1}\|_\infty$ and
	$|s_j u_j^K|=s_j\ge1$, there is a constant $c>0$
	such that, for every sufficiently large $K$, some
	$k\in\{K,\ldots,K+J-1\}$ satisfies $|p_k(T)|\ge2c\lambda^k$.
	
	Take $K=\lfloor\sqrt N\rfloor$ and choose such a $k=k(N)$,
	independently of $n$. Since $k=\sqrt N+O(1)$ and
	$0<q,\lambda<1$, we have $kq^N=o(\lambda^k)$. Thus,
	simultaneously for all $d\le n\le N$,
	\[
	c\lambda^k\le |p_k(\Phi_n)|\le n r_n(\nu)^k\le N r_n(\nu)^k.
	\]
	Thus $r_n(\nu)\ge\lambda(c/N)^{1/k}$ uniformly in $n$.
	Since $\log N/k\to0$, the assertion follows.
\end{proof}

\subsection{The auxiliary polynomial and the proof of
	Theorem~\ref{thm:polygon-floor}}
\label{subsec:bridge}

We next extend the prescribed polynomial $P$ to a polynomial $T$ of
radius $\lambda$. The extension may first have to pass below $\lambda$.
The parameter $\lambda_0$ bounds how far it goes when $\rad(P)>\lambda_0$.

\begin{lemma}[An auxiliary polynomial of prescribed radius]\label{lem:bridge}
	Let $P$ be stable and monic of degree $m\ge1$. Suppose that
	$0<\lambda_0<\lambda<b_*<1$ and $\rad(P)<b_*$. For every
	$\varepsilon>0$ there is a stable monic polynomial $T$ of degree
	$d>m$ such that
	\begin{enumerate}[label=\textup{(\roman*)},leftmargin=2.4em]
		\item $\Phi_m(\,\cdot\,;\nu_T)=P$ and $\rad(T)=\lambda$;
		\item $\min\{\lambda_0,\rad(P)\}\le r_n(\nu_T)<b_*$ and
		$|\alpha_n(\nu_T)|\le\varepsilon\,b_*^{\,n}$ for $m\le n<d$.
	\end{enumerate}
\end{lemma}

\begin{proof}
	We obtain $T$ from $P$ by appending Verblunsky coefficients, so the
	first assertion of (i) holds by construction.
	
	\emph{Descent.} If $\rad(P)\le\lambda_0$, put $T_0:=P$. Otherwise,
	apply Theorem~\ref{thm:controlled-extension} to $P$ with target radius
	$\lambda_0/2$, the radius $b_*$, and the tolerance $\varepsilon$, and
	let $\nu'$ be one of the resulting measures. Since
	$r_m(\nu')=\rad(P)>\lambda_0$ and $r_n(\nu')=\lambda_0/2$ for large
	$n$, there is a first degree $n_1>m$ with $r_{n_1}(\nu')<\lambda_0$. By
	Lemma~\ref{lem:ivt}, applied to $\Phi_{n_1-1}(\,\cdot\,;\nu')$ and
	$\beta=\alpha_{n_1-1}(\nu')$, there is $t\in[0,1]$ such that
	\[
	T_0:=z\,\Phi_{n_1-1}(\,\cdot\,;\nu')
	-t\,\overline\beta\,\Phi_{n_1-1}^*(\,\cdot\,;\nu')
	\]
	satisfies $\rad(T_0)=\lambda_0$. In both cases $T_0$ is a stable monic
	polynomial of some degree $m_0\ge m$ with
	$\Phi_m(\,\cdot\,;\nu_{T_0})=P$ and
	$\rad(T_0)=\min\{\lambda_0,\rad(P)\}$, and
	\begin{equation}\label{eq:bridge-descent}
		\lambda_0\le r_n(\nu_{T_0})<b_*,\qquad
		|\alpha_n(\nu_{T_0})|\le\varepsilon\,b_*^{\,n}\qquad(m\le n<m_0).
	\end{equation}
	
	Choose an integer $L\ge0$ so large that, with $d=m_0+L+1$,
	$\lambda^d\le\varepsilon b_*^{d-1}$. This is possible since
	$\lambda<b_*$. Append $L$ zero coefficients to $T_0$, followed by
	the real coefficient $t\lambda^d$, $0\le t\le1$. By \eqref{eq:szego}
	the polynomial of degree $d$ is
	\[
	H_t(z)=z^{L+1}T_0(z)-t\lambda^d T_0^*(z).
	\]
	At $t=0$ its radius is $\rad(T_0)<\lambda$. At $t=1$ its constant
	term is $-\lambda^d$, so at least one of its $d$ zeros has modulus
	at least $\lambda$. By Lemma~\ref{lem:ivt} there is a $t$ for
	which $T:=H_t$ has radius exactly $\lambda$. By Lemma~\ref{lem:BS},
	$\Phi_d(\,\cdot\,;\nu_T)=T$, so inverse Szeg\H{o} recursion recovers all the
	coefficients just chosen.

	For $m_0\le n<d$, the polynomial of degree $n$ is
	$z^{n-m_0}T_0$, of radius $\min\{\lambda_0,\rad(P)\}$. In this
	range only the last appended coefficient can be nonzero, and
	$|\alpha_{d-1}(\nu_T)|=t\lambda^d\le\varepsilon b_*^{d-1}$.
	Together with \eqref{eq:bridge-descent}, this proves \textup{(ii)}.
\end{proof}

\begin{proof}[Proof of Theorem~\ref{thm:polygon-floor}]
Choose $\max\{0,\lambda-\delta\}<\lambda_0<\lambda$.
Lemma~\ref{lem:bridge} gives a polynomial $T$ of degree $d>m$ with
$\Phi_m(\,\cdot\,;\nu_T)=P_m$, $\rad(T)=\lambda$, and
\begin{equation}\label{eq:bridge-bounds}
 \min\{\lambda_0,\rad(P_m)\}\le r_n(\nu_T)<b_*,
 \qquad |\alpha_n(\nu_T)|\le\varepsilon b_*^n\quad (m\le n<d).
\end{equation}
For all sufficiently large $N$, take $T_N$ from
Lemma~\ref{lem:polygon-matching} and put $Q_N=Q(T_N)$. The measures
$\nu_{Q_N}$ and $\nu_T$ agree in their Verblunsky coefficients
through $\alpha_{d-1}$ and in their monic orthogonal polynomials
through degree $d$. Thus \eqref{eq:bridge-bounds} holds for
$\nu_{Q_N}$ and $r_d(\nu_{Q_N})=\lambda$. Lemma~\ref{lem:polygon-zeros}
gives simple zeros on $\T_\rho$ with arguments satisfying \eqref{eq:mesh},
and Lemma~\ref{lem:BS} gives $\Phi_N=Q_N$.

For $d\le n\le N$, Proposition~\ref{prop:floor} gives
$r_n(\nu_{Q_N})>\lambda-\delta$. For $m\le n<d$, the lower bound
in \eqref{eq:floor} follows from \eqref{eq:bridge-bounds} and
$\lambda_0>\lambda-\delta$.

Finally, fix $\rho<b'<b_*$. By \eqref{eq:reflected-approx} with
$S=1/b'$, we have $\|Q_N^*-T^*\|_{1/b'}=O((\rho/b')^N)$. Since
$\Phi_d=T$ and $\rad(T)=\lambda<b'$, Proposition~\ref{prop:approx-control}
with $b=b_*$ gives, for all sufficiently large $N$,
\[
  r_n(\nu_{Q_N})<b_*,
  \qquad |\alpha_n(\nu_{Q_N})|\le\varepsilon(b')^n
            \le\varepsilon b_*^n \qquad(n\ge d).
\]
Together with \eqref{eq:bridge-bounds} these are the required upper
bounds for every $n\ge m$. Increasing $N_2$ if necessary gives
$N_2>\max\{d,C\}$.
\end{proof}

\section{Realizing every pair of limiting radii}\label{sec:pairs}

We concatenate finite extensions, always preserving the coefficients
already chosen. Stage $k\ge1$ of a construction starts from the
polynomial $P=\Phi_{M_{k-1}}$ reached so far and appends a finite block
of coefficients, ending at a degree $M_k>M_{k-1}$. Since $\Phi_n$
depends only on $\alpha_0,\ldots,\alpha_{n-1}$, later stages never
change earlier polynomials. The blocks therefore define a sequence in
$\D^{\N_0}$, hence a unique nontrivial measure by Verblunsky's theorem,
and every identity at a fixed degree proved during the construction
holds for this measure. When a construction requires $m\ge1$, an empty
prescribed prefix is first augmented by $\alpha_0=0$.

One staged construction (Proposition~\ref{prop:staged}) gives all cases
$a<b$ of Theorem~\ref{thm:all-pairs}. The diagonal $a=b$ is treated in
Section~\ref{subsec:diagonal}, together with part (iv). The regularity
of the measure is read off from the size of the appended coefficients,
by \eqref{eq:beurling}, \eqref{eq:smooth}, and \eqref{eq:analytic}.

\subsection{The staged construction}\label{subsec:staged}

When $b<1$, the appended coefficients will decay geometrically. When
$b=1$ this is impossible, because $\limsup r_n=1$ forces
$\limsup|\alpha_n|^{1/n}=1$ (Theorem~\ref{prop:b-less-1}). Instead,
we keep them below an arbitrary prescribed \emph{envelope}, by which we
mean a sequence $(e_n)_{n\ge0}$ in $(0,1)$ with $e_n^{1/n}\to1$.

\begin{proposition}[Staged construction]\label{prop:staged}
Let $0\le a<b\le1$, let $m\ge0$ and $\beta_0,\ldots,\beta_{m-1}\in\D$,
and, if $b=1$, let $(e_n)_{n\ge0}$ be an envelope.
\begin{enumerate}[label=\textup{(\Alph*)},leftmargin=2.4em]
\item \emph{Free radii.} There is a nontrivial probability measure
$\mu$ on $\T$ with $\alpha_j(\mu)=\beta_j$ for $0\le j<m$ such that
\begin{equation}\label{eq:staged-limits}
 \liminf_{n\to\infty}r_n=a,\qquad\limsup_{n\to\infty}r_n=b,
\end{equation}
$r_n>a$ for all sufficiently large $n$, and
\begin{equation}\label{eq:staged-decay}
 \limsup_{n\to\infty}|\alpha_n|^{1/n}<1\quad\text{if }b<1,
 \qquad\qquad
 |\alpha_n|\le e_n\ \ (n\ge m)\quad\text{if }b=1 .
\end{equation}
\item \emph{Prescribed circles.} For every sequence $(\rho_k)_{k\ge1}$
in $(0,1)$ with $\liminf_k\rho_k\ge a$ and $\limsup_k\rho_k\le b$, there
are a nontrivial probability measure $\mu$ on $\T$ with
$\alpha_j(\mu)=\beta_j$ for $0\le j<m$, satisfying
\eqref{eq:staged-limits} and \eqref{eq:staged-decay}, and degrees
$n_1<n_2<\cdots$ such that all zeros of $\Phi_{n_k}$ are simple, have
modulus exactly $\rho_k$, and can be written as in
Theorem~\ref{thm:all-pairs}(iii), with \eqref{eq:moving-grid}.
\end{enumerate}
\end{proposition}
\begin{proof}
If $m=0$, first set $\alpha_0=0$, so that $m\ge1$ and $P_m=\Phi_m$ is
defined. If $b<1$, put $c:=(1+b)/2$. Recall that
$r_{n+1}\ge|\alpha_n|^{1/(n+1)}$, by \eqref{eq:lower}.

\emph{Levels.} In (A), put $\lambda_k:=a+(b-a)/(k+1)$, so that
$a<\lambda_k<b$ and $\lambda_k\to a$. In (B), put
\[
 \lambda_k:=\Bigl(1-\frac1{k+2}\Bigr)\min\Bigl\{\rho_k,\,a+\frac1k\Bigr\},
 \qquad\delta_k:=\frac1k ;
\]
then $0<\lambda_k<\rho_k$, and $\lambda_k\to a$ because
$\liminf_k\rho_k\ge a$.

In case (A) we stop a descent at the level $\lambda_k$.
In case (B) the same level is attained at an intermediate
degree, after which the extension continues to the prescribed
circle $\T_{\rho_k}$.

\emph{Stage $k$.} Let $P=\Phi_M$, $M=M_{k-1}$, be the polynomial
reached so far, with $M_0=m$, and let $s_k:=\rad(P)$ be the starting
radius of the stage. The target radius of the stage is $\rho:=\rho_k$
in (B) and $\rho:=\lambda_k/2$ in (A).

\emph{Step 1: ceiling and tolerance.} If $b<1$, put
\[
 x_k:=\max\{b,s_k,\rho\},\qquad
 b_k^*:=x_k+\frac{1-x_k}{k+1},\qquad t_k:=1 .
\]
If $b=1$, choose any $b_k^*\in(\max\{s_k,\rho\},1)$ and put
$t_k:=\inf_{n\ge M}e_n\,(b_k^*)^{-n}$. This infimum is positive,
because its terms are positive and tend to infinity
($e_n^{1/n}\to1>b_k^*$). In both cases $\max\{s_k,\rho\}<b_k^*<1$, and
when $b=1$ every coefficient of index $n\ge M$ satisfies
\begin{equation}\label{eq:staged-envelope}
 |\alpha_n|\le t_k\,(b_k^*)^n\quad\Longrightarrow\quad|\alpha_n|\le e_n .
\end{equation}

\emph{Step 2 in case \textup{(B)}.} Apply
Theorem~\ref{thm:polygon-floor} to $P$ with $\rho=\rho_k$,
$b_*=b_k^*$, $\varepsilon=t_k$, $\lambda=\lambda_k$, and
$\delta=\delta_k$. It provides a polynomial in every sufficiently
large degree. Let $V_k$ and $C_k$ be its constants in \eqref{eq:mesh},
choose such a degree $n_k>k\max\{V_k,C_k,1\}$, and append the
coefficients of indices $M\le n<n_k$ of the Bernstein--Szeg\H{o}
measure of that polynomial. Put $E_k:=n_k$. 
Then all zeros of $\Phi_{n_k}$ are simple and lie on
$\T_{\rho_k}$. Moreover, \eqref{eq:mesh} gives
\[
 \left|\theta_{j,k}-\frac{2\pi j}{n_k}\right|
 \le\frac{V_k}{n_k}<\frac1k,
 \qquad
 \left|
 \frac{n_k}{2\pi}(\theta_{j+1,k}-\theta_{j,k})-1
 \right|
 \le\frac{C_k}{n_k}<\frac1k.
\]
This proves \eqref{eq:moving-grid}. Moreover, by \eqref{eq:floor},
\eqref{eq:controlled-radii}, and \eqref{eq:controlled-pointwise},
\begin{equation}\label{eq:block-B}
 \min\{\lambda_k,s_k\}-\delta_k<r_n<b_k^*\quad(M\le n\le E_k),
 \qquad
 |\alpha_n|\le t_k\,(b_k^*)^n\quad(M\le n<E_k),
\end{equation}
and $r_n=\lambda_k$ for some $M<n<E_k$.

\emph{Step 2 in case \textup{(A)}.} If $s_k<\lambda_k$, append
nothing and put $E_k:=M$. Otherwise, apply
Theorem~\ref{thm:controlled-extension} to $P$ with $\rho=\lambda_k/2$,
$b_*=b_k^*$, and $\varepsilon=t_k$, and denote the radii and the
coefficients of the resulting measure by $\widetilde r_n$ and
$\widetilde\alpha_n$. Since $\widetilde r_M=s_k\ge\lambda_k$ and the
radius at the endpoint is $\lambda_k/2$, there is a first degree
$d_k>M$ with $\widetilde r_{d_k}<\lambda_k$. Append $\widetilde\alpha_n$
for $M\le n\le d_k-2$; then $r_n=\widetilde r_n$ for $M\le n\le d_k-1$.
Apply Lemma~\ref{lem:ivt} to $\Phi_{d_k-1}$ and
$\beta=\widetilde\alpha_{d_k-1}$. The radius of $p_t$ is
$\widetilde r_{d_k-1}\ge\lambda_k$ at $t=0$ and
$\widetilde r_{d_k}<\lambda_k$ at $t=1$, so it equals $\lambda_k$ for
some $t\in[0,1)$. Append $\alpha_{d_k-1}:=t\,\widetilde\alpha_{d_k-1}$
and put $E_k:=d_k$. Thus, whenever $s_k\ge\lambda_k$,
\eqref{eq:controlled-radii} and \eqref{eq:controlled-pointwise}
give
\begin{equation}\label{eq:block-A}
 \lambda_k\le r_n<b_k^*\quad(M\le n\le E_k),\qquad r_{E_k}=\lambda_k,
 \qquad
 |\alpha_n|\le t_k\,(b_k^*)^n\quad(M\le n<E_k).
\end{equation}
If $s_k<\lambda_k$, the block is empty and
$r_{E_k}=s_k<\lambda_k$.

\emph{Step 3: the return.} If $b<1$ and $r_{E_k}<b$, apply
Lemma~\ref{lem:ivt} to $\Phi_{E_k}$ and $\beta=c^{E_k+1}$. The radius
of $p_t$ is $r_{E_k}<b$ at $t=0$ and at least $c>b$ at $t=1$, so it
equals $b$ for some $t\in(0,1)$. Append $\alpha_{E_k}:=t\,c^{E_k+1}$
and put $M_k:=E_k+1$; thus $r_{M_k}=b$. If $b<1$ and $r_{E_k}\ge b$,
append nothing and put $M_k:=E_k$. If $b=1$, append
$\alpha_{E_k}:=e_{E_k}$ and put $M_k:=E_k+1$; thus
$r_{M_k}\ge e_{E_k}^{1/(E_k+1)}$.

In all cases $M_k>M_{k-1}$. Hence the stages define a nontrivial
probability measure $\mu$ with the prescribed prefix, and in (B) the
polynomials $\Phi_{n_k}$ have the required zeros. It remains to verify
\eqref{eq:staged-limits}, \eqref{eq:staged-decay}, and, in (A), that
$r_n>a$ for large $n$.

\emph{Starting radii.} For $k\ge2$ and $b<1$, we have $s_k=b$ in (A)
and $s_k=\max\{b,\rho_{k-1}\}$ in (B), by the return rule. Thus
$s_k\to b$ in either case. For $b=1$ the same limit follows from
$e_{E_{k-1}}^{1/(E_{k-1}+1)}\le s_k<1$ and $E_{k-1}\to\infty$.
In particular, in (A) we have $s_k\ge\lambda_k$
for all large $k$, since $\lambda_k\le\lambda_1<b$; thus only finitely
many blocks are empty.

\emph{The lower limit.} In (A), for large $k$ all radii $r_n$ with
$M_{k-1}\le n\le E_k$ are at least $\lambda_k>a$, by
\eqref{eq:block-A}, and the return radius $r_{M_k}=s_{k+1}$ exceeds $a$
as well. Hence $r_n>a$ for all large $n$, and $r_{E_k}=\lambda_k\to a$
gives $\liminf r_n=a$. In (B), the lower bound in \eqref{eq:block-B}
tends to $a$, because $\lambda_k\to a$, $s_k\to b>a$, and
$\delta_k\to0$; the return radii $s_{k+1}$ tend to $b$. Hence
$\liminf r_n\ge a$, and the degrees with $r_n=\lambda_k$ give equality.

\emph{The upper limit.} Since $r_{M_{k-1}}=s_k\to b$, we have
$\limsup r_n\ge b$, and this settles the case $b=1$. Let $b<1$. Then
$x_k\to b$, because $s_k\to b$ and the targets $\rho$ satisfy
$\limsup\rho\le b$; hence $b_k^*\to b$. By \eqref{eq:block-B} in case (B) and \eqref{eq:block-A}
in case (A), all radii in every sufficiently late block
are smaller than $b_k^*$. Whenever a return step
is needed, its radius is $b<b_k^*$ as well. Thus
$\limsup r_n\le b$.

\emph{The coefficients.} Rescaling a coefficient by Lemma~\ref{lem:ivt}
does not increase its modulus. If $b<1$, every appended coefficient
therefore satisfies $|\alpha_n|\le(b_k^*)^n$, in the block of stage $k$,
or $|\alpha_n|\le c^{n+1}$, at a return. Since $b_k^*\to b<c$, this
gives $\limsup|\alpha_n|^{1/n}\le c<1$. If $b=1$, every appended
coefficient satisfies $|\alpha_n|\le e_n$: in the blocks by
\eqref{eq:staged-envelope}, and at the returns by definition.
\end{proof}

\begin{remark}[The case $a=0$]\label{rem:a-zero}
If $a=0$, the lower bound is not needed in part (B), and
Theorem~\ref{thm:controlled-extension} can replace
Theorem~\ref{thm:polygon-floor} in Step~2. Indeed, inserting the
numbers $1/j$, $j\ge2$, as additional terms of the sequence $(\rho_k)$
preserves the hypothesis and only strengthens the conclusion (the index
$k$ in \eqref{eq:moving-grid} does not decrease), so we may assume that
$\liminf_k\rho_k=0$. Theorem~\ref{thm:controlled-extension}, with the
same $\rho$, $b_*$, and $\varepsilon$, gives \eqref{eq:block-B} without
its lower bound; the numbers $\lambda_k$ and $\delta_k$ are not used.
The rest of the proof is unchanged, except that $\liminf r_n=0$ now
follows from $r_{n_k}=\rho_k$.
\end{remark}

\subsection{Regularity of the density when $a<b$}
\label{subsec:proof-A}

\begin{proof}[Proof of Theorem~\ref{thm:all-pairs}\textup{(i)--(iii)} for $a<b$]
\emph{The case $b<1$.} The measures of Proposition~\ref{prop:staged}
satisfy $\limsup|\alpha_n|^{1/n}<1$, so they have a strictly positive
real-analytic density, by \eqref{eq:analytic}. Part (A) of the
proposition gives the first assertion of the theorem with (i), together
with $r_n>a$ for all large $n$, and part (B) gives (iii).

\emph{The case $b=1$.} Let $\omega$ be a weight function with
$\omega(t)=o(t)$. Then $e_n:=e^{-\omega(n)}(n+2)^{-2}$ is an envelope,
because $\omega(n)/n\to0$. The measures of
Proposition~\ref{prop:staged} for this envelope satisfy
\[
 \sum_{n\ge0}e^{\omega(n)}|\alpha_n|\le\sum_{n<m}e^{\omega(n)}|\beta_n|
 +\sum_{n\ge m}\frac1{(n+2)^2}<\infty ,
\]
so $d\mu=w\,dm$ with $w$ strictly positive and $w\in A_\omega$, by
\eqref{eq:beurling}. Part (A) gives the first assertion of the theorem
with the regularity in (ii), together with $r_n>a$ for all large $n$,
and part (B) gives (iii).

\emph{Examples.} For $\omega(t)=\sqrt t$, we get
$|\hat w(n)|\le Ce^{-\sqrt{|n|}}$, so $\sum_n|n|^p|\hat w(n)|<\infty$ for every $p$
and $w\in C^\infty(\T)$. 

The weight $\omega(t)=t/\log(e+t)$ is increasing, concave,
and sublinear at infinity. Since $\omega(0)=0$, it is also
subadditive. 

For every $f\in A_\omega$, termwise differentiation gives
\[
 \left\|\frac{d^k}{d\theta^k}f(e^{i\theta})\right\|_\infty
 \le \|f\|_{A_\omega}\sup_{t\ge0}t^ke^{-\omega(t)},
 \qquad \|f\|_{A_\omega}:=\sum_{n\in\Z}e^{\omega(|n|)}|\hat f(n)| .
\]
For $k\ge1$, let $\xi_k$ be a point at which the supremum
is attained. Then $\xi_k\omega'(\xi_k)=k$. Since
$\omega'(t)\sim1/\log t$ as $t\to\infty$, we have
$\xi_k\sim k\log k$ as $k\to\infty$. Consequently, for some
constant $C>0$,
\[
 \sup_{t\ge0}t^ke^{-\omega(t)}
 \le \xi_k^k\le C^k k^k\log^k(k+e).
\]
The sequence $k^k\log^k(k+e)$ is quasianalytic
by \cite[Example~3.10(2)]{Rainer2022}. Hence every
$f\in A_\omega$ belongs to the corresponding quasianalytic
Denjoy--Carleman class. Every real-analytic function on $\T$ belongs to this
$A_\omega$, since $\omega(t)=o(t)$. The inclusion is proper:
the function with Fourier coefficients
$\hat f(n)=e^{-2\omega(|n|)}$ belongs to $A_\omega$ and is
not real-analytic.
\end{proof}

\begin{remark}[Arbitrary subexponential decay]\label{prop:slow-decay}
By Theorem~\ref{prop:b-less-1}, $\limsup r_n=1$ forces
$$\limsup|\alpha_n|^{1/n}=1.$$ Proposition~\ref{prop:staged}(A) with $b=1$
shows that every envelope is compatible with this behavior, even when
the lower limiting radius is prescribed: for every $a\in[0,1)$, every
prefix $\beta_0,\ldots,\beta_{m-1}$, and every envelope $(e_n)$ there is
a measure with this prefix, $\liminf r_n=a$, $\limsup r_n=1$, and
$|\alpha_n|\le e_n$ for $n\ge m$. The same holds for $a=1$: put
$\alpha_n:=e_n$ for $n\ge m$; then $1>r_{n+1}\ge e_n^{1/(n+1)}\to1$ by
\eqref{eq:lower}. If $\sum_n(n+1)^pe_n<\infty$ for every $p\ge0$, the
density is strictly positive and $C^\infty$, by \eqref{eq:smooth}.
\end{remark}

\subsection{All zeros when $a=b$: proof of Theorem~\ref{thm:all-pairs}(iv)}
\label{subsec:diagonal}

For $0<a<1$ the finite extension theorem already gives a measure with
$r_n=a$ for all large $n$. Being a Bernstein--Szeg\H{o} measure, it
also gives $n-N$ zeros at the origin in degree $n>N$. To make every
zero approach $\T_a$, we choose a weight whose reciprocal Szeg\H{o}
function has a single pole for $0<a<1$. We first record two facts about zeros near
a circle.
\begin{lemma}[Zero-counting measures near a circle]\label{lem:counting}
Let $\mu$ be a nontrivial probability measure on $\T$ and $0<a\le1$.
Assume that $\Phi_n^*\to F$ uniformly on some disk $|z|\le r_0$,
$r_0>0$, where $F$ has no zeros in this disk, and that
\[
 \max\bigl\{\,\bigl||z|-a\bigr|:\ \Phi_n(z)=0\,\bigr\}\longrightarrow0 .
\]
Then $\tau_n\to m_a$ weakly.
\end{lemma}
\begin{proof}
By \eqref{eq:log-power-sums},
\[
  \int \bar\zeta^{\,k}\,d\tau_n(\zeta)
  =-\frac{k}{n}\,[z^k]\log\Phi_n^*,\qquad k\ge1.
\]
Since $\Phi_n^*(0)=1$, the limit $F$ is nonzero in a
sufficiently small disk about the origin. On a smaller closed
disk the logarithms normalized to vanish at zero converge
uniformly to $\log F$. Their Taylor coefficients of each
fixed order are therefore bounded, and the integral tends to zero.
Let $\tau$ be a weak limit point of $(\tau_n)$; it exists
because the measures are supported in $\overline\D$. By the second
assumption, $\tau$ is a probability measure on $\T_a$, and
$\int\bar\zeta^{\,k}\,d\tau=0$ for all $k\ge1$. Taking conjugates, all
Fourier coefficients of $\tau$ of nonzero order vanish, so
$\tau=m_a$.
\end{proof}

\begin{lemma}[No small zeros]\label{lem:no-small-zeros}
Let $\mu$ be a nontrivial probability measure on $\T$ and $0<R\le1$. Assume:
\begin{itemize}[leftmargin=2em]
 \item $\alpha_n\ne0$ for $n\ge n_0$, and $\alpha_{n+1}/\alpha_n\to Re^{i\varphi}$;
 \item $\Phi_n^*\to F$ uniformly on every disk $|z|\le r$, $r<R$, where $F$ has
 no zeros in $|z|<R$.
\end{itemize}
Then $\liminf_n\min\{|z|:\Phi_n(z)=0\}\ge R$.
\end{lemma}
\begin{proof}
Fix $0<r<1$ and choose $0<\epsilon<R(1-r)$, so that
$q:=rR/(R-\epsilon)<1$; enlarging $n_0$,
we may assume $|\alpha_{k+1}/\alpha_k|\ge R-\epsilon$ for $k\ge n_0$. Unrolling
\eqref{eq:szego} from degree $n_0$,
\[
 \frac{\Phi_n(z)}{-\bar\alpha_{n-1}}
 =\sum_{j=0}^{n-1-n_0}\frac{\bar\alpha_{n-1-j}}{\bar\alpha_{n-1}}\,z^j\,
 \Phi_{n-1-j}^*(z)-\frac{z^{n-n_0}\Phi_{n_0}(z)}{\bar\alpha_{n-1}} .
\]
On $|z|\le rR$, the $j$-th term is bounded by $Cq^j$, because the
$\Phi_k^*$ are uniformly bounded there. For fixed $j$ it converges to
$(e^{i\varphi}z/R)^jF(z)$. The last term is at most
$C(rR)^n/|\alpha_{n-1}|\to0$, since $|\alpha_n|^{1/n}\to R$. By dominated
convergence,
\[
 \frac{\Phi_n(z)}{-\bar\alpha_{n-1}}\longrightarrow\frac{F(z)}{1-e^{i\varphi}z/R}
 \qquad\text{uniformly on }|z|\le rR .
\]
The limit is bounded away from zero on $|z|\le rR$.
Hence $\Phi_n$ has no zeros there for all sufficiently
large $n$. Letting $r\uparrow1$ proves the assertion.
\end{proof}

For $0\le a<1$ and $\vec\lambda\in\R^{2m}$, let $\sigma_{\vec\lambda}$ be the
probability measure proportional to $|1-az|^2e^{\vec\lambda\cdot\vec X}dm$,
with $\vec X$ as in \eqref{eq:X}.

\begin{lemma}[Moment matching for the diagonal case]\label{lem:single-pole}
Let $P_m$ be stable and monic of degree $m\ge1$, and $0\le a<1$. There is
$\vec\lambda^*\in\R^{2m}$ with $\Phi_m(\,\cdot\,;\sigma_{\vec\lambda^*})=P_m$.
\end{lemma}
\begin{proof}
Put $\vec q=\Mom(\nu_{P_m})$ and
$A(\vec\lambda)=\log\int e^{\vec\lambda\cdot\vec X}|1-az|^2dm$. By
Lemma~\ref{lem:means}(b), applied to $g=\log|1-az|^2$, $A$ is $C^2$ with
$\nabla A(\vec\lambda)=\Mom(\sigma_{\vec\lambda})$ and positive definite
Hessian, so $G(\vec\lambda)=A(\vec\lambda)-\vec\lambda\cdot\vec q$ is strictly
convex. It suffices to show that $G$ is coercive: its minimizer then satisfies
$\Mom(\sigma_{\vec\lambda^*})=\vec q$, and Lemma~\ref{lem:moments} gives the
claim.

For a unit vector $\vec u$ put $\gamma(\vec u)=\max_\theta\vec u\cdot\vec X(\theta)$.
Since $\nu_{P_m}$ has a positive continuous density and $\vec u\cdot\vec X$ is
not constant, $\vec u\cdot\vec q<\gamma(\vec u)$. By compactness,
$\delta:=\min_{|\vec u|=1}(\gamma(\vec u)-\vec u\cdot\vec q)>0$. Let
$\vec\lambda=t\vec u$ with $t>0$, and let $\theta^*$ maximize $\vec u\cdot\vec X$.
On the arc $|\theta-\theta^*|\le\delta/(2L)$, where $L$ is a Lipschitz constant of
$\vec X$, we have $\vec u\cdot\vec X\ge\gamma(\vec u)-\delta/2$. Also
$|1-az|^2\ge(1-a)^2$. Hence
\[
 G(t\vec u)\ge t\bigl(\gamma(\vec u)-\tfrac\delta2-\vec u\cdot\vec q\bigr)
 +\log\frac{(1-a)^2\delta}{2\pi L}\ge\frac{t\delta}2-C\longrightarrow\infty,
\]
uniformly in $\vec u$.
\end{proof}

\begin{lemma}[Ratio asymptotics for a single pole]\label{lem:ratio-pole}
	Let $U$ be a polynomial with $U(0)=0$, let $|\zeta|>1$, and let $\mu$ be
	the probability measure proportional to $|z-\zeta|^2\,|e^{U}|^2\,dm$.
	Then there is $\delta\in(0,1)$ such that
	\[
	\alpha_{n-1}(\mu)=-\bar c\,\zeta^{-n}\,\bigl(1+O(\delta^n)\bigr),\qquad
	c:=\bigl(1-|\zeta|^{-2}\bigr)\,e^{U(1/\bar\zeta)-\overline{U(\zeta)}}\ne0 .
	\]
	In particular, $\alpha_n(\mu)\ne0$ for all large $n$, and
	$\alpha_n(\mu)/\alpha_{n-1}(\mu)\to1/\zeta$.
\end{lemma}
\begin{proof}
	We apply \cite[Corollary~3]{MFMS} to the unnormalized weight
$w(z)=|z-\zeta|^2|e^{U(z)}|^2$. Normalizing the measure leaves its
monic polynomials and Verblunsky coefficients unchanged. The convention
in \cite{MFMS} agrees with \eqref{verbcoeff}.
Its Szeg\H{o} function in $\D$ is
	\[
	D_{\mathrm i}(z)=|\zeta|\,\Bigl(1-\frac z\zeta\Bigr)\,e^{U(z)} ,
	\]
	because the right side is analytic and zero-free in a neighborhood of
	$\overline\D$, positive at the origin, and of modulus $\sqrt w$ on $\T$.
	With $z_0:=1/\bar\zeta$, the exterior Szeg\H{o} function of
	\cite[(5)]{MFMS} is therefore
	\[
	D_{\mathrm e}(z)=\frac1{\overline{D_{\mathrm i}(1/\bar z)}}
	=\frac{z\,e^{-\overline{U(1/\bar z)}}}{|\zeta|\,(z-z_0)} .
	\]
	Its only pole in $\C\setminus\{0\}$ is the simple pole at $z_0$,
 where $|z_0|=1/|\zeta|<1$. Thus the
	hypotheses of \cite[Theorem~3]{MFMS} hold, with a single pole of
	multiplicity one, and \cite[Corollary~3]{MFMS} gives, for some
	$\delta\in(0,1)$,
	\[
	\alpha_n(\mu)=-\overline{z_0^{\,n}\,D_{\mathrm i}(z_0)\,
		\widehat D_{\mathrm e}(z_0)}+O\bigl((\delta/|\zeta|)^n\bigr),
	\qquad
	\widehat D_{\mathrm e}(z_0):=\lim_{z\to z_0}(z-z_0)\,D_{\mathrm e}(z).
	\]
	Here $D_{\mathrm i}(z_0)=|\zeta|\,(1-|\zeta|^{-2})\,e^{U(1/\bar\zeta)}$ and
	$\widehat D_{\mathrm e}(z_0)=z_0\,e^{-\overline{U(\zeta)}}/|\zeta|$, so that
	$D_{\mathrm i}(z_0)\,\widehat D_{\mathrm e}(z_0)=c\,z_0$, and
	$\overline{c\,z_0^{\,n+1}}=\bar c\,\zeta^{-n-1}$. Replacing $n$ by $n-1$
	gives the assertion.
\end{proof}

\begin{proof}[Proof of Theorem~\ref{thm:all-pairs}(iv)]
\emph{Case $0\le a<1$.} If the prefix is empty, first set $\alpha_0=0$.
Take $\mu=\sigma_{\vec\lambda^*}$ from Lemma~\ref{lem:single-pole} and
write $U=U_{\vec\lambda^*}$ as in \eqref{eq:U}. The density of $\mu$
is proportional to $|(1-az)e^U|^2$, hence strictly positive and
real-analytic. Since $(1-az)e^U$ is zero-free near $\overline\D$ and
equals $1$ at zero, Szeg\H{o}'s theorem gives
\[
 \Phi_n^*\longrightarrow F(z):=\frac{e^{-U(z)}}{1-az}
 \qquad\text{locally uniformly in }\D .
\]

If $a=0$, $F=e^{-U}$ is entire and zero-free. For every $S>1$,
Lemma~\ref{lem:tail} with $P=1$ and $\eta=\|F-1\|_S$ gives
$\limsup_n|\alpha_n|^{1/n}\le S^{-1}$. Thus the limsup is zero. The
entire limit in Theorem~\ref{prop:b-less-1}(b) agrees with $F$
on $\D$ and hence everywhere. Since it has no zeros, $r_n\to0$,
which also gives $\tau_n\to\delta_0$.

For $0<a<1$, use $|1-az|^2=a^2|z-1/a|^2$.
Lemma~\ref{lem:ratio-pole} with $\zeta=1/a$ gives
$\alpha_n\ne0$ for large $n$ and $\alpha_{n+1}/\alpha_n\to a$. In particular
$\limsup|\alpha_n|^{1/n}=a$. Since $F$ has no zeros in $|w|<1/a$,
Theorem~\ref{prop:b-less-1} gives $\limsup r_n=a$. Lemma~\ref{lem:no-small-zeros},
with $R=a$, gives $\liminf_n\min|z|\ge a$, where the minimum is over the zeros of
$\Phi_n$. Hence all zeros converge uniformly to $|z|=a$, and
Lemma~\ref{lem:counting} gives $\tau_n\to m_a$.

\emph{Case $a=1$.} Let $\omega$ be a weight function with
$\omega(t)=o(t)$, and put
\[
 u_n:=\frac1n\sum_{j=n}^{2n-1}\omega(j),\qquad n\ge1 .
\]
Since $\omega$ is nondecreasing, $\omega(n)\le u_n\le\omega(2n)$; in
particular $u_n=o(n)$. Moreover,
\[
 u_{n+1}-u_n=\frac{\omega(2n)+\omega(2n+1)-\omega(n)-u_n}{n+1}\longrightarrow0 .
\]
After the prescribed prefix, set
\[
 \alpha_n:=\exp\bigl(-u_n-\sqrt{n+1}\,\bigr),\qquad n\ge\max\{m,1\},
\]
and $\alpha_0:=0$ if $m=0$. Since $u_n\ge\omega(n)$, the sequence $e^{\omega(n)}|\alpha_n|$ is
summable, so \eqref{eq:beurling} gives a strictly positive density
$w\in A_\omega$. The difference estimate for $u_n$ gives
$\alpha_{n+1}/\alpha_n\to1$. Moreover, Szeg\H{o}'s theorem gives
$\Phi_n^*\to D(0)/D$ locally uniformly in $\D$, and the limit has no
zeros there.
Lemma~\ref{lem:no-small-zeros} with $R=1$ shows that the minimal zero
modulus tends to $1$, so all zeros converge to $\T$, and
Lemma~\ref{lem:counting} gives $\tau_n\to m_1$.
\end{proof}

\subsection{Zeros accumulating throughout an annulus}

\begin{proof}[Proof of Corollary~\ref{cor:dense}]
For $a=b$, Theorem~\ref{thm:all-pairs}(iv) gives $\tau_n\to m_a$.
Suppose $a<b$. In Theorem~\ref{thm:all-pairs}(iii) take for $(\rho_k)$
an enumeration of $\mathbb Q\cap(a,b)$. 

Let $g\in C(\overline\D)$ have modulus of continuity $\varpi$.
By \eqref{eq:moving-grid}, each zero
$\rho_ke^{i\theta_{j,k}}$ is within $1/k$ of
$\rho_ke^{2\pi ij/n_k}$. Comparing first with the regular
$n_k$-gon and then with the corresponding Riemann sum for
the arclength integral, we obtain
\[
\left|\int g\,d\tau_{n_k}-\int g\,dm_{\rho_k}\right|
\le\varpi(1/k)+\varpi(2\pi/n_k).
\]
Indeed, write $z_j=\rho_k e^{i\theta_{j,k}}$ for the zeros of
$\Phi_{n_k}$, put $v_j=\rho_k e^{2\pi ij/n_k}$, and let $I_j$
be the arc $\{\rho_k e^{i\theta}:2\pi j/n_k\le\theta<2\pi(j+1)/n_k\}$, so that
$m_{\rho_k}(I_j)=1/n_k$. Since $|e^{is}-e^{it}|\le|s-t|$ and $\rho_k<1$, we
have $|z_j-v_j|\le1/k$, and $|w-v_j|\le2\pi/n_k$ for $w\in I_j$ by \eqref{eq:moving-grid}. Hence
\[
 \int g\,d\tau_{n_k}-\int g\,dm_{\rho_k}
 =\frac1{n_k}\sum_{j}\bigl(g(z_j)-g(v_j)\bigr)
 +\sum_{j}\int_{I_j}\bigl(g(v_j)-g(w)\bigr)\,dm_{\rho_k}(w) ,
\]
where the first average is at most $\varpi(1/k)$ and the second sum at most
$\sum_jm_{\rho_k}(I_j)\,\varpi(2\pi/n_k)=\varpi(2\pi/n_k)$ in modulus.

For each $s\in[a,b]$ choose $k_l\to\infty$ with $\rho_{k_l}\to s$.
Since $\int_\T g(\rho z)\dm(z)$ is continuous in $\rho$ down to $0$,
we obtain $\tau_{n_{k_l}}\to m_s$.

In either case, every open neighborhood of a point of $\supp m_s$
has positive $m_s$-measure. Weak convergence therefore puts a zero
in that neighborhood at every sufficiently large degree of the
chosen subsequence.
\end{proof}

\subsection{Generic oscillation}

\begin{proof}[Proof of Corollary~\ref{prop:generic}]
Work in $\D^{\N_0}$ or in any fixed-prefix slice. Both spaces are
completely metrizable. Let $d_H$ be the Hausdorff distance  on nonempty compact subsets of
$\overline\D$. For rational $s\in(0,1)$ and integers $k,K\ge1$, put
\[
 \mathcal O_{s,k,K}=\bigcup_{n\ge K}\{\alpha:d_H(Z_n,\T_s)<1/k\}.
\]
This set is open. Indeed, $\Phi_n$ depends continuously on the first
$n$ coefficients by \eqref{eq:szego}, and the roots of a monic
polynomial of fixed degree vary continuously as a multiset.

Every nonempty basic open set contains a sequence together with all
extensions of some finite prefix of that sequence. 

For every sufficiently large $N$, Theorem~\ref{lem:extension}
provides an extension of this prefix for which all zeros of
$\Phi_N$ lie on $\T_s$, with largest angular gap tending to
zero as $N\to\infty$, by \eqref{eq:mesh}. Choosing $N\ge K$
sufficiently large gives $d_H(Z_N,\T_s)<1/k$. Thus
$\mathcal O_{s,k,K}$ is dense, also in the prescribed slice.

By Baire's theorem the intersection over $s,k,K$ is a dense
$G_\delta$. For any sequence in this intersection and any $t\in[0,1]$,
choose rational $s_j\in(0,1)$ tending to $t$ and successively choose
$n_j>n_{j-1}$ with $d_H(Z_{n_j},\T_{s_j})<1/j$. Then $Z_{n_j}$
converges in Hausdorff distance to the circle of radius $t$ (to
$\{0\}$ if $t=0$), since the distance between concentric circles is the
difference of their radii in absolute value. Hence $r_{n_j}\to t$ and
every point of that circle is a limit of zeros at these degrees.
\end{proof}

\begin{remark}
This is a statement about the product topology of Verblunsky
sequences, not about genericity in a topology on smooth densities.
The smooth examples above and the Baire-category conclusion are
separate consequences of finite extension.
\end{remark}

\section{Norm asymptotics and the set of limiting radii}
\label{sec:balayage}

We now turn to the restrictions imposed by orthogonality.
The main observation is that if, along a subsequence of
degrees, all zeros stay in a fixed smaller disk, then the
norms of the monic orthogonal polynomials have the same
root asymptotics along this subsequence as for a regular
measure on $\T$. We first establish this fact and deduce
Theorem~\ref{thm:restrictions}. We then consider its
consequences for zeros that escape the support of a
limiting zero distribution.

\subsection{Norm asymptotics and balayage}

For a probability measure $\sigma$ on $\overline\D$, its
balayage $\Bal(\sigma)$ onto $\T$ is the probability measure
on $\T$ satisfying
\[
\int_\T z^k\,d\Bal(\sigma)(z)
=\int_{\overline\D}\zeta^k\,d\sigma(\zeta),
\qquad k\ge1.
\]
Equivalently, one replaces every point mass in $\D$ by
harmonic measure on $\T$ at that point and leaves the part
of $\sigma$ on $\T$ unchanged. In particular,
$\Bal(\sigma)=m$ if and only if all complex moments of
$\sigma$ of positive order vanish.

For a finite positive Borel measure $\sigma$ on $\overline\D$ write
\[
U^\sigma(z):=\int\log\frac1{|z-\zeta|}\,d\sigma(\zeta)
\]
for its logarithmic potential. 	For $\varepsilon>0$ we also write
\[
U_\varepsilon^\sigma(z):=\int\log\frac1{\max\{|z-\zeta|,\varepsilon\}}\,d\sigma(\zeta).
\]
The truncated kernel is continuous and Lipschitz in $z$ with constant
$1/\varepsilon$, uniformly in $\zeta$. Hence
$U_\varepsilon^{\sigma_N}\to U_\varepsilon^\sigma$ uniformly on compact
sets whenever $\sigma_N\to\sigma$ weakly.

\begin{theorem}[Norm asymptotics and limiting zero distributions]
	\label{thm:norm-balayage}
	Let $\mu$ be a nontrivial probability measure on $\T$, and
	consider a subsequence of degrees $N\to\infty$. Recall that
	\[
	\varkappa_N=\|\Phi_N\|_{L^2(\mu)}^2
	=\prod_{j=0}^{N-1}(1-|\alpha_j|^2),
	\]
	and that $\tau_N$ denotes the normalized zero-counting measure of
	$\Phi_N$ defined in \eqref{eq:zero-counting}. All logarithms of
	$\Phi_N^*$ are normalized to vanish at the origin.
	\begin{enumerate}[label=\textup{(\alph*)},leftmargin=2.4em]
		\item Along the given subsequence,
		\[
		\varkappa_N^{1/N}\longrightarrow1
		\quad\Longleftrightarrow\quad
		\frac1N\log\Phi_N^*(z)\longrightarrow0
		\quad\text{uniformly on }\overline\D.
		\]
		Under these equivalent conditions, every weak limit $\tau$
		of the measures $\tau_N$ along the given subsequence satisfies
		\[
		\int\zeta^k\,d\tau(\zeta)=0,\qquad k\ge1,
		\]
		or, equivalently, has balayage $m$ onto $\T$.
		
		\item If $r_N\le\rho$ along the given subsequence, where
		$0<\rho<1$, then the equivalent conditions in \textup{(a)}
		hold. Moreover, every weak limit $\tau$ of the measures $\tau_N$
		along the given subsequence satisfies
		\[
		U^\tau(z)=-\log|z|,\qquad |z|>\rho,
		\]
		and
		\begin{equation}\label{balayagelimit}
			\frac1N\log\Phi_N^*(z)\longrightarrow0
			\qquad\text{locally uniformly in }\D_{1/\rho}.
		\end{equation}
	In particular,
	\begin{equation}\label{eq:exterior-roots}
		|\Phi_N(z)|^{1/N}\longrightarrow|z|
		\qquad\text{locally uniformly in }|z|>\rho.
	\end{equation}
	\end{enumerate}
\end{theorem}
\begin{proof}
	We first record an identity that will be used in both parts.
	Put $P=\Phi_N(\,\cdot\,;\mu)$. By Lemma~\ref{lem:BS},
	$\Phi_N(\,\cdot\,;\nu_P)=P$, so $\mu$ and $\nu_P$ have
	the same first $N$ Verblunsky coefficients by
	Lemma~\ref{lem:moments}. Hence, by \eqref{eq:norm} and
	Lemma~\ref{lem:BS},
	\begin{equation}\label{eq:norm-identity}
		\varkappa_N
		=\int_\T|\Phi_N|^2\,d\mu
		=C_P
		=\left(\int_\T|\Phi_N|^{-2}\dm\right)^{-1}.
	\end{equation}

\textup{(a)} Iterating the reversed Szeg\H{o} recurrence in \eqref{eq:szego}
gives
\[
\log\Phi_N^*(z)
=\sum_{j=0}^{N-1}
\log\left(1-\alpha_j\frac{z\Phi_j(z)}{\Phi_j^*(z)}\right),
\qquad |z|\le1 .
\]
Since $z\Phi_j/\Phi_j^*$ is a finite Blaschke product and
$|\log(1-w)|\le-\log(1-|w|)$ for $|w|<1$,
\[
\begin{aligned}
	\max_{|z|\le1}|\log\Phi_N^*(z)|
	&\le-\sum_{j=0}^{N-1}\log(1-|\alpha_j|)
	=-\log\varkappa_N+\sum_{j=0}^{N-1}\log(1+|\alpha_j|)\\
	&\le-\log\varkappa_N+\sqrt{-N\log\varkappa_N},
\end{aligned}
\]
where the last inequality follows from
$\log(1+|\alpha_j|)\le|\alpha_j|$, the Cauchy--Schwarz inequality, and
\[
\sum_{j=0}^{N-1}|\alpha_j|^2
\le-\sum_{j=0}^{N-1}\log(1-|\alpha_j|^2)
=-\log\varkappa_N.
\]
Conversely, since $|\Phi_N|=|\Phi_N^*|$ on $\T$,
\eqref{eq:norm-identity} gives
\[
0\le-\log\varkappa_N
=\log\int_\T|\Phi_N^*|^{-2}\dm
\le2\max_{|z|\le1}|\log\Phi_N^*(z)|.
\]
Dividing these estimates by $N$ proves the equivalence.

Next, for $z\in\D$,
\begin{equation}\label{eq:log-moments}
	\frac1N\log\Phi_N^*(z)
	=\int\log(1-\bar\zeta z)\,d\tau_N(\zeta)
	=-\sum_{k\ge1}\frac{z^k}{k}
	\int\bar\zeta^{\,k}\,d\tau_N(\zeta).
\end{equation}
Under the equivalent conditions, the left-hand side converges to
zero uniformly on $\overline\D$, and by Cauchy's estimate on $\T$ so
does each of its Taylor coefficients. Taking conjugates, for every
$k\ge1$,
\[
\int\zeta^k\,d\tau_N(\zeta)\longrightarrow0.
\]
Consequently, every weak limit $\tau$ of the measures $\tau_N$ has
vanishing complex moments of all positive orders. Since
balayage onto $\T$ preserves these moments, the balayage
of $\tau$ is $m$.

\medskip
	\textup{(b)} Since $\supp\tau_N\subset\overline{\D_\rho}$, every
	subsequence of the given one has a further subsequence along which
	$\tau_N\to\tau$ weakly. Fix such a subsequence and its limit $\tau$.
	Then $U^{\tau_N}\to U^\tau$ locally uniformly in
	$\C\setminus\overline{\D_\rho}$, in particular uniformly on $\T$.
	
	Since $|\Phi_N|=e^{-N U^{\tau_N}}$, \eqref{eq:norm-identity} gives
	\[
	\left(\int_\T e^{-2N U^{\tau_N}}\,d\mu\right)
	\left(\int_\T e^{2N U^{\tau_N}}\dm\right)=1.
	\]
	Taking $2N$-th roots,
	\begin{equation}\label{eq:norm-roots}
		\varkappa_N^{1/(2N)}=\|e^{-U^{\tau_N}}\|_{L^{2N}(\mu)},
		\qquad
		\|e^{-U^{\tau_N}}\|_{L^{2N}(\mu)}
		\,\|e^{U^{\tau_N}}\|_{L^{2N}(m)}=1.
	\end{equation}
	
	For any probability measure $\sigma$ on $\T$, uniform
	convergence of $U^{\tau_N}$ to $U^\tau$ on $\T$ gives
	\[
	\left|\|e^{\pm U^{\tau_N}}\|_{L^{2N}(\sigma)}
	-\|e^{\pm U^\tau}\|_{L^{2N}(\sigma)}\right|
	\le\|e^{\pm U^{\tau_N}}-e^{\pm U^\tau}\|_\T=o(1).
	\]
	Since the $L^p(\sigma)$ norms of a continuous function
	converge as $p\to\infty$ to its maximum modulus on
	$\supp\sigma$, letting $N\to\infty$ in \eqref{eq:norm-roots}
	we obtain
	\begin{equation}\label{eq:norm-limit}
		\lim_{N\to\infty}\varkappa_N^{1/(2N)}
		=\|e^{-U^\tau}\|_{L^\infty(\mu)}
		=\exp\Bigl(-\min_{\supp\mu}U^\tau\Bigr)
	\end{equation}
	and
	\[
	1=\|e^{-U^\tau}\|_{L^\infty(\mu)}\,\|e^{U^\tau}\|_{L^\infty(m)}
	=\exp\Bigl(\max_\T U^\tau-\min_{\supp\mu}U^\tau\Bigr).
	\]
	In other words,
	\[
	\min_{\supp\mu}U^\tau=\max_\T U^\tau,
	\]
	so $U^\tau$ attains its maximum on $\T$ at every point of
	$\supp\mu$. Since $\supp\mu$ is infinite and the restriction
	of $U^\tau$ to $\T$ is real-analytic, $U^\tau$ is constant
	there. By Fubini's theorem,
	\[
	\int_\T U^\tau\dm=\int U^m\,d\tau=0,
	\]
	because $U^m=0$ on $\overline\D$. Hence $U^\tau=0$ on $\T$, and
	\eqref{eq:norm-limit} gives $\varkappa_N^{1/N}\to1$ along the chosen
	subsequence. Every subsequence of the given one has a further
	subsequence with this property, so $\varkappa_N^{1/N}\to1$ along the
	given subsequence; that is, the equivalent conditions in
	\textup{(a)} hold.
	
	Now let $\tau$ be any weak limit of the measures $\tau_N$ along the
	given subsequence. By part~\textup{(a)}, all its complex moments of
	positive order vanish. For $|\zeta|\le\rho<|z|$,
	\[
	\log\frac1{|z-\zeta|}
	=-\log|z|+\Real\sum_{k\ge1}\frac1k\Bigl(\frac\zeta z\Bigr)^k,
	\]
	uniformly in $\zeta$. Integrating with respect to $\tau$ gives
	\[
	U^\tau(z)=-\log|z|,\qquad |z|>\rho.
	\]
	Finally, since $\Phi_N^*$ has no zeros in $\D_{1/\rho}$, the expansion
	\eqref{eq:log-moments} is valid throughout $\D_{1/\rho}$. Each of its
	terms tends to zero by part~\textup{(a)}, and on every disk
	$|z|\le S<1/\rho$ the series is dominated by the convergent series
	$\sum_{k\ge1}(\rho S)^k/k$. This proves \eqref{balayagelimit}. Finally, for $|z|>\rho$,
	\[
	|\Phi_N(z)|^{1/N}
	=|z|\exp\left(
	\Real\frac1N\log\Phi_N^*(1/\bar z)\right),
	\]
	which gives \eqref{eq:exterior-roots}.
\end{proof}

\subsection{Proof of Theorem~\ref{thm:restrictions}}

Suppose that \eqref{eq:no-downward-jumps} fails. Then there are
$\varepsilon>0$ and infinitely many $N$ with
$r_{N-1}-r_N\ge\varepsilon$. Passing to a subsequence of these, we may
assume that
\[
r_N\longrightarrow r,\qquad
r_{N-1}\longrightarrow s,\qquad 0\le r<s\le1.
\]
Choose $\rho$ with $r<\rho<s$. For all sufficiently large $N$
in this subsequence, $r_N\le\rho<r_{N-1}$.

Let $z_N$ be a zero of $\Phi_{N-1}$ with
$|z_N|=r_{N-1}$. Since $|z_N|=r_{N-1}>\rho>0$ and $\Phi_{N-1}(z_N)=0$, the inverse
recurrence \eqref{eq:inverse} and \eqref{eq:lower} give
\[
\left|\frac{\Phi_N(z_N)}{\Phi_N^*(z_N)}\right|
=|\alpha_{N-1}|\le r_N^N.
\]

On the other hand, by reversal,
\[
\left|\frac{\Phi_N(z_N)}{\Phi_N^*(z_N)}\right|^{1/N}
=
|z_N|
\exp\left(
\Real L_N(1/\bar z_N)-\Real L_N(z_N)
\right),
\qquad L_N=\frac1N\log\Phi_N^*.
\]
Both $z_N$ and $1/\bar z_N$ remain in a compact subset of
$\D_{1/\rho}$, since $|z_N|\to s>\rho$.
By Theorem~\ref{thm:norm-balayage}\textup{(b)}, $L_N\to0$ locally
uniformly in $\D_{1/\rho}$ along this subsequence; see
\eqref{balayagelimit}. Therefore
\[
\left|\frac{\Phi_N(z_N)}{\Phi_N^*(z_N)}\right|^{1/N}
\longrightarrow s.
\]
Consequently $s\le r$, a contradiction.

Finally, let $a=\liminf_n r_n$ and $b=\limsup_n r_n$.
If $a<b$, every $t\in(a,b)$ admits infinitely many downward
crossings
\[
r_n\ge t>r_{n+1}.
\]
By \eqref{eq:no-downward-jumps}, both $r_n$ and $r_{n+1}$
tend to $t$ along these crossings. Thus every $t\in(a,b)$
is a limit point. Since the endpoints are limit points as well,
the assertion follows. \qed

\subsection{Coefficients preceding a degree with confined zeros}
\label{subs:confinedzeros}

By \eqref{eq:lower}, the bound $r_N\le\rho$ controls one coefficient:
$|\alpha_{N-1}|\le\rho^N$. If it holds along a subsequence of degrees,
then it controls all the preceding coefficients: up to a factor that is
subexponential in $N$, we have $|\alpha_n|\le\rho^n$ for every $n<N$.

\begin{proposition}\label{prop:coefficient-window}
Let $\mu$ be a nontrivial probability measure on $\T$, and let
$0<\delta<1$.
\begin{enumerate}[label=\textup{(\alph*)},leftmargin=2.4em]
\item Let $0<\rho<1$, and suppose that $r_N\le\rho$ for all $N$ in an
infinite set $\Lambda\subset\N$. Then, for every $\varepsilon>0$ and all
sufficiently large $N\in\Lambda$,
\begin{equation}\label{eq:window-uniform}
 |\alpha_n|\le e^{\varepsilon N}\rho^n,\qquad 0\le n<N .
\end{equation}
Consequently,
\begin{equation}\label{eq:window-roots}
 \limsup_{N\in\Lambda}\ \max_{\delta N\le n<N}|\alpha_n|^{1/n}\le\rho .
\end{equation}
\item Without any assumption on the zeros,
\begin{equation}\label{eq:window-liminf}
 \liminf_{N\to\infty}\ \max_{\delta N\le n<N}|\alpha_n|^{1/n}
 \le\liminf_{N\to\infty}r_N .
\end{equation}
In particular, $r_N\to1$ if there are indices $\delta N\le l_N<N$ with
$\log(1/|\alpha_{l_N}|)=o(N)$.
\end{enumerate}
\end{proposition}
\begin{proof}
(a) We may assume that $\varepsilon$ is so small that
$\rho<e^{-\varepsilon/4}$. Put $S=e^{-\varepsilon/4}/\rho$, so that
$1<S<1/\rho$. By Theorem~\ref{thm:norm-balayage}\textup{(b)},
$\frac1N\log\Phi_N^*\to0$ uniformly on $\overline{\D_S}$ along
$\Lambda$. Hence, for all sufficiently large $N\in\Lambda$,
\[
 e^{-\varepsilon N/4}\le|\Phi_N^*(z)|\le e^{\varepsilon N/4},
 \qquad |z|\le S .
\]
By Lemmas~\ref{lem:BS} and~\ref{lem:moments}, the
Bernstein--Szeg\H{o} measure of $\Phi_N$ has the same coefficients
$\alpha_0,\dots,\alpha_{N-1}$ as $\mu$. We apply Lemma~\ref{lem:tail} to
this measure, with $F=\Phi_N^*$, $P=1$, and $m=0$. Since
$S^{-n}=e^{\varepsilon n/4}\rho^n$, it gives
\[
 |\alpha_n|
 \le\frac{1+e^{\varepsilon N/4}}{e^{-\varepsilon N/4}(S-1)}\,S^{-n}
 \le\frac{2}{S-1}\,e^{3\varepsilon N/4}\rho^n,
 \qquad 0\le n<N .
\]
The right side is at most $e^{\varepsilon N}\rho^n$ for large $N$, which
proves \eqref{eq:window-uniform}. For $\delta N\le n<N$ it follows that
$|\alpha_n|^{1/n}\le\rho e^{\varepsilon N/n}\le\rho e^{\varepsilon/\delta}$.
Letting $\varepsilon\downarrow0$, we obtain \eqref{eq:window-roots}.

(b) Let $a=\liminf_Nr_N$. Since $|\alpha_n|<1$, there is nothing to
prove if $a=1$. If $a<1$, then for every $\rho\in(a,1)$ we have
$r_N\le\rho$ for infinitely many $N$, and \eqref{eq:window-roots} shows
that the left side of \eqref{eq:window-liminf} is at most $\rho$. Letting
$\rho\downarrow a$ proves \eqref{eq:window-liminf}. For the last
assertion, $l_N\ge\delta N$ implies $|\alpha_{l_N}|^{1/l_N}\to1$, so the
left side of \eqref{eq:window-liminf} equals $1$.
\end{proof}

\begin{remark}[An explicit bound at a single degree] \label{rem:singledegree}
If $r_N\le\rho<1$ for a single degree $N$, then
\cite[Proposition~1.3]{Zaporozhets} gives
\[
 |\alpha_n|\le4^{N-1-n}\Bigl(\frac{1+2\rho}{2+\rho}\Bigr)^N,
 \qquad 0\le n<N .
\]
This bound is explicit, but it is exponentially small in $N$ only on a
terminal block of indices of relative length less than $\frac12$. Along
a subsequence of degrees, \eqref{eq:window-uniform} has a smaller
exponential rate and is exponentially small on $\delta N\le n<N$ for
every $0<\delta<1$.
\end{remark}

\begin{remark}[Outermost zeros and the bulk of the zeros]
\label{rem:window-comparison}
Proposition~\ref{prop:coefficient-window}\textup{(b)} concerns the
outermost zeros. Its counterpart for the bulk of the zeros is due to
Zaporozhets~\cite[Theorem~1.2]{Zaporozhets}: all but $o(n)$ zeros of
$\Phi_n$ lie in $|z|>r$ for every $r<1$ if and only if there are indices
$l_n<n$ with $l_n/n\to1$ and $\log(1/|\alpha_{l_n}|)=o(n)$. Two examples
show how the statements differ.

\emph{The outermost zeros can approach $\T$ when the bulk does not.} Let
$\alpha_j=\frac12$ if $j=2^k$, $k\ge0$, and $\alpha_j=0$ otherwise. For
$n\ge2$, the largest power of $2$ below $n$ is at least $n/2$, so
$r_n\to1$ by Proposition~\ref{prop:coefficient-window}\textup{(b)} with
$\delta=\frac12$. However, $\Phi_{2^{k+1}}$ has a zero of multiplicity at
least $2^k-1$ at the origin.

\emph{The condition in Proposition~\ref{prop:coefficient-window}\textup{(b)}
is not necessary for $r_n\to1$.} Let $\alpha_j=\frac12$ if $j=2^{k^2}$,
$k\ge1$, and $\alpha_j=0$ otherwise. By \eqref{eq:szego}, $r_n$ is
constant for $2^{k^2}<n\le2^{(k+1)^2}$, and by \eqref{eq:lower} it is at
least $2^{-1/(2^{k^2}+1)}$ there. Hence $r_n\to1$. On the other hand, for
$N=2^{(k+1)^2}$ and large $k$, all $\alpha_n$ with $\delta N\le n<N$
vanish, so the left side of \eqref{eq:window-liminf} is zero for every
$0<\delta<1$.
\end{remark}

For measures with regular norm asymptotics, the criterion of
Zaporozhets and Theorem~\ref{thm:norm-balayage} together characterize
the convergence of the zero-counting measures to $m$.

\begin{corollary}\label{cor:regular-criterion}
Let $\mu$ be a nontrivial probability measure on $\T$ with
$\|\Phi_n\|_{L^2(\mu)}^{1/n}\to1$. Then $\tau_n\to m$ weakly if and only
if there are indices $l_n<n$ with $l_n/n\to1$ and
$\log(1/|\alpha_{l_n}|)=o(n)$.
\end{corollary}
\begin{proof}
By \cite[Theorem~1.2]{Zaporozhets}, such indices exist if and only if
every weak limit of $(\tau_n)$ is supported on $\T$. This holds if
$\tau_n\to m$. Conversely, suppose that every weak limit is supported on
$\T$. By Theorem~\ref{thm:norm-balayage}\textup{(a)}, its moments of all
positive orders vanish, so it equals $m$. Since the measures $\tau_n$ are
supported in the compact set $\overline\D$, it follows that $\tau_n\to m$.
\end{proof}

\subsection{Escaping zeros}

Suppose that, along a subsequence, the normalized
zero-counting measures converge weakly to a measure $\tau$
whose balayage onto $\T$ differs from $m$.
By Theorem~\ref{thm:norm-balayage}, some zeros must then
approach the unit circle, even if the support of $\tau$
lies strictly inside $\D$. In this section we show that
these zeros are subject to much stronger restrictions,
both in number and in location.

We first show that every isolated point of $\supp\mu$
attracts zeros of $\Phi_n$ at an exponential rate as
$n\to\infty$, independently of any assumptions on the
limiting zero distribution.
\begin{lemma}[Zeros near isolated mass points]
	\label{lem:isolated-point}
	Let $\mu$ be a nontrivial probability measure on $\T$,
	and let $z_0$ be an isolated point of $\supp\mu$. Put
	\[
	c:=\mu(\{z_0\}),
	\qquad
	d:=\dist(z_0,\supp\mu\setminus\{z_0\}).
	\]
so that $0<c<1$ and $0<d<2$. Then, for every $n\ge1$,
	\begin{equation}\label{eq:isolated-rate}
		\dist(z_0,Z_n)
		\le \frac{2(1-c)}{c}\,n
		\left(1-\frac{d^2}{4}\right)^{n-1},
	\end{equation}
	where $Z_n:=\{\zeta:\Phi_n(\zeta)=0\}$.
	In particular, $\dist(z_0,Z_n)\to0$ exponentially fast.
\end{lemma}
\begin{proof}
	The Christoffel--Darboux formula for the reproducing kernel gives
	\[
	K_n(z,\zeta):= 	\sum_{k=0}^{n-1}
	\frac{\Phi_k(z)\overline{\Phi_k(\zeta)}}{\varkappa_k}=
	\frac{\Phi_n^*(z)\overline{\Phi_n^*(\zeta)}}{\varkappa_n}
	\frac{1-b_n(z)\overline{b_n(\zeta)}}{1-z\bar\zeta}, \qquad  b_n:=\frac{\Phi_n}{\Phi_n^*}.
	\]
	Since $b_n$ is a finite Blaschke product, letting
	$z\to\zeta\in\T$ yields
	\begin{equation}\label{eq:CD-diagonal}
		\begin{aligned}
			K_n(\zeta,\zeta)
			&=\frac{|\Phi_n(\zeta)|^2}{\varkappa_n}
			\frac{\zeta b_n'(\zeta)}{b_n(\zeta)}=\frac{|\Phi_n(\zeta)|^2}{\varkappa_n}
			\sum_{\Phi_n(w)=0}\frac{1-|w|^2}{|\zeta-w|^2},
		\end{aligned}
	\end{equation}
	where the zeros are counted with multiplicity.
	Since $1-|w|\le|\zeta-w|$ for $\zeta\in\T$ and $w\in Z_n\subset \D$, so that $1-|w|^2\le 2|\zeta-w|$, we have
	\[
	\frac{1-|w|^2}{|\zeta-w|^2}
	\le\frac{2}{|\zeta-w|}
	\le\frac{2}{\dist(\zeta,Z_n)}.
	\]
	Summing over the $n$ zeros of $\Phi_n$ and using
	\eqref{eq:CD-diagonal}, we obtain
	\[
	\dist(\zeta,Z_n)\,K_n(\zeta,\zeta)
	\le 2n\,\frac{|\Phi_n(\zeta)|^2}{\varkappa_n}
	=2n\bigl(K_{n+1}(\zeta,\zeta)-K_n(\zeta,\zeta)\bigr).
	\]
	Dividing by $K_n(\zeta,\zeta)>0$ yields
	\begin{equation}\label{eq:dist-bound}
		\dist(\zeta,Z_n)
		\le 2n\left(
		\frac{K_{n+1}(\zeta,\zeta)}{K_n(\zeta,\zeta)}-1
		\right),
		\qquad \zeta\in\T.
	\end{equation}
	
We estimate the quotient in
	\eqref{eq:dist-bound} at $\zeta=z_0$.
	By the extremal characterization of the Christoffel
	function,
	\[
	\frac{1}{K_n(z_0,z_0)}
	=
	\min_{\substack{\deg P\le n-1\\P(z_0)=1}}
	\int_\T |P|^2\,d\mu
	\ge c.
	\]
	For an upper bound, take
	\[
	P(z)=\left(\frac{1+\bar z_0z}{2}\right)^{n-1}.
	\]
	By the parallelogram identity, for $z,z_0\in\T$,
	\[
	\left|\frac{1+\bar z_0z}{2}\right|^2
	=\frac{|z+z_0|^2}{4}
	=1-\frac{|z-z_0|^2}{4}.
	\]
	Hence, 
	\[
	\left|\frac{1+\bar z_0z}{2}\right|^2 \le 1-\frac{d^2}{4}=:q<1,
	\qquad z\in\supp\mu\setminus\{z_0\},
	\]
and	we have
	\[
	\frac{1}{K_n(z_0,z_0)}
		\le \int_\T |P|^2\,d\mu=c+\int_{\T\setminus\{z_0\}}|P|^2\,d\mu
		\le c+(1-c)q^{n-1}.
	\]	
	Thus
	\[
	c\le\frac{1}{K_n(z_0,z_0)}
	\le c+(1-c)q^{n-1}.
	\]
		Consequently,
	\[
	\frac{K_{n+1}(z_0,z_0)}{K_n(z_0,z_0)}-1
	\le \frac{c+(1-c)q^{n-1}}{c}-1
	=\frac{1-c}{c}\,q^{n-1}.
	\]
	Together with \eqref{eq:dist-bound}, this proves
	\eqref{eq:isolated-rate}.
\end{proof}

\begin{corollary}[Escaping zeros]\label{cor:escaping-zeros}
Let $\mu$ be a nontrivial probability measure on $\T$, and
suppose that $\tau_N\to\tau$ weakly as $N\to\infty$
through an infinite set $\Lambda\subset\N$.

If $\Bal(\tau)\neq m$, then the following assertions hold:
	\begin{enumerate}[label=\textup{(\alph*)},leftmargin=2.4em]
		\item We have $
		\lim_{N\in\Lambda} r_N=1$ and
		\begin{equation}\label{eq:norm-upper}
			\limsup_{N\in \Lambda}\varkappa_N^{1/(2N)}
			\le\exp\Bigl(-\sup_\T U^\tau\Bigr)<1,
		\end{equation}
		with the convention $e^{-\infty}=0$.

	\item If $\supp\tau$ is a compact subset of $\D$, then
	\[
\lim_{N\in \Lambda}	\, \max_{z\in\supp\mu}\dist(z,Z_N) =0.
	\]
	In particular, if $\supp\mu=\T$, then
	\[
\lim_{N\in \Lambda}	\, 	\max_{z\in\T}\dist(z,Z_N) =0.
	\]
		
\item For every $0<\rho<1$ such that
		$\supp\tau\subset\D_\rho$, the number $M_N(\rho)$ of zeros
		of $\Phi_N$ outside $\D_\rho$, counted with multiplicity,
		satisfies
		\[
		\lim_{N\in \Lambda}	\, M_N(\rho) =\infty,
		\qquad
	\lim_{N\in \Lambda}	\, 	\frac{M_N(\rho)}{N} =0.
		\]
	\end{enumerate}
\end{corollary}
\begin{proof}
	Throughout the proof, $N\to\infty$ through $\Lambda$
	unless a further subsequence is specified.

\medskip
\noindent
\textup{(a)} If $r_N$ did not tend to $1$, we could pass
to a further subsequence along which $r_N\le\rho$ for some
$0<\rho<1$. By Theorem~\ref{thm:norm-balayage}\textup{(b)},
this would imply $\Bal(\tau)=m$, a contradiction.

Fix $R>1$. Since $|Rz-\zeta|\ge |z-\zeta|$ for $z\in\T$
and $\zeta\in\overline\D$, \eqref{eq:norm-identity} gives
\[
\varkappa_N^{-1/(2N)}
\ge \left(\int_\T e^{2N U^{\tau_N}(Rz)}\dm(z)\right)^{1/(2N)}.
\]
By uniform convergence of $U^{\tau_N}$ to $U^\tau$ on
$|z|=R$ and the convergence of $L^p(m)$ norms to the
supremum norm for continuous functions as $p\to\infty$,
\[
\limsup_{N\in\Lambda}\varkappa_N^{1/(2N)}
\le \exp\Bigl(-\max_{z\in\T}U^\tau(Rz)\Bigr)
\le \exp\bigl(-U^\tau(R\zeta)\bigr),
\qquad \zeta\in\T.
\]
For each fixed $\zeta\in\T$, monotone convergence gives
$U^\tau(R\zeta)\uparrow U^\tau(\zeta)$ as $R\downarrow1$.
Letting $R\downarrow1$ and then taking the infimum of the
right-hand side over $\zeta\in\T$, we obtain the first
inequality in \eqref{eq:norm-upper}.

To prove the strict inequality, observe that
\[
H(z):=U^\tau(z)+\log|z| =U^{\Bal(\tau)}(z)-U^m(z),\qquad |z|>1,
\]
is harmonic in $|z|>1$, including at infinity, where
it vanishes. Moreover, $H$ is nonconstant. Otherwise $H\equiv0$,
and the expansion
\[
H(z)=\Real\sum_{k\ge1}\frac{z^{-k}}{k}\int\zeta^k\,d\tau(\zeta),
\qquad |z|>1,
\]
would show that all moments of $\tau$ of positive order vanish,
that is, $\Bal(\tau)=m$.
By the maximum principle, for $1<R<2$,
\[
\sup_\T U^\tau+\log R \ge \max_{|z|=R} H(z) \ge \max_{|z|=2}H(z)>0.
\]
Letting $R\downarrow1$ gives $\sup_\T U^\tau>0$.

\medskip
\noindent
\textup{(b)}
	Since $\supp\tau$ is a compact subset of $\D$,
$U^\tau$ is harmonic in a neighborhood of $\T$.
Thus its restriction to $\T$ is real-analytic. It is also
nonconstant. Indeed, by Fubini's theorem,
\[
\int_\T U^\tau\dm=\int U^m\,d\tau=0,
\]
because $U^m=0$ on $\overline\D$, whereas
$\sup_\T U^\tau>0$ by \eqref{eq:norm-upper}.
Consequently, the set
	\[
	E:=\{z\in\T:U^\tau(z)=\max_\T U^\tau\}
	\]
	is finite, since otherwise the identity theorem for
	real-analytic functions would imply that $U^\tau$
	is constant on $\T$.
	
	We first claim that
	\begin{equation}\label{eq:escaping-support}
		\dist(z,Z_N)\longrightarrow0
		\qquad\text{for every }z\in\supp\mu\setminus E.
	\end{equation}
	Otherwise, there exist $z_0\in\supp\mu\setminus E$,
	$\varepsilon>0$, and a further subsequence along which
	\[
	\dist(z_0,Z_N)\ge 2\varepsilon.
	\]
	Decreasing $\varepsilon$ if necessary, we may assume that
	$\varepsilon<\dist(\T,\supp\tau)$ and, by continuity of
	$U^\tau$, that the closed arc
	\[
	I:=\{z\in\T:|z-z_0|\le\varepsilon\}
	\]
	satisfies
	\[
	\max_I U^\tau<\max_\T U^\tau.
	\]
	
	Since $\dist(z,Z_N)\ge\varepsilon$ for every $z\in I$,
	we have
	\[
	U^{\tau_N}=U_\varepsilon^{\tau_N}
	\quad\text{on }I.
	\]
	Moreover, by weak convergence of $\tau_N$ to $\tau$,
	\[
	U_\varepsilon^{\tau_N}\longrightarrow
	U_\varepsilon^\tau=U^\tau
	\qquad\text{uniformly on }I.
	\]
	Consequently, by the first identity in \eqref{eq:norm-roots},
which holds for every $N$ since $|\Phi_N|=e^{-NU^{\tau_N}}$,
	\[
	\begin{aligned}
		\varkappa_N^{1/(2N)}
		&\ge
		\left(\int_I e^{-2NU^{\tau_N}}\,d\mu\right)^{1/(2N)}
	\ge
		\mu(I)^{1/(2N)}
		\exp\Bigl(-\max_I U_\varepsilon^{\tau_N}\Bigr).
	\end{aligned}
	\]
	Since $z_0\in\supp\mu$, we have $\mu(I)>0$.
	Passing to the lower limit along this further subsequence
	gives
	\[
	\liminf_{N\to\infty}\varkappa_N^{1/(2N)}
	\ge \exp\Bigl(-\max_I U^\tau\Bigr)
	>\exp\Bigl(-\max_\T U^\tau\Bigr),
	\]
	contradicting \eqref{eq:norm-upper}. This proves
	\eqref{eq:escaping-support}.
	
	Now let $z_0\in\supp\mu\cap E$.
	If $z_0$ is an accumulation point of $\supp\mu$, then,
	since $E$ is finite, there exist points
	$z\in\supp\mu\setminus E$ arbitrarily close to $z_0$.
	For each such $z$, the triangle inequality and
	\eqref{eq:escaping-support} give
	\[
	\limsup_{N\to\infty}\dist(z_0,Z_N)
	\le |z_0-z|+
	\limsup_{N\to\infty}\dist(z,Z_N)
	=|z_0-z|.
	\]
	Letting $z\to z_0$, we obtain
	$\dist(z_0,Z_N)\to0$.
	If $z_0$ is an isolated point of $\supp\mu$, the same
	conclusion follows from Lemma~\ref{lem:isolated-point}.
	
	Thus $\dist(z,Z_N)\to0$ for every $z\in\supp\mu$.
	Since the functions $z\mapsto\dist(z,Z_N)$ are
	$1$-Lipschitz, the convergence is uniform on the compact
	set $\supp\mu$, completing the proof of~\textup{(b)}.
	
	\medskip
	\noindent
	\textup{(c)} Fix $0<\rho<1$ such that
	$\supp\tau\subset\D_\rho$.
	Since $\supp\mu$ is infinite, for any $k\ge1$ we can
	choose $k$ distinct points of $\supp\mu$ and surround
	them by pairwise disjoint open disks contained in
	$\C\setminus\overline{\D_\rho}$.
	By part~\textup{(b)}, each disk contains a zero of
	$\Phi_N$ for all sufficiently large $N\in\Lambda$.
	Hence $M_N(\rho)\ge k$ eventually, and the first
	assertion follows.
	
	Finally, since $\supp\tau\subset\D_\rho$, we have
	$\tau(\partial\D_\rho)=0$. Hence weak convergence yields
	\[
	\frac{M_N(\rho)}{N}
	=\tau_N(\overline\D\setminus\D_\rho)
	\longrightarrow
	\tau(\overline\D\setminus\D_\rho)=0.
	\]
\end{proof}

\begin{remark}[Universal measures]\label{rem:universal-norms}
	Let $\mu$ be a universal measure in the sense of
	Simon and Totik~\cite[Corollary~3]{SimonTotik}. Necessarily
	$\supp\mu=\T$, since the zeros of its orthogonal polynomials
	are dense in $\overline\D$ and lie in the convex hull of
	$\supp\mu$.
	
	For every $\zeta_0\in\overline\D\setminus\{0\}$, there is a subsequence 
	$\Lambda\subset \N$ along which $\tau_N\to\delta_{\zeta_0}$ weakly. We have that  $\Bal(\delta_{\zeta_0})\neq m$ and
	$\sup_\T U^{\delta_{\zeta_0}}=-\log(1-|\zeta_0|)$. By
	\eqref{eq:norm-upper},  
	\[
	\limsup_{N\in \Lambda}\varkappa_N^{1/(2N)}
	\le 1-|\zeta_0|.
	\]
In particular, taking $\zeta_0\in\T$, we obtain
\[
\liminf_{n\to\infty}\|\Phi_n\|_{L^2(\mu)}^{1/n}
=\liminf_{n\to\infty}\varkappa_n^{1/(2n)}=0.
\]
	Thus every universal measure admits a subsequence along
	which the norms of its monic orthogonal polynomials decay
	faster than any geometric progression.
	
	Consequently, $\limsup_n|\alpha_n|=1$: if $|\alpha_n|\le c<1$ for all
	$n\ge n_0$, then \eqref{eq:norm} gives
	$\varkappa_n\ge\varkappa_{n_0}(1-c^2)^{n-n_0}$ and
	$\liminf_n\varkappa_n^{1/(2n)}\ge\sqrt{1-c^2}>0$. In particular,
    from Rakhmanov's lemma \cite[Theorem~4.3.4]{Simon1} it follows that every universal measure is purely singular and has full support on $\T$.
	
	For $0<|\zeta_0|<1$, parts \textup{(b)} and \textup{(c)} of
	Corollary~\ref{cor:escaping-zeros} give the simultaneous
	concentration and escape of zeros described in
	Remark~\ref{rem:universal}.
\end{remark}

\section{The decrease of the maximal zero modulus in one step}
\label{sec:finer}

Theorem~\ref{thm:restrictions} shows that, for a fixed
measure, the downward jumps of $(r_n)$ tend to zero.
We now ask how large such a jump can be at a single
degree, and whether the convergence is uniform in the
measure.

\subsection{A sharp one-step inequality}

The following bound is independent of both the degree
and the measure. It is attained for every odd $n$ and
is asymptotically sharp for even $n$.

\begin{proposition}[One-step inequality]\label{prop:one-step}
	Let $\mu$ be a nontrivial probability measure on $\T$. For every
	$n\ge1$,
	\begin{equation}\label{eq:one-step}
		r_n\le\frac{2r_{n+1}}{1+r_{n+1}^2},
		\qquad\text{equivalently}\qquad
		\artanh r_{n+1}\ge\tfrac12\artanh r_n.
	\end{equation}
	If $r_{n+1}>0$, equality holds if and only if $n$ is odd and
	$\Phi_{n+1}(z)=(z-r_{n+1}e^{i\varphi})^{n+1}$ for some $\varphi\in\R$.
\end{proposition}

The two forms of \eqref{eq:one-step} agree because
$2r/(1+r^2)=\tanh(2\artanh r)$. With $h$ as in \eqref{eq:h}, they
are also equivalent to $r_{n+1}\ge h(r_n)$.

The second form has a geometric meaning. Let
\[
d(z,\zeta)=\artanh\left|\frac{z-\zeta}{1-\bar\zeta z}\right|,
\qquad z,\zeta\in\D,
\]
be the hyperbolic distance in $\D$, normalized so that its length
element is $|dz|/(1-|z|^2)$. Then $\artanh r_n$ is the hyperbolic
distance from the origin to the farthest zero of $\Phi_n$, and
\eqref{eq:one-step} says that this distance is at most twice the
corresponding distance for $\Phi_{n+1}$. In other words, in a single
step the hyperbolic radius of the zero set can shrink at most by a
factor of two. The proof is an application of the triangle inequality.

\begin{proof}
	Write $r=r_{n+1}$ and $\varrho=\artanh r$. If $r=0$, then
	$\Phi_{n+1}(z)=z^{n+1}$ and $\Phi_n(z)=z^n$, so $r_n=0$. Let $r>0$,
	let $\zeta_1,\dots,\zeta_{n+1}$ be the zeros of $\Phi_{n+1}$, and let
	$s$ be a zero of $\Phi_n$ with $|s|=r_n$. By \eqref{eq:inverse} and
	\eqref{verbcoeff},
	\begin{equation}\label{eq:blaschke-balance}
		\Phi_{n+1}(s)=\Phi_{n+1}(0)\,\Phi_{n+1}^*(s).
	\end{equation}
	Dividing by $\Phi_{n+1}^*(s)\ne0$ and taking moduli, we get
	\begin{equation}\label{eq:distance-balance}
		\prod_{j=1}^{n+1}\tanh d(s,\zeta_j)
		=\prod_{j=1}^{n+1}\tanh d(0,\zeta_j).
	\end{equation}
	Suppose that $d(0,s)\ge2\varrho$. Since $d(0,\zeta_j)\le\varrho$, the
	triangle inequality gives, for every $j$,
	\begin{equation}\label{eq:triangle-step}
		d(s,\zeta_j)\ge d(0,s)-d(0,\zeta_j)\ge\varrho\ge d(0,\zeta_j).
	\end{equation}
	Thus each factor on the left side of \eqref{eq:distance-balance} is
	positive and at least as large as the corresponding factor on the
	right. Since the products are equal, so are the factors, and equality
	holds throughout \eqref{eq:triangle-step}. In particular,
	$d(0,s)=2\varrho$. Therefore $d(0,s)\le2\varrho$ in all cases, which is
	\eqref{eq:one-step}.
	
	If equality holds in \eqref{eq:one-step}, then $d(0,s)=2\varrho$, and
	the argument above gives
	$d(0,\zeta_j)=d(\zeta_j,s)=\varrho=\frac12d(0,s)$ for every $j$. Hence
	every $\zeta_j$ is the hyperbolic midpoint $\zeta$ of the segment from
	$0$ to $s$, and $\Phi_{n+1}(z)=(z-\zeta)^{n+1}$ with $|\zeta|=r$.
	
	It remains to decide for which $n$ equality occurs for such a
	polynomial. Let $\Phi_{n+1}(z)=(z-\zeta)^{n+1}$ with $|\zeta|=r$, and let
	$s_*=2\zeta/(1+r^2)$, so that $\zeta$ is the hyperbolic midpoint of the
	segment from $0$ to $s_*$. By the preceding paragraph, equality holds in
	\eqref{eq:one-step} if and only if $\Phi_n(s_*)=0$. Since
	\[
	\frac{s_*-\zeta}{1-\bar\zeta s_*}=\zeta,
	\]
	equation \eqref{eq:blaschke-balance} holds at $s_*$ if and only if
	$\zeta^{n+1}=(-\zeta)^{n+1}$, that is, if and only if $n$ is odd. As
	$s_*\ne0$, it follows from \eqref{eq:inverse} that $\Phi_n(s_*)=0$
	precisely for odd $n$. By
	Lemma~\ref{lem:BS}, every polynomial $(z-\zeta)^{n+1}$ with
	$\zeta\in\D$ is the orthogonal polynomial $\Phi_{n+1}$ of its
	Bernstein--Szeg\H{o} measure.
\end{proof}

\begin{remark}[The role of parity]\label{rem:even-step}
	For even $n$ and $r_{n+1}>0$ the inequality \eqref{eq:one-step} is
	strict, but it is asymptotically sharp as $n\to\infty$. To see this,
	let $0<r<1$ and $\Phi_{n+1}(z)=(z-r)^{n+1}$, and put
	\[
	b(z)=\frac{z-r}{1-rz}.
	\]
	This is a hyperbolic isometry of $\D$ with $b(r)=0$ and $b(0)=-r$. By
	\eqref{eq:inverse}, the zeros of $\Phi_n$ are the solutions $s\ne0$ of
	$b(s)^{n+1}=b(0)^{n+1}$, that is, the $n$ points $s$ given by
	\[
	b(s)=-r\omega,\qquad \omega^{n+1}=1,\quad \omega\ne1.
	\]
	Hence $d(r,s)=\artanh r=d(r,0)$, so all zeros of $\Phi_n$ lie on the
	hyperbolic circle centered at $r$ that passes through the origin; see Figure \ref{fig:parity}.
	Since $b$ is conformal and maps the geodesics from $r$ to $0$ and to $s$
	onto the radii ending at $-r$ and $-r\omega$, these geodesics form the
	angle $|\arg\omega|$ at $r$, where $-\pi<\arg\omega\le\pi$. The larger
	this angle, the farther $s$ is from the origin, by the hyperbolic law
	of cosines.
	
	\begin{figure}[ht]
		\centering
		\begin{tikzpicture}[scale=.8,line join=round,font=\small]
			\begin{scope}[shift={(0,0)}]
				\draw (0,0) circle[radius=3.3];
				\draw[gray,dashed] (1.4443,0) circle[radius=1.4443];
				\draw[blue!70!black] (0.0000,0.0000) -- (2.3411,1.1321) arc[start angle=167.421,end angle=244.193,radius=1.0125] arc[start angle=115.807,end angle=192.579,radius=1.0125] -- (0.0000,0.0000) -- cycle;
				\draw[gray] (1.9470,0.0000) arc[start angle=180.000,end angle=141.614,radius=1.8231];
				\draw[gray] (1.9470,0.0000) arc[start angle=-180.000,end angle=-141.614,radius=1.8231];
				\draw[green!50!black,very thick] (0,0) -- (1.9470,0.0000) -- (2.8885,0.0000);
				\fill[red!80!black] (2.3411,1.1321) circle[radius=2pt];
				\fill[red!80!black] (2.8885,0.0000) circle[radius=2pt];
				\fill[red!80!black] (2.3411,-1.1321) circle[radius=2pt];
				\fill (1.9470,0.0000) circle[radius=1.8pt] node[below left=1pt] {$r$};
				\draw[fill=white] (0,0) circle[radius=2pt] node[left=2pt] {$0$};
				\node[right=0pt] at (2.8885,0.0000) {$s$};
				\node at (0,-3.8) {$n=3$: $r$ is the midpoint of $[0,s]$};
			\end{scope}
			\begin{scope}[shift={(7.5,0)}]
				\draw (0,0) circle[radius=3.3];
				\draw[gray,dashed] (1.4443,0) circle[radius=1.4443];
				\fill[green!50!black,opacity=.18] (0,0) -- (2.8189,0.4429) arc[start angle=107.859,end angle=126.000,radius=3.1017] -- cycle;
				\draw[blue!70!black] (0.0000,0.0000) -- (2.0018,1.3323) arc[start angle=-169.060,end angle=-105.788,radius=1.1514] arc[start angle=141.506,end angle=218.494,radius=0.7116] arc[start angle=105.788,end angle=169.060,radius=1.1514] -- (0.0000,0.0000) -- cycle;
				\draw[gray] (1.9470,0.0000) arc[start angle=-162.000,end angle=-202.706,radius=1.9169];
				\draw[gray] (1.9470,0.0000) arc[start angle=-126.000,end angle=-107.859,radius=3.1017];
				\draw[gray] (1.9470,0.0000) arc[start angle=162.000,end angle=202.706,radius=1.9169];
				\draw[green!50!black,very thick] (0,0) -- (1.9470,0.0000) arc[start angle=126.000,end angle=107.859,radius=3.1017];
				\draw[green!50!black,thick,densely dashed] (0,0) -- (2.8189,0.4429);
				\fill[red!80!black] (2.0018,1.3323) circle[radius=2pt];
				\fill[red!80!black] (2.8189,0.4429) circle[radius=2pt];
				\fill[red!80!black] (2.8189,-0.4429) circle[radius=2pt];
				\fill[red!80!black] (2.0018,-1.3323) circle[radius=2pt];
				\fill (1.9470,0.0000) circle[radius=1.8pt] node[below left=1pt] {$r$};
				\draw[fill=white] (0,0) circle[radius=2pt] node[left=2pt] {$0$};
				\node[right=0pt] at (2.8189,0.4429) {$s$};
				\node at (0,-3.8) {$n=4$: angle $\pi-\frac{\pi}{5}$ at $r$};
			\end{scope}
		\end{tikzpicture}
		\caption{The zeros of $\Phi_n$ (red) for $\Phi_{n+1}(z)=(z-r)^{n+1}$ with
			$n=3$ and $n=4$. Together with the origin they form a regular hyperbolic
			$(n+1)$-gon inscribed in the hyperbolic circle centered at $r$ of radius
			$\artanh r$ (dashed). For odd $n$ the zero $s$ is opposite the origin; for
			even $n$ the points $0$, $r$, $s$ form an isosceles hyperbolic triangle.}
		\label{fig:parity}
	\end{figure}
	
	For odd $n$ we can take $\omega=-1$. The angle is then $\pi$, the point
	$r$ is the midpoint of the segment from $0$ to $s$, and equality holds in
	\eqref{eq:one-step}. For even $n$ the value $\omega=-1$ is not
	available. The largest possible angle is $\pi-\pi/(n+1)$, and $0$, $r$
	and the corresponding $s$ are the vertices of a nondegenerate isosceles
	hyperbolic triangle. Solving $b(s)=-r\omega$ for this $\omega$, we find
	\[
	r_n^2=\frac{4r^2\cos^2\theta}{(1-r^2)^2+4r^2\cos^2\theta},
	\qquad \theta=\frac{\pi}{2(n+1)}.
	\]
	As $n\to\infty$ through the even integers, the right side increases to
	$4r^2/(1+r^2)^2$, the square of the bound in \eqref{eq:one-step}.
\end{remark}

\begin{remark}[Consequences for successive degrees]
	Iterating the second form of \eqref{eq:one-step}, we get
	\[
	\artanh r_{n+q}\ge2^{-q}\artanh r_n,\qquad n,q\ge1.
	\]
	Hence, for $0<v<u<1$, a descent from radius at least $u$ to radius at
	most $v$ requires at least
	\[
	\log_2\!\left(\frac{\artanh u}{\artanh v}\right)
	\]
	steps. The same inequality restricts the coefficients preceding a given
	degree. By \eqref{eq:lower}, $|\alpha_{n-k}|\le r_{n-k+1}^{\,n-k+1}$, and
	therefore
	\[
	|\alpha_{n-k}|\le
	\bigl(\tanh(2^{k-1}\artanh r_n)\bigr)^{n-k+1},
	\qquad 1\le k\le n.
	\]
	Unlike \eqref{eq:window-uniform}, this bound is explicit and holds at
	every degree, but it is useful only for small $k$.
\end{remark}

\subsection{The asymptotic bound is not uniform}

The convergence in \eqref{eq:no-downward-jumps} is not uniform
in $\mu$, even among measures with strictly positive
real-analytic densities whose first $m$ Verblunsky
coefficients vanish, for any fixed $m\ge0$.

We use the equality case of Proposition~\ref{prop:one-step}
and a rotationally invariant version of the same example.
Fix an integer $p\ge1$ and $0<r<1$.
For every even
integer $K\ge2$, let $\nu_K$ be the Bernstein--Szeg\H{o}
measure associated with
\[
 Q_N(z)=(z^p-r^p)^K,\qquad N=pK.
\]
The density of $\nu_K$ is invariant under
$z\mapsto e^{2\pi i/p}z$, so the moments $c_k$ of $\nu_K$ vanish unless
$p$ divides $k$. Hence, for $0\le j<p$ $\Phi_j(z;\nu_K)=z^j$, and the first $p-1$ Verblunsky
coefficients vanish. More generally, let $\nu_K'$ be the pushforward of
$\nu_K$ under $z\mapsto z^p$. Since $\int_\T g(z^p)\dm(z)=\int_\T g\dm$, we have
$d\nu_K'=C|w-r^p|^{-2K}\dm(w)$, the Bernstein--Szeg\H{o} measure of
$(w-r^p)^K$.  
For
$0\le t<p$, $t\in \Z$, and $k\ge0$, the polynomial $z^t\Phi_k(z^p;\nu_K')$ is monic of degree
$pk+t$. It is orthogonal to $z^\ell$ when $\ell\not\equiv t\pmod p$ by
rotation invariance, and, for $\ell=t+ph$ with $0\le h<k$,
\[
 \int_\T z^t\Phi_k(z^p;\nu_K')\,\overline{z^{t+ph}}\,d\nu_K=\int_\T\Phi_k(w;\nu_K')\,\overline{w^h}\,d\nu_K'(w)=0 .
\]
Hence $\Phi_{pk+t}(z;\nu_K)=z^t\Phi_k(z^p; \nu_K')$. Taking $k=K-1$ and $t=p-1$
gives
\[
 \Phi_{N-1}(z;\nu_K)=z^{p-1}\Phi_{K-1}(z^p; \nu_K').
\]
Since $K$ is even and
$\Phi_K(w;\nu_K')=(w-r^p)^K$, the equality case of
Proposition~\ref{prop:one-step} gives
\[
r_{K-1}(\nu_K')=\frac{2r^p}{1+r^{2p}}.
\]
Hence
\[
r_{N-1}(\nu_K)
=\bigl(r_{K-1}(\nu_K')\bigr)^{1/p}
=r\left(\frac{2}{1+r^{2p}}\right)^{1/p}.
\]
Consequently,
\[
 r_{N-1}(\nu_K)-r_N(\nu_K)
 =r\left[\left(\frac{2}{1+r^{2p}}\right)^{1/p}-1\right]>0,
\]
independently of $K$. Taking $p=m+1$ and letting $K$ tend to infinity through
the even integers proves the asserted nonuniformity for
every fixed $m\ge0$.

It is instructive to compare this example with
Theorem~\ref{thm:norm-balayage}. The normalized zero-counting
measure of $Q_N$ is independent of $K$ and given by
\[
 \tau=\frac1p\sum_{\omega^p=1}\delta_{r\omega}.
\]
Its logarithmic potential
\[
 U^\tau(z)=-\frac1p\log|z^p-r^p|
\]
is nonconstant on $\T$ and attains its maximum precisely
at the $p$th roots of unity. Since
\[
 d\nu_K=
 \frac{e^{2N U^\tau}}{\displaystyle\int_\T e^{2N U^\tau}\dm}
 \dm,
\]
the measures $\nu_K$ concentrate on these points as
$K\to\infty$, and rotational invariance gives
\[
 \nu_K\longrightarrow
 \frac1p\sum_{\omega^p=1}\delta_\omega
 \qquad\text{weakly}.
\]
Thus the limiting measure has finite support. For a single
nontrivial measure, on the other hand,
Theorem~\ref{thm:norm-balayage} forces every weak limit
of the normalized zero-counting measures along degrees
with $r_N\le\rho<1$ to have constant logarithmic potential
on $\T$.

\section*{Acknowledgements}

The first author was partially supported by MICIU/AEI/10.13039/501100011033 of Spain, grant PID2025-170285NB-I00, as well
as by Junta de Andaluc\'{\i}a, Spain (through the research group FQM-229 and Instituto Interuniversitario Carlos I de F\'{\i}sica Te\'orica y Computacional). The third author was partially supported by an AMS--Simons travel grant.

\section*{AI Use Declaration}

The authors used ChatGPT (OpenAI) and Claude (Anthropic)
for brainstorming, assistance with drafting, and checking
mathematical arguments. The authors independently reviewed
all AI-assisted arguments, calculations, and textual revisions
and take full responsibility for the content of the manuscript.


\begin{thebibliography}{99}

\bibitem{AlfaroBelloetal}
M.~P. Alfaro, M.~Bello Hern\'andez, J.~M. Montaner, and J.~L. Varona,
\emph{Some asymptotic properties for orthogonal polynomials with
respect to varying measures},
J. Approx. Theory \textbf{135} (2005), no.~1, 22--34.

\bibitem{AlfaroVigil}
M.~P. Alfaro and L. Vigil~y~V\'azquez,
\emph{Solution of a problem of P. Tur\'an on zeros of orthogonal
polynomials on the unit circle},
J. Approx. Theory \textbf{53} (1988), no.~2, 195--197.

\bibitem{DLMF}
NIST Digital Library of Mathematical Functions,
\S18.33, \emph{Polynomials Orthogonal on the Unit Circle},
\url{https://dlmf.nist.gov/18.33}.

\bibitem{LastSimon}
Y.~Last and B.~Simon,
\emph{Fine structure of the zeros of orthogonal polynomials, IV:
A priori bounds and clock behavior},
Comm. Pure Appl. Math. \textbf{61} (2008), no.~4, 486--538.
%\href{https://arxiv.org/abs/math/0606038}{arXiv:math/0606038}.

\bibitem{MFMS}
A.~Mart\'{\i}nez-Finkelshtein, K.~T.-R. McLaughlin, and E.~B. Saff,
\emph{Szeg\H{o} orthogonal polynomials with respect to an analytic
weight: canonical representation and strong asymptotics},
Constr. Approx. \textbf{24} (2006), no.~3, 319--363.
\href{https://doi.org/10.1007/s00365-005-0617-6}
{doi:10.1007/s00365-005-0617-6}.
%\href{https://arxiv.org/abs/math/0502300}{arXiv:math/0502300}.

\bibitem{MhaskarSaff}
H.~N. Mhaskar and E.~B. Saff,
\emph{On the distribution of zeros of polynomials orthogonal
on the unit circle},
J. Approx. Theory \textbf{63} (1990), no.~1, 30--38.
\href{https://doi.org/10.1016/0021-9045(90)90111-3}
{doi:10.1016/0021-9045(90)90111-3}.

\bibitem{NevaiTotik}
P.~Nevai and V.~Totik,
\emph{Orthogonal polynomials and their zeros},
Acta Sci. Math. (Szeged) \textbf{53} (1989), no.~1--2, 99--104.

\bibitem{Rainer2022}
A.~Rainer,
\emph{Ultradifferentiable extension theorems: a survey},
Expo. Math. \textbf{40} (2022), no.~3, 679--757.
\href{https://doi.org/10.1016/j.exmath.2021.12.001}
{doi:10.1016/j.exmath.2021.12.001}.
%\href{https://arxiv.org/abs/2107.01061}{arXiv:2107.01061}.

\bibitem{Simon1}
B.~Simon,
\emph{Orthogonal Polynomials on the Unit Circle.
Part~1: Classical Theory},
American Mathematical Society Colloquium Publications, vol.~54,
part~1, American Mathematical Society, Providence, RI, 2005.

\bibitem{Simon2}
B.~Simon,
\emph{Orthogonal Polynomials on the Unit Circle.
Part~2: Spectral Theory},
American Mathematical Society Colloquium Publications, vol.~54,
part~2, American Mathematical Society, Providence, RI, 2005.

\bibitem{SimonFine1}
B.~Simon,
\emph{Fine structure of the zeros of orthogonal polynomials,
I. A tale of two pictures},
Electron. Trans. Numer. Anal. \textbf{25} (2006), 328--368.
%\href{https://arxiv.org/abs/math/0411391}{arXiv:math/0411391}.

\bibitem{SimonFine2}
B.~Simon,
\emph{Fine structure of the zeros of orthogonal polynomials,
II. OPUC with competing exponential decay},
J. Approx. Theory \textbf{135} (2005), no.~1, 125--139.
\href{https://doi.org/10.1016/j.jat.2005.04.003}
{doi:10.1016/j.jat.2005.04.003}.
%\href{https://arxiv.org/abs/math/0411392}{arXiv:math/0411392}.

\bibitem{SimonCD}
B.~Simon,
\emph{Weak convergence of CD kernels and applications},
Duke Math. J. \textbf{146} (2009), no.~2, 305--330.
\href{https://doi.org/10.1215/00127094-2008-067}
{doi:10.1215/00127094-2008-067}.

\bibitem{SimonTotik}
B.~Simon and V.~Totik,
\emph{Limits of zeros of orthogonal polynomials on the circle},
Math. Nachr. \textbf{278} (2005), no.~12--13, 1615--1620.
\href{https://doi.org/10.1002/mana.200410326}
{doi:10.1002/mana.200410326}.
%\href{https://arxiv.org/abs/math/0404535}{arXiv:math/0404535}.

\bibitem{StahlTotik}
H.~Stahl and V.~Totik,
\emph{General Orthogonal Polynomials},
Encyclopedia of Mathematics and its Applications, vol.~43,
Cambridge University Press, Cambridge, 1992.

\bibitem{Zaporozhets}
D.~Zaporozhets,
\emph{A criterion for the concentration of zeros of
orthogonal polynomials on the unit circle, and random
Verblunsky coefficients},
preprint (2026),
\href{https://arxiv.org/abs/2612.41390}
{arXiv:2612.41390}.

\bibitem{Zeidler}
E.~Zeidler,
\emph{Nonlinear Functional Analysis and Its Applications},
Vol.~I, \emph{Fixed-Point Theorems},
translated by P.~R.~Wadsack,
Springer-Verlag, New York, 1986.

\end{thebibliography}
\end{document}